\pdfoutput=1
\documentclass[11pt]{article}
\usepackage[a4paper,margin=0.85in]{geometry}
\usepackage[T1]{fontenc}
\usepackage{lmodern,microtype}
\usepackage{amsmath,amssymb,mathtools,amsthm}
\usepackage{booktabs,array,tabularx}
\usepackage{graphicx,float,placeins}
\makeatletter
\g@addto@macro\@floatboxreset{\small}
\makeatother
\usepackage[dvipsnames]{xcolor}
\usepackage{enumitem}
\usepackage[labelfont=bf,labelsep=period,font=small]{caption}
\usepackage{authblk}
\usepackage[numbers,sort&compress]{natbib}
\usepackage{url}
\usepackage{hyperref}
\usepackage[capitalise,noabbrev]{cleveref}
\hypersetup{colorlinks=true,linkcolor=MidnightBlue,citecolor=ForestGreen,urlcolor=BrickRed,
 pdftitle={Algorithmic Optimal Transport for Time Series and Dynamical Systems: Sharp Interaction Thresholds, Predictive Kernels, and Sampling Limits},
 pdfauthor={Boumediene Hamzi, Kamal Dingle, Marcus Hutter}}
\newtheoremstyle{plainbold}{12pt}{12pt}{\itshape}{}{\bfseries}{.}{.5em}{}
\theoremstyle{plainbold}
\newcounter{theorem}
\newtheorem{Theorem}[theorem]{Theorem}
\newcounter{proposition}
\newtheorem{Proposition}[proposition]{Proposition}
\newcounter{corollary}
\newtheorem{Corollary}[corollary]{Corollary}

\newcolumntype{C}{>{\centering\arraybackslash}X}
\newcolumntype{L}{>{\raggedright\arraybackslash}X}
\newcolumntype{R}{>{\raggedleft\arraybackslash}X}

\newcommand{\appendixnumbering}{%
  \setcounter{equation}{0}\setcounter{table}{0}\setcounter{figure}{0}%
  \renewcommand{\theequation}{A\arabic{equation}}%
  \renewcommand{\thetable}{A\arabic{table}}%
  \renewcommand{\thefigure}{A\arabic{figure}}%
  \renewcommand*{\theHequation}{appendix.\arabic{equation}}%
  \renewcommand*{\theHtable}{appendix.\arabic{table}}%
  \renewcommand*{\theHfigure}{appendix.\arabic{figure}}%
  \def\apxreset##1{\setcounter{##1}{0}%
    \expandafter\renewcommand\csname the##1\endcsname{A\arabic{##1}}%
    \expandafter\renewcommand\csname theH##1\endcsname{appendix.##1.\arabic{##1}}}%
  \apxreset{theorem}\apxreset{proposition}\apxreset{corollary}}

\newcommand{\TV}{\operatorname{TV}}

\newcommand{\MMD}{\operatorname{MMD}}
\newcommand{\E}{\mathbb E}
\newcommand{\R}{\mathbb R}
\newcommand{\N}{\mathbb N}
\newcommand{\ind}{\mathbf1}
\newcommand{\bc}{\mathrm{bc}}

\title{Algorithmic Optimal Transport for Time Series and Dynamical Systems: Sharp Interaction Thresholds, Predictive Kernels, and Sampling Limits}
\author[1,2]{Boumediene Hamzi\thanks{Corresponding author: \href{mailto:boumediene.hamzi@gmail.com}{boumediene.hamzi@gmail.com}.}}
\author[3]{Kamal Dingle}
\author[4]{Marcus Hutter}
\affil[1]{Department of Computing and Mathematical Sciences, California Institute of Technology, Pasadena, CA 91125, USA}
\affil[2]{The Alan Turing Institute, London NW1 2DB, UK}
\affil[3]{Department of Mathematics and Natural Sciences, Gulf University for Science and Technology, West Mishref, P.O. Box 7207, Hawally 32093, Kuwait}
\affil[4]{School of Computing, Australian National University, Canberra, ACT 2601, Australia}
\date{Published in \emph{Entropy} \textbf{2026}, \emph{28}(12), 1358. \url{https://doi.org/10.3390/e28121358}}

\begin{document}
\maketitle

\begin{abstract}
Discounted prefix transport compares process laws by how long their
sample paths agree. For full $q$-ary depth-$H$ conditional families with
probabilities at least $\varepsilon$, $0<\varepsilon<1/q$, and common
deterministic padding, the minimum universal and characteristic kernel
powers are $q^H-1$ for ordinary overlap and $(q-1)q^{H-1}$ for bicausal
overlap. Affine path rank covers tied mechanisms and fixed sparse supports,
and an exact rational example separates the squared binary kernels. The
distances on individual laws satisfy a sharp comparison. For raw empirical
laws of independent trajectories, a square-root-prefix-mass criterion yields
an order-$1/2$ R\'enyi threshold and a critical logarithm for IID symbols.
For a single dependent record, observed transition counts give law, kernel
and prediction bounds. Positive finite hidden Markov models admit filtering
and perturbation bounds, and known full-rank emissions permit constructive
transition estimation. Exact hidden-process examples identify two distinct
limits, one on observable information and one on its predictive
representation. In matched studies, extending the fitted horizon improved
hidden-process forecasts and sharing operators improved estimation from
short records. Ordinary and bicausal forecast kernels performed similarly
in those settings.
\end{abstract}


\hypersetup{pdfsubject={Discounted prefix transport, sharp interaction thresholds for process-law kernels, finite-record estimation, and predictive sufficiency}}
\section{Introduction}
\label{sec:introduction}
A finite observation alphabet organizes time series into a tree of prefixes.
The tree gives a combinatorial starting point for comparing process laws.
Two paths can be compared by the length of their common prefix before any
model is fitted. This paper studies two transport distances built from that
comparison and the overlap kernels they induce. We ask which interactions
identify populations of process laws, how accurately one law can be
estimated from finite data, and which conditional futures retain the
information needed for prediction.

Optimal transport compares probability distributions by finding an economical
way to couple their mass. For probability measures $P,Q$ and a nonnegative
ground cost $c$, the Kantorovich problem is
\[
 \operatorname{OT}_c(P,Q)
 =\inf_{\pi\in\Gamma(P,Q)}\int c(x,y)\,d\pi(x,y),
\]
where $\Gamma(P,Q)$ consists of joint distributions with marginals $P$ and
$Q$. A coupling specifies which source and target outcomes are paired;
the cost specifies which differences matter. On a common metric space,
$c(x,y)=d(x,y)^p$, $p\ge1$, gives the $p$th power of the Wasserstein distance.
This formulation accommodates discrete observations, continuous states and
structured objects, while keeping their geometry explicit \cite{peyre2019}.
For sequential data, however, selecting the compared objects is as important
as selecting the ground cost. Transport between state occupancies, trajectory
laws and distributions over dynamical models answers different questions.
The admissible couplings can also encode information restrictions, determining
whether a comparison may use future observations to match present outcomes.

These distinctions matter when learning dynamical systems from time series.
A long-run occupancy measure describes where a system spends time, whereas
its transition law describes how it moves. Invariant-measure fitting can
estimate parameters without requiring pointwise trajectory agreement~\cite{yang2023}, but distinct dynamics may have identical invariant measures.
Delay-coordinate measures retain temporal information and support stronger
identification under suitable observability and sampling assumptions~\cite{botvinick2025}. Population-snapshot methods infer intervening flows
using dynamical and transport assumptions~\cite{tong2020}; transition-statistics
methods instead match movement between state-space regions~\cite{huang2026}.
Operator methods describe evolution through their action on observables, and
shared operator dictionaries can transfer information from well-observed
systems to new systems with short trajectories \cite{germain2026dictionary}.
These approaches motivate comparisons of conditional futures and ordered
blocks. They also expose an identification question that a small transport
loss alone cannot settle: does the chosen observation representation
actually distinguish the mechanisms or predictions of interest?

Machine learning uses transport comparisons as training objectives in
time-series alignment, causal sequence generation and distributional
forecasting \cite{janati2020,xu2020,distdf2026}. Combining these losses with
learned representations introduces a further distinction between a discrepancy
used to fit a model and a kernel used to represent data. Distributional
kernels combine generative models with discriminative learning
\cite{jebara2004}, while predictive-state embeddings represent an observed
history through predictions of future events \cite{boots2013}. Learned
kernels can then support regression, classification and dynamical emulation;
Kernel Flow methods, for example, optimize kernels using cross-validation
criteria and their variants \cite{hamzi2021}. A positive-semidefinite kernel
provides a Hilbert-space representation, but that fact alone guarantees
neither predictive sufficiency nor statistical accuracy. Even an injective
feature map on individual process laws can lose information when its features
are averaged over a population of systems. Conversely, a characteristic
kernel can faithfully represent a predictive law that has already discarded
information needed for a later target. Estimation adds another limitation:
informative features may have weak signal or require more observations than
are available. Separating these issues is essential when attributing gains
to a transport geometry rather than to its fitted model or shared structure.

For the prefix geometry studied here, two paths are close when they share
a long initial segment: their cost is $\alpha^{\operatorname{lcp}(x,y)}$ for
$0<\alpha<1$, with zero cost on identical paths. Ordinary transport
$W_{\mathrm{ord},\alpha}$ has a weighted total-variation formula over finite prefix laws.
Bicausal transport $W_{\bc,\alpha}$ restricts the coupling to respect both
processes' forward conditional information; this is a filtration constraint,
not a claim of intervention-based causality. The corresponding overlap
kernels $k_{\mathrm{ord},\alpha}=1-W_{\mathrm{ord},\alpha}$ and $k_{\bc,\alpha}=1-W_{\bc,\alpha}$ admit explicit Hilbert features
and associated reproducing kernel Hilbert spaces (RKHSs).
They consequently support kernel methods and Gaussian-process covariance
constructions. This property follows from the particular prefix-overlap
structure: it is not a general assertion that subtracting an arbitrary OT
cost from one, or exponentiating that cost, produces a valid kernel.

We study when these AOT representations retain useful information and when
that information can be learned. On the full binary depth-$H$ family, with
conditional probabilities bounded away from zero and one, we prove that the
minimum universal and characteristic integer power is $2^{H-1}$ for bicausal
overlap and $2^H-1$ for ordinary overlap. An exact population separates their
squared kernels. A noisy finite-episode calculation, recurrent representations
and an ergodic restriction further distinguish observation limits from
population information loss. For individual laws we establish a sharp
ordinary--bicausal comparison and characterize root-$n$ mean error of the raw
empirical path law; for IID symbols the criterion involves order-$1/2$
R\'enyi entropy and a logarithmic correction at the boundary. These are
specific refinements of established kernel, coupling and empirical-transport
arguments. For prediction, we construct history kernels, bound finite-state
operator error through conditional transport, and prove two exact hidden-model
obstructions: four observations can identify an orientation invisible to
shorter blocks, and a fitted one-step predictive law can impose a two-step
Brier-risk floor of one quarter. Controlled experiments examine population
discrimination, predictive kernels, process fitting, operator transfer and
finite coding priors. Longer predictive laws and shared operators help in
specified settings, but matched kernels, likelihood and shrinkage remain
strong alternatives. The public environmental-series diagnostic and the
coding-prior failures further delimit the claims. The contribution is a
set of precise representational and sampling results, supported by comparisons
that link each observed gain or loss to its representation, observation budget
and comparator.

Structured mechanisms change both the required interactions and the
observation model. \Cref{sec:interaction-extensions} gives exact $q$-ary
thresholds and a path-rank characterization for affine tied mechanisms
with fixed support. \Cref{sec:dependent-estimation} uses actual transition
counts from one dependent finite-state record, with explicit coverage and
mixing assumptions, and propagates its error to laws, kernels and fixed-design
predictions. Positive finite-HMM filtering supplies a separate finite-history
approximation and a model-error decomposition. Known-model observability
and conditional parameter guarantees are stated explicitly; no generic rate
for arbitrary fitted HMMs follows from independent-path empirical theory.

\subsection*{Scope and reading guide}

The algorithmic motivation is to describe sequential mechanisms by finite
programs and compare the predictive laws those descriptions induce
\cite{baitmlAOT}. Solomonoff's universal semimeasure is the ideal reference
for description-length weighting. AOT also considers explanation
posteriors and conditional description lengths. The mathematical results
in this paper compare normalized finite-alphabet laws on a common prefix tree.
The experiments use computable predictors and declared finite program
libraries, with code lengths supplied by their grammars. Related work
develops the wider coding and operator context
\cite{baitmlMonograph,baitml20,baitml21,baitml22}.

After the setup in \Cref{sec:setup}, Part~I develops population
identifiability and finite-episode observation limits, starting in
\Cref{sec:population}. Part~II treats metric equivalence and estimation
from independent trajectories and single dependent records
(\Cref{sec:prefix-rates,sec:dependent-estimation,sec:estimator-map}).
Part~III examines predictive sufficiency, controlled comparisons and their
implications (\Cref{sec:predictive-theory,sec:controlled-validation,sec:discussion}).
Appendix~\ref{sec:proofs} collects the proofs, and
Appendix~\ref{sec:reproduction-index} links the results to the numerical files.

\section{Related Work}\label{sec:related}
The distinctions in \Cref{sec:introduction} connect this study to
transport methods for sequential data, kernels on process laws, and
statistical identification of dynamical systems. These lines of work differ
in what is observed and compared. We first locate the prefix-law construction
among them, then identify the kernel and sampling results on which the
analysis builds.

Transport can compare the temporal structure of observed sequences without
first identifying a process law. Spatio-temporal OT alignment
\cite{janati2020} and Match-And-Deform \cite{painblanc2023} address alignment,
while spectral time-series imputation \cite{wang2025}, distribution-aligned
forecasting \cite{distdf2026} and distribution-valued exponential smoothing
\cite{matsubara2026} use distributional comparisons for different prediction
tasks. COT-GAN \cite{xu2020} uses causal transport to train a sequential
generator. Its learned generative objective is not a fixed history kernel
interchangeable with the one studied here; the observation model and the
information available to each method remain part of the comparison.

For dynamical identification, the distribution being matched determines
which mechanisms can be recovered. Invariant-measure fitting tolerates
trajectory phase errors by matching long-run occupancy \cite{yang2023}, but
different transitions can produce the same invariant measure.
Delay-coordinate measures retain temporal information and support stronger
identification under observability and sampling assumptions
\cite{botvinick2025}. Population-flow methods infer dynamics between
snapshots \cite{tong2020,tong2024}, whereas transition-operator matching
fits movement between state-space regions \cite{huang2026}. Even transient
marginals require structural assumptions for identification, as illustrated
by gradient-flow SDE models \cite{guan2026}. Our finite studies target
conditional laws and ordered blocks; they neither reproduce these physical
applications nor replace their assumptions.

Operator dictionaries extend this viewpoint by sharing structure across
systems. Spectral-Grassmann OT compares eigenvalue--projector distributions
through timescales and invariant-subspace geometry
\cite{germain2026spectral}. DOODL uses this geometry to learn operator atoms
and simplex coordinates for estimation from short trajectories
\cite{germain2026dictionary}. Its decoder averages spectral factors and
restores biorthogonality; it is not an exact Wasserstein-barycenter solver,
and it requires common observable coordinates and suitable spectral
regularity. Our construction first obtains shared history features from AOT
and estimates every lag operator in those coordinates. The main dictionary
uses conventional operator medoids, and a separate spectral-OT extension
isolates the contribution of spectral selection and fitting. Neither
reproduces DOODL's Riemannian spectral-factor optimization. Whole-system
similarity does not itself supply time-indexed observables, and spectral
decomposition alone does not guarantee a stochastic operator.

For ordinary transport, the weighted subtree-mass formula is a special
case of transport on a tree \cite{le2019}. Its overlap is a weighted
histogram-intersection kernel, with the classical threshold representation
of the scalar minimum kernel \cite{grauman2007}. The bicausal construction
uses products of conditional overlaps along a path. We use these established
building blocks to compare the interaction orders required for injective
population embeddings; PSD alone is not an originality claim.

The use of such representations in supervised learning belongs to a broader
kernel literature. Probability-product kernels \cite{jebara2004}, dynamical
kernels \cite{smola2004}, rational kernels \cite{cortes2004}, predictive-state
embeddings \cite{boots2013} and kernel Koopman estimation
\cite{williams2015} connect distributions or dynamics to Hilbert-space
features. Distribution regression explicitly separates sampling a population
of distributions from sampling observations within each distribution
\cite{szabo2016}. That two-stage distinction is central here: a feature map
that distinguishes individual process laws need not distinguish populations
when those features are averaged.

Existing sequence kernels also clarify the role of the represented object.
The Wasserstein Time Series Kernel (WTK) compares empirical distributions of
sliding subsequences using Euclidean ground distances \cite{bock2019}.
It preserves within-subsequence order while treating the collection of
subsequences as an unordered distribution, and its exponentiated transport
similarity need not be PSD. Our kernels compare fitted ordered-prefix laws
and have an explicit PSD feature map. Signature kernels encode ordered path
increments and admit PDE evaluation without explicit enumeration of
signature coordinates \cite{salvi2021signature}. The experiments below do
not establish an advantage over WTK, signature kernels or a trained causal
generator.

Once the represented objects are fixed, universality, characteristicness and
tensor-kernel theory provide the relevant identification criteria~\cite{sriperumbudur2011,szabo2018}. We use them to determine the minimum
integer power for the specified prefix-overlap kernels. The ordinary-kernel
obstruction is related to non-density of finitely many low-dimensional
ridge projections~\cite{linpinkus1993}; we give a self-contained argument
for this setting. Additive and ANOVA kernels already organize interactions
by order \cite{duvenaud2011}. Higher-order filtration embeddings recursively
embed conditional predictive information \cite{salvi2021}, whereas our
thresholds concern powers of a scalar process-law kernel followed by a
population mean over laws.

Statistical estimation imposes additional requirements beyond identification.
Empirical Wasserstein limit laws on finite and countable spaces
\cite{sommerfeld2018,tameling2019}, general empirical-transport rates
\cite{weed2019}, and adapted-transport estimation
\cite{eckstein2024,acciaio2025} provide the sampling context. We specialize
the fluctuation analysis to weighted prefix masses and identify the role of
R\'enyi entropy in its threshold. Coupon collection \cite{erdos1961} and
Bayesian mixture coding \cite{hutter2003} are classical; the finite-episode
calculation determines the additional effect of noisy observations within
each context. We also use classical ergodic decomposition \cite{gray2009}
as a sufficient restriction for population identification, without claiming
a new ergodic theorem.

These representational and sampling questions are distinct from broad
forecasting performance. Chronos learns probabilistic forecasts from scaled,
quantized time-series tokens \cite{ansari2024}, and TimesFM uses a pretrained
decoder with input patching \cite{das2024}. Their transfer settings and
continuous forecasting objectives extend beyond the finite-alphabet
population and sufficiency questions examined here. The Monash archive
\cite{godahewa2021} and TFB \cite{qiu2024} likewise support much broader
evaluation than the controlled families and single environmental series
used below. They define relevant external comparisons, but are not
benchmarks on which the present method has been evaluated.

Dependent observations also enter adapted empirical-measure estimation.
Mirmominov and Wiesel \cite{mirmominov2025mixing} establish bounds and
consistency under mixing hypotheses for a modified adapted empirical
measure. That estimator and its finite-horizon Euclidean geometry differ
from both the raw prefix law and the structured count estimator studied
here. The smooth-law comparisons in \cite{acciaio2025} likewise retain
their own regularity assumptions. High Rank Path Development
\cite{tao2024highrank} represents conditional-expectation processes and
learns a filtration-sensitive discrepancy; our controlled comparison uses
fixed low-dimensional development features, rather than claiming to
reproduce its trained generative objective. Adapted Bures--Wasserstein
geometry studies Gaussian processes \cite{acciaio2026bures}, whereas the
Gaussian-state-space diagnostic here uses quantized observations. Graph
causal transport imposes coupling restrictions through a directed graph
\cite{obloj2026graph}; fixed sparse support and parameter tying in our
affine path theorem are different structural conditions. None of these
surrounding results substitutes for the proofs of the prefix-kernel
extensions below.

\subsection{What Is New? Contributions Relative to Established Tools}
The results concern the specified prefix geometry and structured observation models, rather than PSD kernels or bicausal transport in general. Table~\ref{tab:new-results} identifies the precise additions. The full independent-tree thresholds grow exponentially with depth; their difference is an expressiveness statement, not an efficient evaluation theorem. Parameter tying can change the path-rank count.

\begin{table}[H]
\caption{The main contribution is sharp specialization with matching obstructions. Standard PSD constructions, mixture regret and ergodic decomposition are used with attribution.}\label{tab:new-results}
\small

    \centering
\begin{tabularx}{\textwidth}{lLL}
\toprule
\textbf{Result} & \textbf{Closest General Ingredient} & \textbf{Specific Addition Here} \\
\midrule
Theorems~\ref{thm:pop-threshold}, \ref{thm:pop-ordinarythreshold} & Tensor-kernel universality \cite{szabo2018}; minimum kernels & Exact minimum powers $2^{H-1}$ and $2^H-1$; necessity and a rational separating population. \\ \midrule
Theorem~\ref{thm:affine-component-threshold}, Corollary~\ref{cor:qary-interaction-thresholds} & Tensor minimum kernels and finite-projection~obstructions & Exact $q$-ary powers and an affine path-rank criterion for tied or sparse mechanisms. \\ \midrule
Theorem~\ref{thm:pop-information}, Proposition~\ref{prop:pop-recurrent} & Coupon collection \cite{erdos1961}; parity-channel factorization \cite{matsui1993}; geometric series and tensor~kernels & Exact noisy episode-TV formula and recurrent kernel/parity signal for the stated routed family. \\ \midrule
Theorem~\ref{thm:sharp-discounted-comparison} & Sequential-overlap and adapted-TV comparison~\cite{acciaio2025} & Sharp discount-dependent comparison for weighted prefix costs, with an attaining limit. \\ \midrule
Theorem~\ref{thm:exact-prefix-mean-scaling}, Corollary~\ref{cor:renyi-threshold} & Countable empirical-transport fluctuation theory~\cite{tameling2019} & Exact prefix square-root-mass criterion and IID R\'enyi boundary for this estimator. \\ \midrule
Theorem~\ref{thm:one-record-markov}, Proposition~\ref{prop:kernel-ridge-perturbation} & Transition martingales, minorization and resolvent perturbation & Explicit one-record row/coverage bounds and their law, Gram and ridge consequences. \\ \midrule
Theorems~\ref{thm:hmm-forgetting}, \ref{thm:hmm-parameter-bridge}, \ref{thm:hmm-known-emission-confidence} & Positive-HMM filtering, channel coupling and moment~inversion & Explicit history/model errors and a constructive known-emission one-record rate; arbitrary EM fits are not covered. \\ \midrule
Proposition~\ref{prop:hidden-orientation}, Theorem~\ref{thm:history-floor} & Conditional probabilities and predictive-state representations \cite{boots2013} & Exact four-symbol identification and fitted one-step/two-step risk obstructions in explicit hidden families. \\ \midrule
Propositions~\ref{prop:overlap-features}, \ref{prop:pop-ergodic}, \ref{prop:history-kernel} & Minimum-kernel features, ergodic decomposition and composition & Kernel constructions and sufficient restrictions for this prefix geometry. \\
\bottomrule
\end{tabularx}

\end{table}

\section{Setup: Paths, System Laws and Populations}\label{sec:setup}
The comparisons in \Cref{sec:related} depend on whether a method
represents a trajectory, one process law, or a population of systems. We now
make these objects and their sampling interpretations explicit. Starting
from a common path cost, we define ordinary and bicausal overlap and explain
how each gives a kernel whose population mean can be studied~separately.

Let $\mathcal A$ be a finite alphabet. A law $P$ on $\mathcal A^{\mathbb N}$ describes observations from one system. A probability measure $\Pi$ on such laws describes a population of systems. A sampled system may be observed through several independent episodes sharing its law or through one dependent trajectory; those sampling models are not interchangeable.

For $0<\alpha<1$, define the absorbing prefix metric
\[
 d_\alpha(x,y)=\alpha^{\operatorname{lcp}(x,y)}
 =\sum_{k\ge1}(1-\alpha)\alpha^{k-1}\ind\{x_{1:k}\ne y_{1:k}\},
\]
\textls[--15]{with $d_\alpha(x,x)=0$, where $\operatorname{lcp}(x,y)$ is the number of initial symbols shared by the two~paths. Write $[w]$ for a cylinder and $P_k$ for its depth-$k$ marginal. Ordinary transport has the tree~formula}\vspace{-3pt}
\[
 W_{\mathrm{ord},\alpha}(P,Q)=\sum_{k\ge1}(1-\alpha)\alpha^{k-1}\TV(P_k,Q_k),\quad
 k_{\mathrm{ord},\alpha}(P,Q)=1-W_{\mathrm{ord},\alpha}(P,Q).
\]
{The}
 overlap at depth $k$ is, therefore,
\[
 1-\TV(P_k,Q_k)=\sum_{|w|=k}\min\{P([w]),Q([w])\}.
\]
For completeness, at each finite depth a hierarchical coupling matches
as much mass as possible inside every common subtree before passing the
remaining mass to its parent. The matched mass in cylinder $[w]$ is
$\min\{P([w]),Q([w])\}$, so it attains the maximal prefix-agreement
probability at every depth simultaneously. The resulting expected cost is
the displayed weighted sum. Extending finite couplings arbitrarily and
taking a weakly convergent subsequence on the compact path space gives the
infinite-horizon identity; the unaccounted cost is at most $\alpha^H$
after depth $H$. This identity directly yields the ordinary feature map below.

A coupling is bicausal when each process's next conditional marginal, given both observed histories, is its own conditional law. This is a filtration constraint, not a statement of intervention-based causality. Applying the sequential overlap construction of (\cite{acciaio2025}, Lemma~3.2) to the absorbing prefix cost gives the bicausal formula used in AOT~\cite{baitmlAOT}:
\begin{align}
 S_k^{\bc}(P,Q)&=\sum_{|w|=k}\prod_{s=1}^k
 \min\{P(w_s\mid w_{<s}),Q(w_s\mid w_{<s})\},\\
 W_{\bc,\alpha}(P,Q)&=\sum_{k\ge1}(1-\alpha)\alpha^{k-1}(1-S_k^{\bc}(P,Q)),\quad
 k_{\bc,\alpha}(P,Q)=1-W_{\bc,\alpha}(P,Q).
\end{align}
To verify the formula directly, let $m(w)$ be the coupled probability that
both paths have prefix $w$. Bicausality implies
$m(wa)\le m(w)\min\{P(a\mid w),Q(a\mid w)\}$.
Iterating bounds every $m(w)$ by the displayed product. At each agreeing
history, a maximal one-step coupling attains equality for every child
simultaneously; after disagreement, any coupling of the required conditional
marginals suffices. Summing over words proves that all the displayed
surviving-prefix probabilities are simultaneously attainable. The weighted
prefix-cost expansion then proves optimality. The same tail bound
$\alpha^H$ passes to infinite horizons. This argument is specific to
absorbing disagreement; it is not a greedy solution for an arbitrary
sequential transport cost.

\begin{Proposition}[Feature representation]\label{prop:overlap-features}
Both overlap kernels are PSD with unit diagonal. For bicausal overlap, a feature in the Hilbert direct sum over words is
\[
 \Psi(P)_w(u)=\sqrt{(1-\alpha)\alpha^{k-1}}
 \prod_{s=1}^k\ind\{u_s\le P(w_s\mid w_{<s})\},\quad u\in[0,1]^k.
\]
For ordinary overlap, use the scalar threshold of $P([w])$ instead.
\end{Proposition}
\begin{proof}
Each component inner product integrates to the corresponding product of minima, or cylinder minimum. Summation gives the kernel. On the diagonal, the cylinder probabilities sum to one at each depth, so the feature norm is one. A zero-probability history has an earlier zero factor, making arbitrary conditional versions immaterial almost everywhere.
\end{proof}

For a kernel $K$ on system laws, its population discrepancy is\vspace{-3pt}
\[
 \MMD_K^2(\Pi,\Lambda)
 =\left\|\int K(P,\cdot)d\Pi(P)-\int K(P,\cdot)d\Lambda(P)\right\|^2.
\]
An injective feature map on individual laws does not automatically make this population mean embedding injective. This distinction is the starting point for the interaction theorems.

Table~\ref{tab:notation} summarizes the notation used below.

\begin{table}[H]
\caption{Notation%
. Tree depth $H$ and prediction-history length $L$ are distinct.}\label{tab:notation}

    \centering
\small
\begin{tabularx}{\textwidth}{lL}
\toprule \textbf{Symbol} & \textbf{Meaning} \\\midrule
$P,Q$; $\Pi,\Lambda$ & Individual process laws; probability populations over such laws. \\
$[w]$, $P_k$, $P(w)$ & Prefix cylinder; depth-$k$ marginal; cylinder mass $P([w])$. \\
$\alpha$, $a_k$ & Discount in $(0,1)$; $(1-\alpha)\alpha^{k-1}$. \\
$W_{\mathrm{ord},\alpha},W_{\bc,\alpha}$ & Ordinary and bicausal prefix transport distances. \\
$k_{\diamond,\alpha}$, $k_{\diamond,\alpha}^{(H)}$, $\kappa_{\diamond,H}$ & Overlap kernel on laws, padded version and pullback to tree parameters, respectively; $\diamond\in\{\mathrm{ord},\bc\}$. \\
$q$, $d_{\mathrm{br}}$, $d_{\mathrm{obs}}$, $d_{\mathrm{hid}}$, $d_\phi$ & Alphabet size, branch count, observed and hidden state counts, and dictionary feature dimension. \\
$b_{\mathrm{mis}}$, $e_{\min}$, $\Delta_{\log}$, $\Delta_{\mathrm{row}}(x)$ & Markov misspecification radius, HMM emission floor, filter log perturbation, and transition-row TV at state $x$. \\
$H$, $\Theta_H$, $b_k$, $r$ & Prefix horizon (tree depth in \Cref{sec:population}), compact parameter cube, padded weights, positive integer kernel~power. \\
$n$, $\widehat P_n$, $S_\alpha(P)$ & Independent trajectory count, raw empirical path law, prefix summability criterion. \\
$T$, $N_i$, $N_{ij}$ & Dependent-record transition budget, state visits and transition counts in \Cref{sec:markov-records}. \\
$\lambda_s$, $\lambda_R$ & Total transition-row pseudocount and normalized regression ridge in \Cref{sec:markov-propagation}. \\
$L$, $L_{\mathrm{cyc}}$, $\mathcal H$, $q_j(h)$ & Observed history and recurrent cycle lengths, random history, lead-$j$ predictive probability in \Cref{sec:predictive-theory}. \\\bottomrule
\end{tabularx}

\end{table}

\section*{Part I. Population Identifiability and Observation Limits}

\section{A Sharp Interaction Threshold for Populations of Process Laws}\label{sec:population}

\Cref{sec:setup} gives valid overlap kernels on individual process
laws, but their PSD feature maps do not by themselves identify populations
of laws. This section determines the interaction order needed for that
additional requirement on a full binary transition tree. The comparison of
ordinary and bicausal powers isolates information lost by population
averaging even when every individual law is known exactly.

Fix $H\ge1$, $0<\alpha<1$ and $0<\varepsilon<1/2$.
Write $\mathcal V_H=\bigcup_{j=0}^{H-1}\{0,1\}^j$, including the empty word,
and $\Theta_H=[\varepsilon,1-\varepsilon]^{\mathcal V_H}$.
The parameter $\theta\in\Theta_H$ specifies the binary depth-$H$ law
$P_\theta(X_{t+1}=1\mid X_{1:t}=v)=\theta_v$.
All finite histories up to depth $H$ have positive probability, so this
parametrization is one-to-one. Extend every length-$H$ path by zeros.
For $\diamond\in\{\mathrm{ord},\bc\}$, let $k_{\diamond,\alpha}^{(H)}$ denote the overlap kernel of the first $H$ symbols with common deterministic padding.
On the parameter cube, write
\[
 \kappa_{\diamond,H}(\theta,\theta')=k_{\diamond,\alpha}^{(H)}(P_\theta,P_{\theta'}).
\]
With $\alpha$ fixed we write $\kappa_H=\kappa_{\bc,H}$, so
\begin{equation}
 \kappa_H(\theta,\theta')=\sum_{k=1}^{H}b_k
 \sum_{w\in\{0,1\}^k}\prod_{s=1}^{k}
 \min\{p_\theta(w_s\mid w_{<s}),p_{\theta'}(w_s\mid w_{<s})\},
 \label{eq:pop-finitekernel}
\end{equation}
where $b_k=(1-\alpha)\alpha^{k-1}$ for $k<H$ and
$b_H=\alpha^{H-1}$. Every $b_k$ is positive and $\sum_kb_k=1$.
These weights are for deterministic padding, not the full-overlap truncation.
The topology on the family is the compact cube topology of $\Theta_H$.
A continuous kernel is universal if its RKHS is dense in
$C(\Theta_H)$ in uniform norm. It is characteristic if its mean embedding
is injective on Borel probability measures on $\Theta_H$.

\begin{Theorem}[Sharp finite-tree threshold]
\label{thm:pop-threshold}
Fix $H\ge1$, $0<\alpha<1$ and $0<\varepsilon<1/2$, and consider the full binary family $\Theta_H=[\varepsilon,1-\varepsilon]^{\mathcal V_H}$ defined above, with deterministic zero padding after depth $H$. For every positive integer $r$, the following are equivalent:
\begin{enumerate}[leftmargin=*,labelsep=5mm]
\item $\kappa_H^r$ is universal on $\Theta_H$;
\item $\kappa_H^r$ is characteristic on $\Theta_H$;
\item $r\ge 2^{H-1}$.
\end{enumerate}
Consequently, no fixed positive integer power of the infinite-horizon binary
bicausal prefix kernel is characteristic on all probability populations of
binary process laws.
\end{Theorem}

\begin{proof}
{See} Appendix \ref{proof:thm:pop-threshold}.
\end{proof}

\begin{enumerate}[label=,leftmargin=0em,labelsep=4mm]
\item {Why powers below the threshold fail.}\nopagebreak
\end{enumerate}

\nopagebreak
The bicausal counterexample fixes all earlier transitions and varies the $d_{\mathrm{br}}=2^{H-1}$ final-branch probabilities between two endpoints. Even- and odd-parity populations agree on every proper subset of these coordinates. A power $r<d_{\mathrm{br}}$ sees at most $r$ coordinates per feature term, so its population mean cannot distinguish the two distinct populations.

\begin{enumerate}[label=,leftmargin=0em,labelsep=4mm]
\item {{Individual laws and population embeddings.}}
\end{enumerate}

The base kernel distinguishes individual process laws, because its squared
feature distance is twice a metric. Characteristicness concerns the extra
level of probability distributions over
 those laws. Products, ANOVA kernels, and exponential kernels are established
constructions for introducing interactions.
The statement identifies the exact minimum power for this specific
sequential-overlap geometry on the full binary transition tree.

\begin{Theorem}[Ordinary overlap requires the full simplex dimension]
\label{thm:pop-ordinarythreshold}
On the same full binary family $\Theta_H$, with $H\ge1$, $0<\alpha<1$, $0<\varepsilon<1/2$ and the same deterministic padding, let
\[
 \kappa_{\mathrm{ord},H}(\theta,\theta')=\sum_{k=1}^Hb_k\sum_{|w|=k}
 \min\{P_\theta([w]),P_{\theta'}([w])\}.
\]
For positive integer $r$, $\kappa_{\mathrm{ord},H}^r$ is universal, equivalently
characteristic, if and only if $r\ge 2^H-1$.
Thus the minimum universal power is $2^{H-1}$ for bicausal overlap and
$2^H-1$ for ordinary overlap on this full finite-tree family.
\end{Theorem}
\begin{proof}
See Appendix~\ref{proof:thm:pop-ordinarythreshold}.
\end{proof}

\begin{enumerate}[label=,leftmargin=0em,labelsep=4mm]
\item {{Why ordinary overlap needs more interactions.}}
\end{enumerate}

There are $N=2^H-1$ independent leaf-mass coordinates. Below degree $N$, every ordinary-kernel feature uses fewer than $N$ cylinder-mass functionals. The proof constructs a nonzero signed density whose pushforward under every such tuple is zero; adding and subtracting a small multiple from a positive density gives distinct populations with identical embeddings. These are worst-case thresholds on the stated full family. A restricted family can need fewer interactions, as the recurrent and ergodic results below illustrate; the theorems impose no universal requirement on time-series kernels or dynamical systems.

\begin{enumerate}[label=,leftmargin=0em,labelsep=4mm]
\item {{An exact two-step separating example.}}
\end{enumerate}

For $H=2$, use leaf masses $(x,y,z,1-x-y-z)$ and let
\[
 V=\{(1,0,0),(0,1,0),(0,0,1),(0,1,-1),(1,0,-1),(1,-1,0)\}.
\]
Translate the signed convolution
$\prod_{v\in V}(\delta_{hv}-\delta_0)$ by
$(1/4,1/4,1/4)-(h/2)\sum_{v\in V}v$, with
$h=2/25$, and divide its positive and negative parts by their common
mass $12$ to obtain populations $\Pi_+,\Pi_-$. The resulting support
has $24$ points with every leaf mass at least $13/100$; all their
conditionals lie in $[1/10,9/10]$.
Up to sign and additive constants, all cylinder functionals have
directions in
$\{e_1,e_2,e_3,(1,1,1),(1,1,0)\}$.
Every pair of these directions annihilates some $v\in V$.
Consequently, each one- or two-cylinder pushforward of the signed
convolution vanishes, proving
$\operatorname{MMD}_{\kappa_{\mathrm{ord},H}^2}^2=0$ exactly.
At $\alpha=1/2$, direct rational evaluation gives
\[
 \operatorname{MMD}_{\kappa_H^2}^2
 =\frac{3646438}{5151650625}>0,\qquad
 \operatorname{MMD}_{\kappa_{\mathrm{ord},H}^3}^2
 =\frac{11}{46875}>0.
\]
This compares the two geometries on the same process populations,
at the same horizon and the same polynomial degree.
For the sensitivity choice $h=1/25$ with the same centered translation,
the minimum leaf mass is $19/100$, and the corresponding bicausal
degree-two squared MMD is {$1454159/6897251250$.}

\begin{Proposition}[Exact parity signal]
\label{prop:pop-signal}
For the Boolean-hypercube parity populations constructed in the proof of Theorem~\ref{thm:pop-threshold}, let $K_r=\kappa_H^r$ and
$G_\eta=\exp[-\eta(1-\kappa_H)]$, $\eta>0$. Then
\begin{align}
 \operatorname{MMD}_{K_r}^2(\Pi_+,\Pi_-)
 &=\frac4{2^{d_{\mathrm{br}}}}\sum_{j=0}^{d_{\mathrm{br}}}(-1)^j\binom{d_{\mathrm{br}}}{j}(1-\beta j)^r,
 \label{eq:pop-allpowers}\\
 \operatorname{MMD}_{K_r}^2&=0\quad(r<d_{\mathrm{br}}),\qquad
 \operatorname{MMD}_{K_{d_{\mathrm{br}}}}^2=4d_{\mathrm{br}}!\left(\frac\beta2\right)^{d_{\mathrm{br}}},
 \label{eq:pop-firstsignal}\\
 \operatorname{MMD}_{G_\eta}^2(\Pi_+,\Pi_-)
 &=4\left(\frac{1-e^{-\eta\beta}}2\right)^{d_{\mathrm{br}}}
 \le 2^{2-d_{\mathrm{br}}}.
 \label{eq:pop-gaussiansignal}
\end{align}
The last upper bound is approached as $\eta\to\infty$.
\end{Proposition}

\begin{proof}
See Appendix~\ref{proof:prop:pop-signal}.
\end{proof}

On $\Theta_H$, $G_\eta$ is universal by the standard Gaussian-kernel
construction on a compact Hilbert-space image \cite{christmann2010},
applied to the continuous injective overlap feature map; indeed
$1-\kappa_H$ is half its squared Hilbert distance.
Nevertheless \eqref{eq:pop-gaussiansignal} gives an exponentially small
parity mean-embedding signal as branch count increases, even after
optimizing $\eta$. Small signal by itself is not a minimax testing lower
bound; the distribution and normalization of an estimator must also be
analyzed before making a sample-complexity claim.

For a balanced population with parity response $Y=\chi(z)$ and any
$f$ in the RKHS of $K_r$, $r<d_{\mathrm{br}}$, equal mean embeddings imply
$\mathbb E[Yf]=0$. Therefore,
\[
 \mathbb E[(Y-f)^2]=1+\mathbb E[f^2]\ge1.
\]
The population squared-loss ridge optimum is zero. This is a regression
obstruction; it does not assert that every thresholded additive classifier
has exactly chance accuracy. For example, a threshold can classify three
of the four points of a two-bit parity problem~correctly.

\subsection{Affine Path Rank and Nonbinary Interaction Thresholds}
\label{sec:interaction-extensions}

The binary thresholds describe a full family in which transition coordinates
vary independently. Two changes require different counts: an alphabet can
have more than two symbols, and a mechanism can reuse parameters at several
nodes. The following result gives an exact criterion when the conditional
probabilities are affine functions of the mechanism parameters. It concerns
population mean embeddings of the specified minimum-product kernels, not
arbitrary causal transport costs or arbitrary nonlinear~parametrizations.

Let $\Omega\subset\mathbb R^D$, $D\ge1$, be a compact full-dimensional
polytope, and let
$\ell_j(\theta)=a_j^\top\theta+c_j$, $j\in J$, be finitely many affine
forms satisfying $0<\varepsilon\le\ell_j(\theta)\le M<\infty$ on
$\Omega$. Let $\mathcal C$ be a finite nonempty collection of components.
Each component $C$ has a finite nonempty multiset $I_C$ of form indices
and a coefficient $\lambda_C>0$. Define
\begin{equation}
 K(\theta,\theta')=
 \sum_{C\in\mathcal C}\lambda_C
 \prod_{j\in I_C}\min\{\ell_j(\theta),\ell_j(\theta')\}.
 \label{eq:affine-component-kernel}
\end{equation}
For $\mathcal A(C_1,\ldots,C_r)
=\{a_j:j\in I_{C_1}\cup\cdots\cup I_{C_r}\}$, put
\begin{equation}
 r_* =\min\{r\ge1:\exists C_1,\ldots,C_r,\quad
 \operatorname{span}\mathcal A(C_1,\ldots,C_r)=\mathbb R^D\}.
 \label{eq:affine-component-rank}
\end{equation}
The minimum is over integer $r$, allows repeated components and is $+\infty$
if no such tuple exists. Multiplicity matters to the kernel product but not
to the span. All topology and universality statements below use $\Omega$
with its Euclidean topology.

\begin{Theorem}[Exact affine component threshold]
\label{thm:affine-component-threshold}
Under the stated assumptions, for every positive integer $r$,
$K^r$ is universal on $\Omega$ if and only if it is characteristic on
Borel probability measures on $\Omega$, if and only if $r\ge r_*$.
If the coefficient vectors appearing in the components span
$\mathbb R^D$, then $1\le r_*\le D$. Otherwise no positive integer
power is characteristic, and even distinct parameter points can have
identical kernel features.
\end{Theorem}

\begin{proof}
See Appendix~\ref{proof:thm:affine-component-threshold}.
\end{proof}

The criterion counts the components needed to reveal independent affine
directions. It does not count parameters alone. For sufficiency, one product
term of $K^r$ contains $D$ independent scalar minimum factors, yielding a
universal tensor kernel after an injective affine change in coordinates.
For necessity, every below-threshold term depends on a rank-deficient
projection. A single nonzero signed density can be constructed with zero
pushforward under all the finitely many such projections, producing two
distinct populations with the same mean embedding.

\begin{enumerate}[label=,leftmargin=0em,labelsep=4mm]
\item {{Conditional probabilities on a fixed allowed tree.}}
\end{enumerate}

Consider a finite rooted tree of allowed histories with a fixed support.
Every allowed edge $e$ has conditional probability
$p_e(\theta)=a_e^\top\theta+c_e\ge\varepsilon$ on $\Omega$, outgoing
probabilities sum to one, and excluded edges have probability zero for
every parameter. Deterministic padding gives a common finite horizon if
needed. All allowed histories are consequently reachable. The bicausal
prefix-overlap kernel is a positive weighted sum of the products
\[
 \prod_{e\in\pi}\min\{p_e(\theta),p_e(\theta')\}
\]
over allowed prefix paths $\pi$. Its exact power threshold is, therefore,
the minimum number of allowed paths whose edge coefficient vectors span
$\mathbb R^D$. The same minimum is obtained using terminal paths only:
each prefix can be extended to a terminal path, adding coefficient vectors.
The full-span condition also makes the process-law map injective, because
positive cylinder probabilities recover every allowed conditional.

These hypotheses distinguish fixed structural zeros from probabilities
that can cross zero as parameters vary. A lower-dimensional parameter set
must first be expressed in coordinates on its affine hull. If some parameter
directions never change any allowed conditional, they describe redundant
coordinates rather than distinguishable laws; the theorem does not repair
that nonidentifiability. No corresponding formula is asserted for a general
nonlinear tied family, or for ordinary overlap in conditional coordinates,
whose cylinder masses are generally nonlinear products.

\begin{Corollary}[Sharp thresholds on a full $q$-ary tree]
\label{cor:qary-interaction-thresholds}
Fix integers $q\ge2$, $H\ge1$, $0<\alpha<1$ and
$0<\varepsilon<1/q$. At every node of the full $q$-ary tree before
depth $H$, independently let the outgoing vector vary over
\[
 \Delta_{q,\varepsilon}
 =\{p\in\mathbb R^q:p_a\ge\varepsilon,\ \sum_{a=1}^q p_a=1\}.
\]
Use common deterministic padding after depth $H$ and the positive weights
$b_k=(1-\alpha)\alpha^{k-1}$ for $k<H$, $b_H=\alpha^{H-1}$.
For the ordinary and bicausal prefix-overlap kernels on this compact
family, the minimum universal and characteristic positive integer powers
are, respectively,\vspace{-3pt}
\begin{equation}
 r_{\rm ord}=q^H-1,
 \qquad r_{\rm bc}=(q-1)q^{H-1}.
 \label{eq:qary-interaction-thresholds}
\end{equation}
The same thresholds hold for any strictly positive choice of prefix-depth
weights. The two counts coincide at $H=1$, when both equal $q-1$.
\end{Corollary}

\begin{proof}
See Appendix~\ref{proof:cor:qary-interaction-thresholds}.
\end{proof}

There are $(q-1)q^{H-1}$ independent directions in the last conditional
level. A single path supplies only one outgoing affine form there.
Selecting $q-1$ outgoing terminal words per last-level node attains this
lower bound and also covers the earlier conditional directions. The
ordinary count instead uses the $q^H-1$ independent leaf-mass coordinates.
In particular, replacing $2$ by $q$ in the binary bicausal formula without
the factor $q-1$ would already give the wrong answer at depth one.
The result remains a full-family worst-case statement, rather than a necessary interaction order for all $q$-symbol process classes. The finite-alphabet feature formulas in Proposition \ref{prop:overlap-features} and the $q=2,4,8$ prediction diagnostic in Appendix~\ref{sec:alphabet-control} are separate constructions and controls; neither by itself establishes these population thresholds.

\begin{Corollary}[Independent conditional simplexes on a pruned tree]
\label{cor:pruned-tree-threshold}
On a fixed finite allowed tree, suppose each nonterminal node $v$ has
$s_v\ge1$ allowed children and its conditional vector varies independently
over $\Delta_{s_v,\varepsilon}$, with
$0<\varepsilon<1/\max_v s_v$. A one-child node is deterministic.
Assume $\sum_v(s_v-1)>0$. Set $n_v=0$ at terminal nodes and, recursively,
\begin{equation}
 n_v=\sum_{a:\,va\text{ allowed}}n_{va}
       +\max\left\{0,\ s_v-1-
                \#\{a:n_{va}>0\}\right\}.
 \label{eq:pruned-tree-recursion}
\end{equation}
For positive prefix weights and deterministic padding, the exact minimum
universal and characteristic power of bicausal overlap is $n_{\varnothing}$.
\end{Corollary}

\begin{proof}
See Appendix~\ref{proof:cor:pruned-tree-threshold}.
\end{proof}

The recursion covers every free descendant mechanism and then supplies
any additional child directions needed at the current node. It can be
much smaller than the total number of nodes or parameters. The full
$q$-ary count in \eqref{eq:qary-interaction-thresholds} is its regular-tree
specialization.

\begin{enumerate}[label=,leftmargin=0em,labelsep=4mm]
\item {{Binary tied mechanisms.}}
\end{enumerate}

If every free binary conditional is either $\theta_j$ or $1-\theta_j$,
with independently varying $\theta_j\in[\varepsilon,1-\varepsilon]$,
and every parameter label occurs, the nonzero edge coefficient vectors
are $\pm e_j$. Thus the threshold is exactly the minimum number of
terminal paths whose parameter labels cover all free coordinates.
Repeated use of one coordinate introduces no new affine direction.
For the routed one-response family with $d_{\mathrm{br}}$ independent branch parameters,
each path visits only one such parameter, giving threshold $d_{\mathrm{br}}$.

For a binary homogeneous Markov chain, fix an initial distribution
$\mu$ with $\mu_0,\mu_1>0$, and let the two transition-row probabilities
$\theta_0,\theta_1$ vary independently in
$[\varepsilon,1-\varepsilon]$. Let $H$ count observed symbols
$(X_0,\ldots,X_{H-1})$. At $H=2$, each word uses one row and the exact
threshold is two. At $H\ge3$, the allowed word beginning $010$ uses
both rows, so the raw bicausal overlap kernel is already universal and
characteristic on this two-parameter family. With a fixed initial
\emph{{state}} instead, the other row is unobserved at $H=2$; the
two-parameter law map is then noninjective, rather than having threshold
two. These examples isolate the role of tying and observation convention.

\begin{enumerate}[label=,leftmargin=0em,labelsep=4mm]
\item {{Verification scope.}}
\end{enumerate}

The accompanying deterministic verifier checks rational ternary and
quaternary separating populations, a ternary depth-two first signal,
explicit spanning path collections on full trees, and exact path-rank
counts for tied and pruned examples. These finite checks support the
proofs; they neither replace the necessity argument for arbitrary depth
nor establish a statistical testing rate.

\section[An exact information limit for trajectories from a shared mechanism]{An Exact Information Limit for Trajectories from a Shared Mechanism}

The kernel obstructions in \Cref{sec:population} assume that the
process laws are available. Finite observations introduce a separate limit
before a kernel is chosen. Using the same parity construction, we ask how
many noisy episodes from a shared mechanism reveal its population label and
compute the information retained by those episodes exactly.

Let $d_{\mathrm{br}}\ge2$ and let $Z\in\{0,1\}^{d_{\mathrm{br}}}$ be uniform conditional on even or
odd parity. Conditional on this one fixed $Z$, observe $n$ independent
episodes $(J_i,Y_i)$, where $J_i$ is uniform on $\{1,\ldots,d_{\mathrm{br}}\}$ and
$Y_i=Z_{J_i}\mathbin{\mathrm{xor}}E_i$ with independent
$E_i\sim\operatorname{Bernoulli}(\varepsilon)$.
For $d_{\mathrm{br}}=2^{H-1}$, these are precisely the prefix-plus-response episodes
from the process family above. The parity population is chosen once
and the mechanism $Z$ is shared across all $n$ episodes in the bag.
Write $\mathbb Q^{(n)}_\pm$ for the two observable bag laws and define
\[
 \tau_\ell(\varepsilon)=\operatorname{TV}
 \left(\operatorname{Bernoulli}(\varepsilon)^{\otimes\ell},
       \operatorname{Bernoulli}(1-\varepsilon)^{\otimes\ell}\right),
 \qquad \tau_0=0.
\]

\begin{Theorem}[Finite-episode parity information]
\label{thm:pop-information}
For $N\sim\operatorname{Multinomial}(n;1/d_{\mathrm{br}},\ldots,1/d_{\mathrm{br}})$,
\begin{equation}
 \operatorname{TV}(\mathbb Q^{(n)}_+,\mathbb Q^{(n)}_-)
 =\mathbb E_N\prod_{j=1}^{d_{\mathrm{br}}}\tau_{N_j}(\varepsilon).
 \label{eq:pop-information}
\end{equation}
With equal class priors, the Bayes classification error is one half of
one minus the right-hand side. In particular,
\begin{align}
 \operatorname{TV}(\mathbb Q^{(n)}_+,\mathbb Q^{(n)}_-)
 &\le\mathbb P(\min_jN_j>0),\label{eq:pop-coverageupper}\\
 \operatorname{TV}(\mathbb Q^{(n)}_+,\mathbb Q^{(n)}_-)
 &=\mathbb P(\min_jN_j>0)\quad\text{if }\varepsilon=0.
 \label{eq:pop-noiseless}
\end{align}
For $0\le\varepsilon<1/2$, the Bayes rule is the parity of the
coordinatewise majority responses, with fair randomization if any
coordinate has tied evidence (including being unobserved).
\end{Theorem}

\begin{proof}
See Appendix~\ref{proof:thm:pop-information}.
\end{proof}

The finite quantities have explicit computational forms:
\begin{align}
 \tau_\ell(\varepsilon)
 &=\frac12\sum_{a=0}^{\ell}\binom{\ell}{a}
 \left|\varepsilon^a(1-\varepsilon)^{\ell-a}
 -(1-\varepsilon)^a\varepsilon^{\ell-a}\right|,\\
 \mathbb P(\min_jN_j>0)
 &=\sum_{j=0}^{d_{\mathrm{br}}}(-1)^j\binom{d_{\mathrm{br}}}{j}\left(1-\frac j{d_{\mathrm{br}}}\right)^n
 \quad(n\ge1).
\end{align}
The noiseless coverage threshold $n$ of order $d_{\mathrm{br}}\log d_{\mathrm{br}}$ is the classical
coupon-collector phenomenon.
For noisy responses, the exact factorization above identifies the
additional reliability requirement within each observed context.
Multiplication of independent parity biases is classical, as in the
piling-up lemma \cite[Lemma~3]{matsui1993}; the result here is its
conditional-channel total-variation calculation averaged over observed
context counts.
It also distinguishes an information limitation of the observations
from the kernel limitation that remains even when each process law is
known exactly.

\section{Population Identifiability Through Recurrent Processes}

\Cref{sec:population} embeds one episode law padded after its
response, while Theorem~\ref{thm:pop-information} quantifies information in
repeated observations sharing a mechanism. We now change the represented
object to the infinite process that repeats the episode. Reusing the same
mechanism across cycles introduces interactions that are absent from the
single-episode kernel and leads to an explicit recurrent comparison.

Fix $d_{\mathrm{br}}=2^m$ contexts and a cycle of $L_{\mathrm{cyc}}=m+1$ binary observations:
$m$ fair routing bits followed by a branch-specific Bernoulli response.
Conditional on the mechanism, cycles are independent. For two mechanisms
$\theta,\theta'\in[\varepsilon,1-\varepsilon]^{d_{\mathrm{br}}}$, put
\[
 \rho(\theta,\theta')=1-\frac1{d_{\mathrm{br}}}\sum_{j=1}^{d_{\mathrm{br}}}|\theta_j-\theta'_j|.
\]
\begin{Proposition}[Exact recurrent kernel]
\label{prop:pop-recurrent}
The exact infinite-horizon bicausal prefix kernel of the repeated-cycle
process is
\begin{equation}
 \kappa_{\rm rep}(\theta,\theta')
 =\frac{1-\alpha^m+(1-\alpha)\alpha^m\rho}
 {1-\alpha^{m+1}\rho}.
 \label{eq:pop-recurrent}
\end{equation}
It is universal on the compact mechanism cube. For the even/odd endpoint
populations, put $\gamma=(1-2\varepsilon)/d_{\mathrm{br}}$ and $t=\alpha^{m+1}$.
Then
\begin{equation}
 \operatorname{MMD}_{\kappa_{\rm rep}}^2
 =\frac{4d_{\mathrm{br}}!}{\alpha2^{d_{\mathrm{br}}}}
 \frac{(t\gamma)^{d_{\mathrm{br}}}}{\prod_{j=1}^{d_{\mathrm{br}}}(1-t+t\gamma j)}.
 \label{eq:pop-recurrent-signal}
\end{equation}
\end{Proposition}

\begin{proof}
See Appendix~\ref{proof:prop:pop-recurrent}.
\end{proof}

This does not contradict the finite-tree threshold: repeated cycles
reuse the same mechanism at new tree nodes, so their restricted family
has cross-branch interactions along a single sufficiently long trajectory.
It would be incorrect to call the raw recurrent kernel additive or to
claim it has zero parity MMD. An experiment using repeated observations
must specify whether its representation is the episode law or the full
recurrent law. The exact recurrent kernel is an appropriate matched control.

\section{An Ergodic Restriction Restores Population Identifiability}

The recurrent construction shows that the population obstructions in
\Cref{sec:population} depend on the family of process laws being
represented. Another sufficient route is to restrict the population to
stationary ergodic laws. Using the cylinder features from
\Cref{sec:setup}, we connect population identification to uniqueness
of ergodic decomposition, without deriving a finite-record guarantee.

Let $\mathcal E$ be the Borel set of stationary ergodic probability laws
on the finite-alphabet shift space $\mathcal A^{\mathbb N}$, with the
Borel structure inherited from weak convergence of path laws.

\begin{Proposition}[Characteristicness on ergodic components]
\label{prop:pop-ergodic}
For every $0<\alpha<1$, the infinite-horizon raw bicausal overlap kernel
is characteristic on Borel probability measures supported on
$\mathcal E$. The ordinary overlap kernel has the same property.
\end{Proposition}

\begin{proof}
See Appendix~\ref{proof:prop:pop-ergodic}.
\end{proof}

This is a sufficient restriction, not a characterization of all
families on which the kernel is characteristic. For example, the
nonergodic family
$P_\theta=\theta\delta_{111\cdots}+(1-\theta)\delta_{000\cdots}$
has the scalar overlap kernel $1-|\theta-\theta'|$, which is
characteristic on compact parameter intervals. No compactness of
$\mathcal E$, universal approximation theorem on $\mathcal E$, mixing
rate, or uniform finite-sample convergence rate is asserted.
The identifiability argument is already available to any representation
that linearly recovers all cylinder probabilities; it is not a unique
benefit of bicausal geometry.

\section*{Part II. Metric Equivalence and Estimation}

\section{Sharp Comparison and Empirical Prefix Rates}
\label{sec:prefix-rates}

The population identification results of \Cref{sec:population} and
the subsequent recurrent and ergodic constructions treat process laws as the
represented objects.
We now examine the estimation error incurred when one such law is observed
only through independent trajectories. The geometry of
\Cref{sec:setup} first gives a sharp comparison of the two distances;
we then use that comparison to relate their empirical convergence criteria.
The mean-error calculation specializes classical
empirical-Wasserstein arguments: finite-tree limit laws appear in
\cite{sommerfeld2018}, weighted square-root summability on countable spaces
in \cite{tameling2019}, and related one-dimensional Wasserstein central-limit
criteria in \cite{delbarrio1999}. The particular consequences here are a sharp
discounted ordinary--bicausal comparison and an exact distinction between Shannon- and R\'enyi-entropy
criteria for raw empirical estimation.

Fix a finite alphabet $\mathcal A$ with at least two symbols and $0<\alpha<1$.
For path laws $P,Q$ on $\mathcal A^{\N}$, write $W_{\mathrm{ord},\alpha}(P,Q)$ for ordinary
Wasserstein distance with cost $\alpha^{|x\wedge y|}$ off the diagonal,
and $W_{\bc,\alpha}(P,Q)$ for its bicausal version under the coordinate
filtrations. Put $a_k=(1-\alpha)\alpha^{k-1}$ and use
$\TV=\tfrac12\|\cdot\|_1$. See \Cref{sec:setup} for the prefix-cost construction.
The prefix identities from \cite{baitmlAOT} give
\begin{equation}
 W_{\mathrm{ord},\alpha}(P,Q)=\sum_{k\ge1}a_k\TV(P_k,Q_k),\qquad
 W_{\bc,\alpha}(P,Q)=\sum_{k\ge1}a_k[1-S_k^{\bc}(P,Q)].
 \label{eq:rates-prefix-identities}
\end{equation}

\begin{Theorem}[Sharp discounted comparison]
\label{thm:sharp-discounted-comparison}
For all such $P,Q$,
\begin{equation}
 W_{\mathrm{ord},\alpha}(P,Q)\le W_{\bc,\alpha}(P,Q)
 \le \frac{1+\alpha}{1-\alpha}W_{\mathrm{ord},\alpha}(P,Q).
 \label{eq:sharp-discounted-comparison}
\end{equation}
Both constants are optimal, already on the binary path space. For laws with
a common deterministic continuation after time $H$, the optimal upper
constant is
\begin{equation}
 C_{\alpha,H}=1+2\sum_{s=1}^{H-1}\alpha^s.
 \label{eq:sharp-finite-comparison}
\end{equation}
\end{Theorem}

\begin{proof}
See Appendix~\ref{proof:thm:sharp-discounted-comparison}.
\end{proof}

\begin{enumerate}[label=,leftmargin=0em,labelsep=4mm]
\item {{Relationship to adapted total variation.}}
\end{enumerate}

Acciaio, Hou and Pammer (\cite{acciaio2025}, Theorem~2.5)
prove the sharp finite-horizon comparison
$\mathrm{ATV}\le(2H-1)\TV$; their Lemma~3.2 gives the sequential
overlap formula, and their Example~3.6 motivates the rare-spine
construction. Theorem~\ref{thm:sharp-discounted-comparison} is a
discounted refinement against the weighted \emph{{prefix}} TV sum.
It uses the conditional coupling bound already in \cite{baitmlAOT}; it is
not a new discovery of the adapted-TV phenomenon. The metric equivalence
does not imply a positive-semidefinite ordering of Gram matrices or
equivalence of population~MMDs.

\subsection{An Exact Criterion for \texorpdfstring{Root-$n$}{root-n} Mean Error}

The sharp comparison in Theorem~\ref{thm:sharp-discounted-comparison} allows
an estimation-rate criterion for ordinary overlap to transfer to bicausal
overlap. We, therefore, calculate the mean error of the raw empirical law
through its prefix frequencies, retaining the dependence on the true law.

Let $X^{(1)},\ldots,X^{(n)}$ be independent paths with law $P$, and
let $\widehat P_n=n^{-1}\sum_i\delta_{X^{(i)}}$ be the raw empirical
path law. Dependence within each path is unrestricted. Here $P(w):=P([w])$ and $\widehat P_n(w):=\widehat P_n([w])$ denote true and empirical cylinder probabilities. Define
\begin{equation}
 S_\alpha(P)=\sum_{k\ge1}a_k
    \sum_{w\in\mathcal A^k}\sqrt{P(w)(1-P(w))}\in[0,\infty].
 \label{eq:prefix-square-root-sum}
\end{equation}

\begin{Theorem}[Exact ordinary mean scaling]
\label{thm:exact-prefix-mean-scaling}
With an extended-valued limit,
\begin{equation}
 \lim_{n\to\infty}\sqrt n\,\E W_{\mathrm{ord},\alpha}(P,\widehat P_n)
   =\frac{S_\alpha(P)}{\sqrt{2\pi}}.
 \label{eq:exact-prefix-mean-scaling}
\end{equation}
In particular, $\E W_{\mathrm{ord},\alpha}(P,\widehat P_n)=O(n^{-1/2})$ if and
only if $S_\alpha(P)<\infty$. The same criterion holds for
$\E W_{\bc,\alpha}(P,\widehat P_n)=O(n^{-1/2})$.
If $P$ is non-Dirac and $S_\alpha(P)<\infty$, both mean errors
are $\Theta(n^{-1/2})$. No exact limiting constant for the bicausal
distance is asserted.
\end{Theorem}

\begin{proof}
See Appendix~\ref{proof:thm:exact-prefix-mean-scaling}.
\end{proof}

\begin{Corollary}[IID threshold and critical logarithm]
\label{cor:renyi-threshold}
Let $P=p^{\otimes\N}$, where $p=(p_1,\ldots,p_{q})$ has positive
entries and $q\ge2$. Put $Z=\sum_i\sqrt{p_i}$.
The ordinary and bicausal raw empirical mean errors are
$O(n^{-1/2})$ exactly when $\alpha Z<1$.
At $\alpha Z=1$, both errors are $\Theta(\log n/\sqrt n)$.
Equivalently, the strict root-$n$ threshold is
\[
 \alpha<2^{-H_{1/2}(p)/2},\qquad
 H_{1/2}(p)=2\log_2\sum_i\sqrt{p_i}.
\]
\end{Corollary}

\begin{proof}
See Appendix~\ref{proof:cor:renyi-threshold}.
\end{proof}

\begin{enumerate}[label=,leftmargin=0em,labelsep=4mm]
\item {{Why Shannon entropy is insufficient.}}
\end{enumerate}

An entropy-rate heuristic assigns a computable ergodic source with
Shannon entropy rate $h$ bits the raw
empirical scaling
\begin{equation}
 \E W_{\mathrm{ord},\alpha}(P,\widehat P_n)
 \asymp n^{-\min\{1/2,\log_2(1/\alpha)/h\}}.
 \label{eq:shannon-rate-ansatz}
\end{equation}
The square-root prefix criterion shows why this ansatz need not hold.
For fair IID bits and $\alpha=1/\sqrt2$, its exponent is $1/2$,
whereas Corollary~\ref{cor:renyi-threshold} gives
$\Theta(\log n/\sqrt n)$. More decisively, for IID Bernoulli$(.1)$
and $\alpha=.8$, Shannon entropy is $h\simeq.468995594$, so
\eqref{eq:shannon-rate-ansatz} predicts root-$n$. In contrast,
\[
 .8(\sqrt{.1}+\sqrt{.9})\simeq1.011928851>1,
\]
\textls[--15]{and Theorem~\ref{thm:exact-prefix-mean-scaling} proves that
$\sqrt n\,\E W_{\mathrm{ord},\alpha}\to\infty$.
Both examples are computable and ergodic. Thus the discrepancy is not
only an omitted logarithm at a critical value. Shannon entropy measures
typical-sequence growth, whereas the mean empirical fluctuation sums
square roots of all prefix masses. For biased nondegenerate Bernoulli
laws the support is the full binary path space, whose box dimension
differs from the measure's Shannon-entropy~dimension.}

\subsection{Finite Observations and Statistical Scope}

Theorem~\ref{thm:exact-prefix-mean-scaling} and
Corollary~\ref{cor:renyi-threshold} give law-specific asymptotic criteria.
For a finite observation budget, we also need bounds that depend only on
sample size, alphabet size and the observed horizon. The same prefix
decomposition yields such bounds and makes their sampling assumptions
explicit.

For an alphabet of size $q$, the multinomial variance bound gives
\begin{equation}
 \E W_{\mathrm{ord},\alpha}(P,\widehat P_n)\le U_n
 :=\sum_{k\ge1}a_k\min\left\{1,\frac12\sqrt{\frac{q^k-1}{n}}\right\},
 \qquad \E W_{\bc,\alpha}\le\frac{1+\alpha}{1-\alpha}U_n.
 \label{eq:uniform-prefix-upper}
\end{equation}
\textls[-25]{Splitting this series near $\log_{q} n$ yields, respectively,
$O(n^{-1/2})$, $O(\log n/\sqrt n)$, and
$O(n^{-\log_{q}(1/\alpha)})$} as $\alpha\sqrt {q}$ is less than,
equal to, or greater than one. These are elementary prefix
specializations of empirical-Wasserstein rate arguments; see
\cite{weed2019}. In particular, every non-Dirac binary process law
has root-$n$ raw empirical mean error under dyadic weights, without
an ergodicity, computability, or Markov assumption.

Replacing one observed path changes $W_{\mathrm{ord},\alpha}(P,\widehat P_n)$
by at most $1/n$. Bounded differences and
\eqref{eq:sharp-discounted-comparison}, therefore, give, with probability
at least $1-\delta$,
\begin{equation}
 W_{\bc,\alpha}(P,\widehat P_n)\le
 \frac{1+\alpha}{1-\alpha}
 \left[U_n+\sqrt{\frac{\log(1/\delta)}{2n}}\right].
 \label{eq:prefix-high-probability}
\end{equation}
For $H$-long observations, use a common deterministic padding.
The distance between $P$ and its padded law is at most $\alpha^H$.
The same proof gives a bound with this additional truncation term,
$C_{\alpha,H}$ in place of the infinite constant, and a finite version
of $U_n$ having weights $a_k$ for $k<H$ and $\alpha^{H-1}$ at $H$.
Fixed $H$ leaves unresolved future information even as $n$ grows.

These results concern raw empirical estimation from independent
trajectories, not overlapping windows from one trajectory or
continuous-state adapted empirical estimation~\cite{backhoff2022}.
They are not minimax lower bounds for fitted parametric process
families. For example, a fitted IID product law can have root-$n$
distance error using first-coordinate frequency estimates even where
the raw empirical path law is slower. Treating a complete infinite
ergodic trajectory as available data would also reveal its law through
limiting cylinder frequencies; a minimax claim over ergodic sources
must, therefore, specify a finite observation or computational budget.

\begin{enumerate}[label=,leftmargin=0em,labelsep=4mm]
\item {{Deterministic verification.}}
\end{enumerate}

The supplied diagnostic script checks the rare-spine formula in 45
predeclared cases using exact rational prefix enumeration. For
$H=32$, $p=0.001$, $\alpha=0.5$, the ratio is
$3,219,077,987,353/1,073,741,824,000\simeq2.99799999907$.
It also checks the binomial mean-absolute-deviation identity by
45 exact finite summations and evaluates all 18 predeclared
expected-error cases. These are identity checks and numerical
expectation illustrations, not application performance experiments.

\section{Structured Laws from Finite Dependent Records}\label{sec:dependent-estimation}

The raw empirical path law in \Cref{sec:prefix-rates} is a particular
estimator under an independent-trajectory observation model. A finite
transition model can instead share information between visits along one
dependent trajectory. We give explicit count-based guarantees, then separate
their propagation through law, kernel and prediction errors. No effective
sample size is substituted into the IID theorem.

\subsection{Conditional Transport and Transition-Operator Error}

We first compare the conditional future laws of two transition models on
common labeled states. This comparison converts transition-row error into
process-law error and gives a converse bound under state coverage. The
one-record results below use it to transfer count error to a fitted law.

For two transition matrices $A,B$, let $P_A^x,P_B^x$ be the laws of the future
starting after state $x$, and define
$\Delta_{\mathrm{row}}(x)=\operatorname{TV}(A_{x\cdot},B_{x\cdot})$,
$\mathcal E_\alpha(x)=W_{\bc,\alpha}(P_A^x,P_B^x)$.

\begin{Proposition}[Operator and finite-horizon control]
\label{prop:conditional-operator}
Writing $\Delta_{\mathrm{row},*} =\max_x\Delta_{\mathrm{row}}(x)$,
\[
\begin{gathered}
 \Delta_{\mathrm{row}}(x)\le \mathcal E_\alpha(x)
 \le\sum_{t\ge0}\alpha^t\mathbb E_{A,x}\Delta_{\mathrm{row}}(X_t),
 \\
 \Delta_{\mathrm{row},*}\le\max_x\mathcal E_\alpha(x)\le\min\{1,\Delta_{\mathrm{row},*} /(1-\alpha)\}.
\end{gathered}
\]
If $\mu$ is stationary for $A$, then
\[
 \sum_x\mu_x\Delta_{\mathrm{row}}(x)\le\sum_x\mu_x\mathcal E_\alpha(x)
 \le (1-\alpha)^{-1}\sum_x\mu_x\Delta_{\mathrm{row}}(x).
\]
If $\min_x\mu_x=m>0$ and $\sum_x\mu_x\mathcal E_\alpha(x)\le\varepsilon$, then for every
bounded observable $f$,
\[
 \|(A-B)f\|_\infty\le 2\|f\|_\infty\varepsilon/m,
 \qquad
 \|(A^t-B^t)f\|_\infty\le 2t\|f\|_\infty\varepsilon/m.
\]
\end{Proposition}

\begin{proof}
See Appendix~\ref{proof:prop:conditional-operator}.
\end{proof}

These are bounds for matched finite-state conditional laws. Small average
loss with poor state coverage need not control rare-state dynamics. Spectral
projector or generator recovery needs additional spectral separation,
conditioning and sampling assumptions. A learned symbolic observation map
also requires an observability argument before physical-state identification
can be claimed.

\subsection{Transition Counts, Coverage and Mixing}\label{sec:markov-records}

Let $A$ be a transition matrix on the observed states
$\mathcal S=\{1,\ldots,d_{\mathrm{obs}}\}$, $d_{\mathrm{obs}}\ge2$, and observe one path
$X_0,\ldots,X_T$ from this time-homogeneous Markov chain. The initialization
is arbitrary; stationarity is not assumed. Define the actual visit and
transition counts
\[
 N_i=\sum_{t=0}^{T-1}\ind\{X_t=i\},\qquad
 N_{ij}=\sum_{t=0}^{T-1}\ind\{X_t=i,X_{t+1}=j\}.
\]
Fix a probability row $u_i$ before seeing the data and a total row
pseudocount $\lambda_s\ge0$. The estimator is
\begin{equation}
 \widehat A_{ij}=\frac{N_{ij}+\lambda_s u_{ij}}{N_i+\lambda_s}
 \quad(N_i+\lambda_s>0),\qquad
 \widehat A_{i\cdot}=u_i\quad(N_i=\lambda_s=0).
 \label{eq:markov-count-estimator}
\end{equation}
Here $\lambda_s$ is the total mass per row, not a pseudocount for each entry.

\begin{Theorem}[One-record transition and coverage bounds]\label{thm:one-record-markov}
For $T\ge1$ and $0<\delta_r<1$, put
$L_T=\log(2^{d_{\mathrm{obs}}+1}d_{\mathrm{obs}}T/\delta_r)$ and
\[
 r_i=\begin{cases}
 \min\{1,\sqrt{L_T/(2N_i)}+\lambda_s/(N_i+\lambda_s)\},&N_i>0,\\
 1,&N_i=0.
 \end{cases}
\]
For every $A$, without a mixing assumption,
\begin{equation}
 \Pr\{\TV(A_{i\cdot},\widehat A_{i\cdot})\le r_i
                 \text{ for every }i\}\ge1-\delta_r.
 \label{eq:markov-row-count-bound}
\end{equation}
For a deterministic coverage guarantee, assume that known integers $m\ge1$
and a constant $c>0$~satisfy
\begin{equation}
 (A^m)_{ij}\ge c\quad\text{for every }i,j.
 \label{eq:markov-minorization}
\end{equation}
This condition permits zeros in $A$, implies irreducibility and
aperiodicity, and entails $d_{\mathrm{obs}}c\le1$. For $T\ge2m$, with probability at least
$1-\delta_r-\delta_c(T)$, all rows satisfy\vspace{-3pt}
\begin{align}
 N_i&\ge v_T:=\tfrac c2(T-m),\qquad
 \delta_c(T):=\min\{1,d_{\mathrm{obs}}m\exp[-c(\lfloor T/m\rfloor-1)/8]\},\\
 \TV(A_{i\cdot},\widehat A_{i\cdot})
 &\le r_T:=\min\{1,\sqrt{L_T/[c(T-m)]}
                       +\lambda_s/(v_T+\lambda_s)\}.
 \label{eq:markov-uniform-count-bound}
\end{align}
A sufficient condition for $\delta_c(T)\le\delta_c$ is
$T\ge m[2+(8/c)\log(d_{\mathrm{obs}}m/\delta_c)]$.
The same minorization gives, for any initial distributions $\mu,\nu$,
\begin{equation}
 \TV(\mu A^t,\nu A^t)
 \le(1-d_{\mathrm{obs}}c)^{\lfloor t/m\rfloor}\TV(\mu,\nu).
 \label{eq:markov-explicit-mixing}
\end{equation}
\end{Theorem}

\begin{proof}
See Appendix~\ref{proof:one-record-markov}.
\end{proof}

The empirical bound \eqref{eq:markov-row-count-bound} uses the observed
$N_i$; a rare or unvisited row receives a correspondingly weak certificate.
The factor $L_T$ accounts for the union over rows, all $2^{d_{\mathrm{obs}}}$
state subsets, all positive visit counts, and both tails. The separate
coverage bound applies the common $m$-step minorization $c$ along residue
classes of roughly $T/m$ observations and takes a union over rows and
classes. Appendix~\ref{sec:dependent-record-experiments} illustrates how
the coverage failure bound can reach one while the observed-count
certificate remains informative. For a strongly connected
$d_{\mathrm{obs}}$-state support graph with
a self-loop at every state and every positive entry at least $p_*>0$,
$m=d_{\mathrm{obs}}-1$ and $c=p_*^{d_{\mathrm{obs}}-1}$ suffice by padding a shortest path with self-loops.
Alternatively, verified entries of a smaller power can give a better $c$.
These are assumptions about the true law, not quantities certified by a
fitted transition matrix alone.

\subsection{From Row Error to Laws, Gram Matrices and Predictions}\label{sec:markov-propagation}

Let $P_A^x$ denote the observed future law after state $x$ and let
$Q_{\widehat A,H}^x$ follow $\widehat A$ for $H$ future observations and then
use common deterministic padding. Padding means a fixed terminal symbol in
the state alphabet. On any event where
$\max_i\TV(A_{i\cdot},\widehat A_{i\cdot})\le r$, the conditional bound in
Proposition~\ref{prop:conditional-operator} and the prefix tail give
\begin{equation}
 W_{\bc,\alpha}(P_A^x,Q_{\widehat A,H}^x)
 \le\varepsilon_H:=\min\{1,r/(1-\alpha)+\alpha^H\}
 \quad\text{for every }x.
 \label{eq:markov-law-propagation}
\end{equation}
The nontruncated fitted law omits $\alpha^H$. This bound concerns a fully
observed Markov chain on common labeled states. The HMM results below
compare observation laws by controlling the hidden-state filter and future
observation channel.

\begin{Proposition}[Kernel and fixed-design ridge perturbation]\label{prop:kernel-ridge-perturbation}
Suppose process-law inputs $P_z,Q_z$ obey
$W_{\bc,\alpha}(P_z,Q_z)\le\varepsilon$ for each training or test input $z$.
For the bicausal overlap kernel, its ordinary counterpart, and the
exponential kernels, with $\gamma>0$, $K_\gamma=\exp(-\gamma W_{\bc,\alpha})$ or
$\exp(-\gamma W_{\mathrm{ord},\alpha})$, respectively, put $\ell=1$ or $\ell=\gamma$.
Then
\begin{equation}
 |K(P_z,P_w)-K(Q_z,Q_w)|\le\eta:=\min\{1,2\ell\varepsilon\},
 \qquad \|G-\widehat G\|_{\mathrm{op}}\le n\eta.
 \label{eq:kernel-gram-propagation}
\end{equation}
Here $G$ has $n$ training inputs. Use the same inputs and labels $y$, with
$|y_i|\le M$, and the normalized ridge convention
$f(z)=k_z^\top(G+n\lambda_R I)^{-1}y$, $\lambda_R>0$; define $\widehat f$
with the fitted-law kernel. Then, at every compared test input,
\begin{equation}
 |\widehat f(z)-f(z)|
 \le M\eta(\lambda_R^{-1}+\lambda_R^{-2}).
 \label{eq:kernel-ridge-propagation}
\end{equation}
For binary responses and predictions clipped to $[0,1]$, the absolute change
in squared loss is at most twice this last bound.
\end{Proposition}

\begin{proof}
See Appendix~\ref{proof:kernel-ridge-perturbation}.
\end{proof}

This deterministic comparison needs no independence between the fitted
kernel and its training inputs, but it is not a generalization theorem.
It compares plug-in and oracle kernels at the same design and fixed ridge. For an implementation using $G+\lambda I$, substitute $\lambda_R=\lambda/n$.
The error of the oracle ridge predictor for a scientific target, including
its approximation and regularization bias, is a separate term. The factors
$1/(1-\alpha)$ and $\lambda_R^{-2}$ expose possible error amplification;
the displayed bounds can be vacuous for weak coverage, large discount or
small ridge. State coverage, transition smoothing $\lambda_s$, finite-horizon
padding, and regression regularization $\lambda_R$ play distinct roles.

\begin{Corollary}[An explicit misspecification allowance]\label{cor:approximately-markov}
More generally, suppose an observed process has conditional next-state rows
$p_t(\cdot\mid h)$ with
$\sup_{t,h:\,h_t=i}\TV(p_t(\cdot\mid h),A^\circ_{i\cdot})\le b_{\mathrm{mis}}$
for one stochastic matrix $A^\circ$. Assume, separately, that its conditional
$m$-step state probabilities given the full past are at least $c$.
For $T\ge2m$, the same count estimator and martingale argument give, with probability at
least $1-\delta_r-\delta_c(T)$,
\begin{equation}
 W_{\bc,\alpha}(P_*^h,Q_{\widehat A,H}^{h_t})
 \le\min\left\{1,
 \frac{\sqrt{L_T/[c(T-m)]}+\lambda_s/(v_T+\lambda_s)+2b_{\mathrm{mis}}}{1-\alpha}
       +\alpha^H\right\}.
 \label{eq:markov-misspecification}
\end{equation}
\end{Corollary}

\begin{proof}
See Appendix~\ref{proof:approximately-markov}.
The approximation radius $b_{\mathrm{mis}}$ and conditional coverage are genuine extra
assumptions; a small training discrepancy alone does not establish them.
Equation~\eqref{eq:markov-misspecification} separates count fluctuations,
transition smoothing, model bias and prefix truncation before applying
Proposition~\ref{prop:kernel-ridge-perturbation}.
\end{proof}

\begin{enumerate}[label=,leftmargin=0em,labelsep=4mm]
\item {{Why this does not contradict the R\'enyi criterion.}}
\end{enumerate}

Theorem~\ref{thm:exact-prefix-mean-scaling} characterizes the raw empirical
law of independently sampled paths. Theorem~\ref{thm:one-record-markov} estimates a
finite transition structure from one dependent record. Even in the IID
binary subfamily $P_p$, the structured fitted law behaves differently.
If $\widehat p$ is the first-symbol frequency from $n$ independent paths,
sequential overlap gives exactly
\begin{equation}
 W_{\bc,\alpha}(P_p,P_{\widehat p})
 =\frac{|p-\widehat p|}{1-\alpha+\alpha|p-\widehat p|},\qquad
 \E W_{\bc,\alpha}(P_p,P_{\widehat p})
 \le\frac{\sqrt{p(1-p)}}{(1-\alpha)\sqrt n}.
 \label{eq:iid-structured-comparison}
\end{equation}
This estimator uses the known IID family and only one coordinate of each
path. It can have root-$n$ error even where the raw empirical path law,
which does not impose the product structure, is slower. Thus the raw-law
R\'enyi threshold is not a minimax obstruction for all fitted process laws.

\subsection{Finite Observed Histories in a Positive Hidden Markov Model}
\label{sec:hmm-finite-history}

A hidden-state model requires a filtering argument before a finite observed
history can replace a predictive state. Exponential filter forgetting and
robustness to model perturbations are established results
\cite{leglandmevel2000,leglandoudjane2003}. The following finite-state
specialization gives explicit constants and then transfers its error to the
ordinary and bicausal prefix geometries. It does not apply an observed-state
Markov resolvent to the hidden transition matrix.

Let $S_t\in\{1,\ldots,d_{\mathrm{hid}}\}$, $d_{\mathrm{hid}}\ge2$, and $Y_t\in\mathcal A$, where
$|\mathcal A|=q\ge2$. A model $\eta=(A,E)$ has row-stochastic transition
matrix $A$ and emission matrix $E$, with
$\Pr(S_t=j\mid S_{t-1}=i)=A_{ij}$ and
$\Pr(Y_t=y\mid S_t=j)=E_{jy}$. Emissions are conditionally independent
given the hidden chain. Assume throughout this subsection that
\begin{equation}
 A_{ij}\ge m,\qquad E_{jy}\ge e_{\min},\qquad
 0<m<1/d_{\mathrm{hid}},\quad 0<e_{\min}<1/q.
 \label{eq:hmm-positivity}
\end{equation}
These are uniform positivity assumptions, stronger than ergodicity alone.
For a column probability vector $x$, define the predict--update map
\[
 F_{\eta,y}(x)=
 \frac{\operatorname{diag}(E_{\cdot y})A^\top x}
 {\boldsymbol1^\top\operatorname{diag}(E_{\cdot y})A^\top x},
 \qquad x_L^\mu=F_{\eta,y_L}\circ\cdots\circ F_{\eta,y_1}(\mu).
\]
Thus $\mu$ is the hidden-state law immediately before the first of the $L$
observations. Let $Q_\eta(x)$ be the law of all subsequent observed symbols
from the current hidden belief $x$, and let $Q_{\eta,H}(x)$ denote its
first $H\ge1$ observations with common deterministic padding thereafter.~Put
\begingroup\makeatletter\def\f@size{9}\check@mathfonts
\def\maketag@@@#1{\hbox{\m@th\large\normalsize#1}}
\begin{equation}
 M=1-(d_{\mathrm{hid}}-1)m,\quad
 \rho_A=\frac{M-m}{M+m}\in(0,1),\quad
 D_A=2\log(M/m),\quad
 v_L=\tanh\!\left(\frac{D_A\rho_A^{L-1}}4\right).
 \label{eq:hmm-forgetting-constants}
\end{equation}
\endgroup
All logarithms in the filtering bounds are natural. For strictly positive
vectors, the Hilbert projective distance is
$d_{\rm H}(x,z)=\max_i\log(x_i/z_i)-\min_i\log(x_i/z_i)$.

\begin{Theorem}[Finite-history filtering and predictive prefix error]
\label{thm:hmm-forgetting}
Under \eqref{eq:hmm-positivity}, every observation word of length $L\ge1$
and every pair of initial beliefs $\mu,\nu$ satisfy
\begin{equation}
 d_{\rm H}(x_L^\mu,x_L^\nu)\le D_A\rho_A^{L-1},\qquad
 \operatorname{TV}(x_L^\mu,x_L^\nu)\le v_L.
 \label{eq:hmm-filter-forgetting}
\end{equation}
Consequently\vspace{-3pt}
\[
 W_{\mathrm{ord},\alpha}(Q_\eta(x_L^\mu),Q_\eta(x_L^\nu))\le v_L,
 \qquad
 W_{\bc,\alpha}(Q_\eta(x_L^\mu),Q_\eta(x_L^\nu))
 \le\min\{1,C_\alpha v_L\},\quad
 C_\alpha=\frac{1+\alpha}{1-\alpha}.
\]
In a stationary two-sided model, let $Q_\infty$ be the future observation
law conditional on the complete observed past, and compute
$\widehat Q_{L,H}=Q_{\eta,H}(x_L^\mu)$ from only the last $L$ observations
with any initial belief. Almost surely,\vspace{-3pt}
\begin{align}
 W_{\mathrm{ord},\alpha}(Q_\infty,\widehat Q_{L,H})
   &\le\min\{1,\alpha^H+v_L\},\notag\\
 W_{\bc,\alpha}(Q_\infty,\widehat Q_{L,H})
   &\le\min\{1,\alpha^H+C_{\alpha,H}v_L\},
 \label{eq:hmm-known-prefix-bound}
\end{align}
where $C_{\alpha,H}=1+2\sum_{s=1}^{H-1}\alpha^s$ is the finite-horizon
constant in \eqref{eq:sharp-finite-comparison}.
\end{Theorem}

\begin{proof}
See Appendix~\ref{proof:thm:hmm-forgetting}.
\end{proof}

The predictive-law comparison uses the hidden belief only as the input to
a common probability channel. It first bounds ordinary prefix distance and
then applies Theorem~\ref{thm:sharp-discounted-comparison}; it does not assume
that a coupling of hidden chains induces a bicausal coupling for their
observations. If a $[0,1]$-valued future target is represented by its
conditional mean, its mean-error from this known-model history truncation
is at most $v_L$. For a binary target, the squared-loss projection identity,
therefore, bounds excess Brier risk by $v_L^2$.

For either distance, a uniform law error $\varepsilon$ at each of two
histories gives at most $2\varepsilon$ error in their overlap kernel,
$2r\varepsilon$ in its positive integer power $r$, or $2\gamma\varepsilon$
in $\exp(-\gamma W)$. These follow from the metric triangle inequality
and the scalar Lipschitz bounds on $[0,1]$. They connect finite histories
to kernel perturbation; they do not establish a ranking of forecasting~procedures.

\subsection{Model Perturbations and a Conditional Fitted-HMM Guarantee}
\label{sec:hmm-parameter-bridge}

A fitted HMM changes its filter and its future observation channel.
Controlling only the first change would omit parameter error after the
forecast origin. Compare $\eta=(A,E)$ and $\widetilde\eta=(\widetilde A,
\widetilde E)$ in a common hidden-state labeling, both satisfying
\eqref{eq:hmm-positivity}. Define\vspace{-3pt}
\begingroup\makeatletter\def\f@size{9}\check@mathfonts
\def\maketag@@@#1{\hbox{\m@th\large\normalsize#1}}
\begin{align}
 \ell_A&=\max_{i,j}|\log A_{ij}-\log\widetilde A_{ij}|,\quad
 \ell_E=\max_{j,y}|\log E_{jy}-\log\widetilde E_{jy}|,
 \quad \Delta_{\log}=2(\ell_A+\ell_E),\notag\\
 e&=\max_i\operatorname{TV}\bigl(
  (A_{ij}E_{jy})_{j,y},
  (\widetilde A_{ij}\widetilde E_{jy})_{j,y}\bigr)\in[0,1],\notag\\
 v_{L,\Delta_{\log}}&=\tanh\!\left[
 \frac14\left(D_A\rho_A^{L-1}
       +\Delta_{\log}\frac{1-\rho_A^L}{1-\rho_A}\right)\right],\qquad
 G_{\alpha,H}(e)=e\sum_{t=0}^{H-1}[\alpha(1-e)]^t.
 \label{eq:hmm-perturbation-quantities}
\end{align}
\endgroup
The quantity $e$ compares a single hidden transition together with its
emitted symbol. In~particular,
\[
 e\le\min\{1,e_A+e_E\},\quad
 e_A=\max_i\operatorname{TV}(A_{i\cdot},\widetilde A_{i\cdot}),\quad
 e_E=\max_j\operatorname{TV}(E_{j\cdot},\widetilde E_{j\cdot}).
\]

\begin{Theorem}[Explicit filter-and-channel perturbation bound]
\label{thm:hmm-parameter-bridge}
For any common length-$L\ge1$ observation word and arbitrary starting
beliefs, let $x_L$ and $\widetilde x_L$ be the filters under $\eta$ and
$\widetilde\eta$. Then
\begin{equation}
 \operatorname{TV}(x_L,\widetilde x_L)\le v_{L,\Delta_{\log}}.
 \label{eq:hmm-perturbed-filter}
\end{equation}
For the $H$-step padded predictive laws, put
$R_{L,H}=v_{L,\Delta_{\log}}+(1-v_{L,\Delta_{\log}})G_{\alpha,H}(e)$. Then
\begin{equation}
 W_{\mathrm{ord},\alpha}(Q_{\eta,H}(x_L),Q_{\widetilde\eta,H}(\widetilde x_L))
 \le R_{L,H},\qquad
 W_{\bc,\alpha}(Q_{\eta,H}(x_L),Q_{\widetilde\eta,H}(\widetilde x_L))
 \le\min\{1,C_{\alpha,H}R_{L,H}\}.
 \label{eq:hmm-model-prefix-bound}
\end{equation}
If $x_L$ is the true filter conditional on the complete past, the fitted
finite-history padded law has error at most
$\min\{1,\alpha^H+R_{L,H}\}$ in $W_{\mathrm{ord},\alpha}$ and
$\min\{1,\alpha^H+C_{\alpha,H}R_{L,H}\}$ in $W_{\bc,\alpha}$.
For a binary event of the next $J\le H$ observations, its predicted
probability error is at most
$\min\{1,v_{L,\Delta_{\log}}+Je\}$. If the fitted model is learned from data
independent of the test trajectory, its conditional excess Brier risk is
at most $\min\{1,v_{L,\Delta_{\log}}+Je\}^2$.
\end{Theorem}

\begin{proof}
See Appendix~\ref{proof:thm:hmm-parameter-bridge}.
\end{proof}

The positive matrices are compared in one labeling; if labels are unknown,
a valid parameter guarantee must first align their permutation. Uniform
positivity alone does not make parameters identifiable. For fixed
$\alpha<1$, $G_{\alpha,H}(e)\le e/(1-\alpha)$ uniformly in $H$.
Thus parameter errors need not be multiplied by a growing prediction
horizon in discounted prefix distance. They still leave a nonzero error
floor when the fitted parameters do not approach the true model.

\begin{Corollary}[Using a valid parameter confidence event]
\label{cor:hmm-conditional-rate}
Suppose a fitting procedure, using learning data independent of the test
trajectory, supplies an event $\mathcal E_n$ of probability at least
$1-\beta_n$ on which the true and fitted, aligned models satisfy
\eqref{eq:hmm-positivity} and
\[
 \|\widetilde A-A\|_{\max}\le u_n,\qquad
 \|\widetilde E-E\|_{\max}\le w_n.
\]
On $\mathcal E_n$, Theorem~\ref{thm:hmm-parameter-bridge} applies with
\begin{equation}
 \Delta_{\log,n}=2(u_n/m+w_n/e_{\min}),\qquad
 e_n=\min\{1,(d_{\mathrm{hid}}u_n+qw_n)/2\}.
 \label{eq:hmm-confidence-substitution}
\end{equation}
It, therefore, gives a simultaneous bound over all test-history words.
If $u_n+w_n=O(n^{-1/2})$, choosing $L_n,H_n$ so that
$\rho_A^{L_n-1}=O(n^{-1/2})$ and $\alpha^{H_n}=O(n^{-1/2})$
gives $O(n^{-1/2})$ discounted law error on $\mathcal E_n$, for fixed
$d_{\mathrm{hid}},q,m,e_{\min},\alpha$. Since the distances are bounded by one, the corresponding
mean-error upper bound has the additional term $\beta_n$.
\end{Corollary}

\begin{proof}
See Appendix~\ref{proof:cor:hmm-conditional-rate}.
\end{proof}

This corollary is conditional on a justified confidence procedure. It does
not provide that procedure, establish a rate for an arbitrary likelihood
optimizer or EM initialization, or derive a parameter rate from the raw
empirical path-law theorem. The known-model result
Theorem~\ref{thm:hmm-forgetting} needs no parameter-estimation assumption.
The constants are not uniform when the positivity bounds approach zero or
when the discount approaches one.

\subsection{A Checkable Observability Condition for Hidden Beliefs}
\label{sec:hmm-observability}

Filtering sufficiency and parameter identification are different questions.
For a fixed known model, define the $q^h\times d_{\mathrm{hid}}$ observation matrix
\[
 O_h(\eta)_{w,i}=\Pr_\eta(Y_{1:h}=w\mid S_0=i),
 \qquad w\in\mathcal A^h.
\]
It is column stochastic, and the $h$-symbol future-law vector from belief
$x$ is $O_h(\eta)x$.
\begin{Proposition}[Finite-horizon observability and inverse stability]
\label{prop:hmm-observability}
The length-$h$ future law identifies every hidden belief if and only if
$O_h(\eta)$ has full column rank. If it does, any left inverse $L_h$~gives
\begin{equation}
 \operatorname{TV}(x,z)
 \le\|L_h\|_{1\to1}
       \operatorname{TV}(O_h(\eta)x,O_h(\eta)z).
 \label{eq:hmm-observability-stability}
\end{equation}
One may alternatively use the constant
$\sqrt {d_{\mathrm{hid}}}/\sigma_{\min}(O_h(\eta))$.
In particular $h=1$ suffices if $E^\top$ has full column rank and $A$ is
invertible, because $O_1(\eta)=E^\top A^\top$. If $O_h$ is rank deficient,
two distinct interior beliefs have exactly the same length-$h$ future law.
\end{Proposition}

\begin{proof}
See Appendix~\ref{proof:prop:hmm-observability}.
\end{proof}

This is a deterministic known-model condition, not an identifiability or
estimation theorem for $(A,E)$ from observations. A rank-deficient short
future can conceal belief distinctions relevant at longer horizons; full
rank supplies an inverse constant whose conditioning must also be checked.
The result complements the explicit hidden-family obstruction in
Theorem~\ref{thm:history-floor}, without promoting that example to an
unrestricted statement about all HMMs or all one-step features.

\subsection{Constructive Transition Estimation When the Emission Matrix Is Known}
\label{sec:hmm-known-emission}
The conditional parameter premise above can be supplied by an explicit
estimator under a stronger observation assumption. The emission matrix is
now known, with $E^\top$ of full column rank (so $q\ge d_{\mathrm{hid}}$).
The lower bound $m$ is supplied to the estimator. Moment and spectral methods
for HMM learning under rank conditions are established
\cite{hsukakadezhang2012}; martingale concentration for dependent and hidden
Markov observations is also established \cite{kontorovichramanan2008}.
Here a pair-moment inverse, a positivity-preserving row correction and an
explicit dependent-record bound give a constructive input to the prefix
error theorem. No transition-matrix inverse is required.

Observe one record $Y_0,\ldots,Y_{2N-1}$, $N\ge1$, from the model in
\eqref{eq:hmm-positivity}, with arbitrary hidden initial law. For a known
left inverse $R$ satisfying $R E^\top=I_{d_{\mathrm{hid}}}$, put
$a_R=\|R\|_\infty=\max_i\sum_y|R_{iy}|$ and
$\beta=d_{\mathrm{hid}}m\in(0,1)$. Use the nonoverlapping observed pairs to form
\begin{equation}
 \widehat C_{uv}=\frac1N\sum_{r=0}^{N-1}
   \ind\{Y_{2r}=u,Y_{2r+1}=v\},\qquad
 \widetilde J=R\widehat C R^\top.
 \label{eq:hmm-known-pair-estimator}
\end{equation}
Dependence between these nonoverlapping pairs is accounted for through
$\beta$; the estimator uses only the observed symbols and the supplied
$E,m$. Clip each entry of $\widetilde J$ below zero. Normalize each clipped row
to a probability vector $B_i$, using the uniform row if its total is zero.
Finally set
\begin{equation}
 \widehat A_{ij}=m+
 \frac{(1-d_{\mathrm{hid}}m)(B_{ij}-m)_+}{\sum_s(B_{is}-m)_+}.
 \label{eq:hmm-known-positive-projection}
\end{equation}
The denominator is at least $1-d_{\mathrm{hid}}m>0$. This raises entries below $m$ and
removes the added mass only from entries above $m$.
The true and final estimated rows lie in the same floor-constrained
simplex, whose TV diameter is $1-d_{\mathrm{hid}}m$.

\begin{Theorem}[Known-emission confidence and mean-error bounds from one record]
\label{thm:hmm-known-emission-confidence}
Assume the stated known-emission rank condition and uniform positivity.
For $0<\omega<1$, define
\begin{align}
 \varepsilon_N(\omega)
 &=\frac1\beta\left[\frac1N+
      \sqrt{\frac{\log(2q^2/\omega)}{2N}}\right],\qquad
 r_N(\omega)=\min\left\{1-d_{\mathrm{hid}}m,\frac{d_{\mathrm{hid}} a_R^2}{m}\varepsilon_N(\omega)\right\},
 \label{eq:hmm-known-confidence-radius}\\
 \overline\varepsilon_N
 &=\frac1\beta\left[\frac1N+
      \sqrt{\frac{\log(2q^2)}{2N}}\right],\qquad
 \overline r_N=\min\left\{1-d_{\mathrm{hid}}m,\frac{d_{\mathrm{hid}} a_R^2}{m}
                                  \overline\varepsilon_N\right\}.
 \label{eq:hmm-known-mean-radius}
\end{align}
The estimator \eqref{eq:hmm-known-positive-projection} is row stochastic
with every entry at least $m$. For every hidden initial law,
\begin{align}
 \Pr\left(\max_i\operatorname{TV}(\widehat A_{i\cdot},A_{i\cdot})
                    \le r_N(\omega)\right)&\ge1-\omega,\notag\\
 \mathbb E\max_i\operatorname{TV}(\widehat A_{i\cdot},A_{i\cdot})
                    &\le\overline r_N.
 \label{eq:hmm-known-transition-guarantee}
\end{align}
The same upper bounds apply to $\|\widehat A-A\|_{\max}$.
The known $E$ fixes the hidden labeling. Its full-column-rank assumption,
not invertibility of $A$, is sufficient for this estimator.
\end{Theorem}

\begin{proof}
See Appendix~\ref{proof:thm:hmm-known-emission-confidence}.
\end{proof}

The stationary hidden distribution $\pi$ is not an input to the estimator.
It enters its proof through
$C=E^\top\operatorname{diag}(\pi)AE$ and $\pi_i\ge m$.
The term $1/(N\beta)$ covers nonstationary initialization. Before the
diameter cap, the prefactor $d_{\mathrm{hid}}a_R^2/(m\beta)$ combines
block concentration at the mixing floor $\beta=d_{\mathrm{hid}}m$,
inversion of both emission factors, summation across a row, and
normalization by the stationary mass floor $m$.
Appendix~\ref{sec:hmm-known-emission-diagnostics} shows how conditioning
and the observation budget can make the radius reach the feasible TV
diameter $1-d_{\mathrm{hid}}m$.
The correction in \eqref{eq:hmm-known-positive-projection} never
increases $\ell^1$ distance to a row whose entries are all at least $m$;
this avoids an extra factor of two from a generic projection argument.

\begin{Corollary}[A constructive finite-record HMM prefix-law bound]
\label{cor:hmm-known-emission-prefix}
Use $(\widehat A,E)$ from Theorem~\ref{thm:hmm-known-emission-confidence}
to filter the last $L\ge1$ observations and predict $H\ge1$ symbols,
with common deterministic padding. The confidence event in that theorem
supplies Theorem~\ref{thm:hmm-parameter-bridge} with
\begin{equation}
 \Delta_{\log}\le 2r_N(\omega)/m,\qquad e\le r_N(\omega).
 \label{eq:hmm-known-filter-substitution}
\end{equation}
For a stationary test process and its complete-past future law $Q_\infty$,
the resulting $\widehat Q_{L,H}$ obeys
\begin{align}
 \mathbb E W_{\bc,\alpha}(Q_\infty,\widehat Q_{L,H})
 &\le\min\left\{1,\alpha^H+C_{\alpha,H}
 \left[\frac{D_A\rho_A^{L-1}}4+
 \left(\frac{1}{2m(1-\rho_A)}+\frac{1}{1-\alpha}\right)
       \overline r_N\right]\right\}.
 \label{eq:hmm-known-mean-prefix}
\end{align}
For $W_{\mathrm{ord},\alpha}$, the same bound holds with $C_{\alpha,H}$ replaced by one.
The mean bound is uniform in test-history words, so it also holds for
dependent coupling of the learning record and the test history.
For fixed $d_{\mathrm{hid}},q,m,e_{\min},\alpha$ and known $R$, logarithmic choices of $L_N,H_N$
making $\rho_A^{L_N-1},\alpha^{H_N}=O(N^{-1/2})$ give
$O(N^{-1/2})$ expected discounted law error.
\end{Corollary}

\begin{proof}
See Appendix~\ref{proof:cor:hmm-known-emission-prefix}.
\end{proof}

This is an actual estimator guarantee under known, linearly independent
emission laws. It does not justify treating an unknown-emission EM fit as
having the same confidence radius. Without an identifying observation
condition, even an infinite record need not identify transitions: if every
row of $E$ is the same strictly positive probability vector $p$, then
$(Y_t)$ is IID with law $p$ for every positive transition matrix $A$.
For example, $A=\boldsymbol1\boldsymbol1^\top/d_{\mathrm{hid}}$ and
$A'=m\boldsymbol1\boldsymbol1^\top+(1-d_{\mathrm{hid}}m)I_{d_{\mathrm{hid}}}$ have identical observation
laws and different transitions. Neither ordinary nor bicausal comparisons
of those observation laws can recover this hidden distinction.

\section{Sampling Regimes and the Scope of the Guarantees}
\label{sec:estimator-map}

Table~\ref{tab:sampling-scope} separates the raw empirical estimator analyzed in \Cref{sec:prefix-rates} from finite records and fitted models. Independence is across sampled trajectories; their internal dependence is unrestricted. Infinite paths specify an asymptotic observation model, not a finite-data acquisition procedure.

\begin{table}[H]

\caption{Sampling regimes, assumptions, criteria and limits. $W_{\mathrm{ord},\alpha}$ and $W_{\bc,\alpha}$ compare individual laws; they are not population MMDs.}\label{tab:sampling-scope}
\centering\small

    \centering
\begin{tabularx}{\textwidth}{LLLL}
\toprule \textbf{Regime/Result} & \textbf{Assumptions and Estimator} & \textbf{Error Criterion/Conclusion} & \textbf{Limitation} \\\midrule
Full-path, law-specific (Theorem~\ref{thm:exact-prefix-mean-scaling}) & $n$ independent paths from a fixed finite-alphabet law $P$; raw $\widehat P_n$ & $\sqrt n\,\E W_{\mathrm{ord},\alpha}\to S_\alpha(P)/\sqrt{2\pi}$, possibly $+\infty$; root-$n$ iff $S_\alpha(P)<\infty$, also for~$W_{\bc,\alpha}$ & No bicausal limiting constant, parameter rate or dependent-window guarantee. \\\midrule
IID symbols (Corollary~\ref{cor:renyi-threshold}) & Same raw estimator; $P=p^{\otimes\N}$, $p_i>0$, at least two symbols & Root-$n$ iff $\alpha\sum_i\sqrt{p_i}<1$; boundary $\Theta(\log n/\sqrt n)$ & Order-$1/2$ R\'enyi entropy, not Shannon entropy; not a minimax bound for fitted IID~laws. \\\midrule
Uniform finite alphabet~(\eqref{eq:uniform-prefix-upper}--\eqref{eq:prefix-high-probability}) & Same independent paths; alphabet size $q$; arbitrary $P$ & Mean bound $U_n$, and bicausal high-probability bound at confidence $1-\delta$ & Alphabet-based upper rates can be loose for a particular~law. \\\midrule
Finite horizon $H$ (\Cref{sec:prefix-rates}) & Independent length-$H$ records; common deterministic padding & Finite-prefix mean/concentration bounds plus truncation bias at most~$\alpha^H$ & Fixed $H$ leaves unobserved future information; no consistent full-law recovery is~implied. \\\midrule
One dependent Markov record (Theorem~\ref{thm:one-record-markov}) & Common observed finite states; actual transition counts; a verified power minorization for deterministic coverage & Explicit visit-dependent row bounds, coverage probabilities and law/kernel propagation & Counts can be insufficient for rare states; the mixing-based certificate may be vacuous. \\\midrule
Positive fitted HMM (\Cref{sec:hmm-finite-history,sec:hmm-parameter-bridge}) & Positive transitions/emissions; history filtering; a valid aligned parameter confidence event when~fitted & History forgetting, filter and future-channel error terms; finite-horizon padding & Not a rate for an arbitrary EM run or an unobservable parameter~family. \\\midrule
General fitted families/windows & Requires separate approximation, identification and dependence~assumptions & Structured IID fitting can attain root-$n$ beyond the raw-law~threshold & No automatic dependent-window or continuous-state theorem follows from the raw empirical~criterion. \\\bottomrule
\end{tabularx}
\end{table}\vspace{-3pt}

The other guarantees concern different objects. Theorems~\ref{thm:pop-threshold}--\ref{thm:pop-ordinarythreshold} identify populations of exact laws, without a finite-sample testing guarantee. Proposition~\ref{prop:conditional-operator} controls matched finite-state operators under positive state coverage; its telescoping bound is finite-horizon, without uniform long-horizon or spectral stability. Theorem~\ref{thm:history-floor} is an insufficiency statement for the specified fitted-history representation, not a rate for estimating that representation. The observation-horizon obstruction in Proposition~\ref{prop:hidden-orientation} is available equally to likelihood and characteristic-kernel comparisons using the same four-symbol law.

\section*{Part III. Predictive Sufficiency and Controlled Diagnostics}

\section{Predictive Sufficiency and Conditional Dynamical Information}
\label{sec:predictive-theory}

\Cref{sec:population,sec:prefix-rates} distinguish
population expressiveness from estimation of process laws. Forecasting
requires a further choice: which conditional future law should represent an
observed history? This section constructs kernels on conditional futures
in the prefix geometry and examines target sufficiency through two exact
hidden-observation examples.

\textls[--15]{To state the information requirement, let $\mathsf h$ be the random observed history, let
$Y\in\{0,1\}$} be a future observation, and let $S=F(\mathsf h)$ be a
representation of that history. The standard squared-loss projection
identity gives
\[
 R^*(S)-R^*(\mathsf h)
 =\mathbb E\big[(\mathbb E[Y\mid\mathsf h]-\mathbb E[Y\mid S])^2\big],
\]
where $R^*$ denotes the minimum expected squared prediction loss given its
argument. This follows by orthogonality of conditional expectation. For a
map fitted using independent learning data, apply the identity conditional
on those data. A universal kernel on the represented laws cannot undo
information lost by $F$. The examples below make that loss~exact.

\subsection{Positive-Semidefinite Kernels on Predictive Histories}

The feature map in Proposition~\ref{prop:overlap-features} provides a kernel
on laws. Composing it with a shared conditional-law estimator gives the
history kernel needed for prediction, while leaving the information content
of that estimator as a separate question. Associate each history $h$ with a normalized estimated future law $Q_\psi^h$
on a common finite alphabet. Finite horizons use the common deterministic
padding and weights defined in \Cref{sec:population}.

For a general finite alphabet, the finite computations use the
following explicit finite-horizon formulas. For
a word $w$ of length $t$, write $P[w]$ for its prefix probability and
$P(w_s\mid w_{<s})$ for its next-symbol conditional probability. Define\vspace{-6pt}\vspace{-6pt}

    \centering
\[
 S_t^{\rm bc}(P,Q)=\sum_{|w|=t}\prod_{s=1}^t
  \min\{P(w_s\mid w_{<s}),Q(w_s\mid w_{<s})\},\qquad
 S_t^{\rm ord}(P,Q)=\sum_{|w|=t}\min\{P[w],Q[w]\}.
\]

Conditionals at zero-probability prefixes may be assigned any fixed
probability vector; an earlier zero factor makes that choice irrelevant.
For $\diamond\in\{{\rm bc},{\rm ord}\}$ and horizon $H\ge1$,
\[
 k_{\diamond,\alpha}^{(H)}(P,Q)
 =\sum_{t=1}^{H-1}(1-\alpha)\alpha^{t-1}S_t^\diamond(P,Q)
       +\alpha^{H-1}S_H^\diamond(P,Q),
 \qquad W_{\diamond,\alpha}^{(H)}=1-k_{\diamond,\alpha}^{(H)}.
\]
The final weight incorporates the common deterministic tail. In the infinite
horizon case the corresponding kernels $k_{\diamond,\alpha}$ use weights $(1-\alpha)\alpha^{t-1}$ for every $t\ge1$.
These formulas follow by expressing prefix cost through probabilities of
prefix agreement and maximizing the compatible agreement probabilities.
In the bicausal case, maximal next-symbol coupling is applied at every
matched prefix. Since
$\min(u,v)=\langle\boldsymbol1_{[0,u]},\boldsymbol1_{[0,v]}\rangle_{L^2[0,1]}$,
each product and nonnegative sum in $k_{\bc,\alpha}^{(H)}$ is a
positive-semidefinite kernel. Its diagonal is one. Thus a unit-norm feature
map $\Psi$ exists and $W_{\bc,\alpha}(P,Q)=\frac12\|\Psi(P)-\Psi(Q)\|^2$.

\begin{Proposition}[Predictive history kernel]
\label{prop:history-kernel}
For each fixed law map $Q_\psi$, discount $0<\alpha<1$ and $\gamma>0$,
\[
 K_{\psi,\alpha,\gamma}(h,h')
 =\exp\{-\gamma W_{\bc,\alpha}(Q_\psi^h,Q_\psi^{h'})\}
\]
is positive semidefinite with unit diagonal. The ordinary-distance version
has the same property.
\end{Proposition}

\begin{proof}
See Appendix~\ref{proof:prop:history-kernel}.
\end{proof}

This is a standard kernel-closure construction. Its exponent is the prefix
distance $W$, not $W^2$. Arbitrary adapted costs, pair-dependent discounts,
unnormalized numerical approximations, or spectral-OT costs do not
automatically satisfy this proof. Once the
shared predictive map is fitted, the statement applies to the resulting
kernel; it supplies neither predictive sufficiency nor a generalization
bound for the fitting procedure.

\subsection{Exact Reduction for a Fully Observed Markov Process}

Proposition~\ref{prop:history-kernel} permits different predictive horizons,
but a longer horizon need not supply additional distinctions. For a common
fully observed Markov model, the entire future-law comparison reduces to
the next transition row. This case provides a reference for the hidden
observation examples that follow.

\begin{Proposition}[One-step reduction]
\label{prop:markov-reduction}
Let $A$ be one finite-state transition matrix and
$P_x=\operatorname{Law}_A(X_1,X_2,\ldots\mid X_0=x)$. Then
\[
 W_{\bc,\alpha}(P_x,P_y)
 =W_{\mathrm{ord},\alpha}(P_x,P_y)
 =\operatorname{TV}(A_{x\cdot},A_{y\cdot}).
\]
The identity holds for every horizon under deterministic padding and every
discount. Including the fixed initial state $X_0$ instead gives distance one
for distinct $x,y$.
\end{Proposition}

\begin{proof}
See Appendix~\ref{proof:prop:markov-reduction}.
\end{proof}

Consequently, a longer forecast horizon does not automatically improve a
predictive kernel. Partial observations can avoid this reduction because
matching observed symbols need not equalize the posterior hidden state.

\subsection{An Exact Observation-Horizon Threshold}

The common-model reduction in Proposition~\ref{prop:markov-reduction}
relies on observing the Markov state. With partial observations, different
mechanisms can agree on every short block and differ at a longer horizon.
The following finite example isolates that obstruction to identification.

Consider the three-state stationary chain
\[
 A_\theta(i,i)=\tfrac1{10},\quad
 A_\theta(i,i+1)=\tfrac9{10}\theta,\quad
 A_\theta(i,i-1)=\tfrac9{10}(1-\theta),
\]
where indices are modulo three and $X_0$ is uniform. Conditional on the
hidden chain, independent binary observations satisfy\vspace{-3pt}
\[
 \Pr(Y_t=1\mid X_t=i)=e_i,
 \qquad e=(1/20,\,2/5,\,19/20).
\]
Denote the length-$H$ observation law by $Q_\theta^{(H)}$.

\begin{Proposition}[Four observations reveal the orientation]
\label{prop:hidden-orientation}
For $H\le3$, $Q_\theta^{(H)}=Q_{1-\theta}^{(H)}$. For $H=4$,
\[
 \operatorname{TV}(Q_\theta^{(4)},Q_{1-\theta}^{(4)})
 =\frac{2079}{10^6}|2\theta-1|
       (243\theta^2-243\theta+73).
\]
Thus four observations distinguish the two orientations for every
$\theta\ne1/2$; shorter blocks do not. For four-step deterministic padding,
ordinary and bicausal prefix distances between the two laws both equal
$\alpha^3$ times the displayed total variation.
\end{Proposition}

\begin{proof}
See Appendix~\ref{proof:prop:hidden-orientation}.
\end{proof}

The supplied verifier independently expands these probabilities with exact
rational arithmetic: a degree-three polynomial is uniquely determined at
four distinct rational points. At $\theta=41/50$, the displayed total
variation is exactly 192,999,807/3,906,250,000 = 0.049407950592.
This identifies an information requirement, not an advantage unique to AOT:
likelihood and characteristic kernels on the same four-symbol blocks can
also use it.
\subsection{A Strict Prediction Obstruction for One-Step History Features}

Proposition~\ref{prop:hidden-orientation} concerns the horizon needed to
distinguish mechanisms from observed blocks. We now examine a different
loss: a history may be informative about a future target even though its
one-step predictive law is not. The following hidden process, also used in
the predictive-kernel experiment, isolates that loss before kernel choice.

Let $(R_j,B_j)\in\{0,1\}^2$ start uniformly. The regime persists
with probability $\rho$. Given the destination regime $R_{j+1}$, the hidden bit
repeats with probability $p$ when $R_{j+1}=0$ and with probability $1-p$ when
$R_{j+1}=1$. Observe $X_j=B_j\oplus E_j$, where $\oplus$ denotes addition modulo two, with independent
$E_j\sim\operatorname{Bernoulli}(\epsilon)$. Assume
$1/2<p,\rho<1$ and $0<\epsilon<1/2$. Uniform initialization is stationary.

Put $a=2p-1$, $\zeta=2\rho-1$, $c=1-2\epsilon$,
$Z_j=2B_j-1$ and $U_j=1-2R_j$. For
$h=(x_0,\ldots,x_{L-1})\in\{0,1\}^L$, with fixed $L\ge1$, write
$m_z(h)=\mathbb E[Z_{L-1}\mid h]$ and
$m_{uz}(h)$~=~$\mathbb E[U_{L-1}Z_{L-1}\mid h]$. The next two marginal probabilities
are
\[
 q_1(h)=\tfrac12[1+ca\zeta m_{uz}(h)],\qquad
 q_2(h)=\tfrac12[1+ca^2\zeta m_z(h)].
\]
Indeed, $\mathbb E[Z_{j+1}\mid U_j,Z_j]=a\zeta U_jZ_j$ and
$\mathbb E[U_{j+1}Z_{j+1}\mid U_j,Z_j]=aZ_j$; iterating and applying
emission noise gives both formulas.

\begin{Theorem}[One-step laws have a Brier floor of one quarter]
\label{thm:history-floor}
Fix $L\ge1$ and let $\mathcal H$~=~$(X_0,\ldots,X_{L-1})$ be the random test history; the lead-two target is $X_{L+1}$. Let $\mathcal D$ be learning data independent of that trajectory, including
any training and validation samples. Fit any parameter vector in the same
symmetric family and initialize its filter uniformly. Let
$S_{\mathcal D}(h)$ be its one-step predictive law. Every predictor that sees
the test history only through $S_{\mathcal D}(h)$ satisfies
\[
 \mathbb E\big[(g_{\mathcal D}(S_{\mathcal D}(\mathcal H))-X_{L+1})^2
                  \mid\mathcal D\big]
 =\tfrac14+\mathbb E\big[(g_{\mathcal D}(S_{\mathcal D}(\mathcal H))-\tfrac12)^2
                  \mid\mathcal D\big]\ge\tfrac14.
\]
The oracle two-step future law has optimal lead-two Brier risk
\[
 R_* =\tfrac14-\tfrac14c^2a^4\zeta^2\mathbb E[m_z(\mathcal H)^2]
 \le\tfrac14-\tfrac14c^4a^4\zeta^2<\tfrac14.
\]
\end{Theorem}

\begin{proof}
See Appendix~\ref{proof:thm:history-floor}.
\end{proof}

At $p=0.9$, $\rho=0.98$, $\epsilon=0.1$, the upper bound on $R_*$ is
$0.211345294336$. The lower bound applies to one-step ordinary, bicausal and
Bhattacharyya law kernels and to functions of the fitted one-step probability.
It does not apply if the predictor also receives the raw history, filtered
belief or another informative feature. The upper bound concerns oracle
information, not attainment by a fitted finite-sample kernel estimator.

The separate result checker verifies this symmetry on 30,720 reachable
history/model combinations, with predictive error below $6.7\times10^{-16}$.
For one recorded pair, both histories have probability approximately
$3.0880\times10^{-6}$ and one-step prediction $0.209957$, while their lead-two
probabilities are $0.735731$ and $0.264269$. These checks support, rather than
replace, the proof.

\subsection{Implications for Learning Objectives}
\label{sec:theory-to-applications}

The population analysis in \Cref{sec:population}, the estimation
bounds in \Cref{sec:prefix-rates}, and the history obstruction in
Theorem~\ref{thm:history-floor} address different stages of learning. An
application must, therefore, specify whether it learns a law, a kernel on
laws, or a distribution over laws. The following five routes organize the
consequences of that choice before the computational methods are introduced.

\begin{enumerate}[label=,leftmargin=0em,labelsep=4mm]
\item {{Predictive kernels: represent a history by its future law.}}
\end{enumerate}

The overlap feature map gives a PSD history kernel after composition with a
shared law estimator (Proposition~\ref{prop:history-kernel}). This licenses
kernel regression, but does not show that the estimated future retains the
target information: Theorem~\ref{thm:history-floor} supplies an exact failure
at one step. For observable Markov laws, the resolvent
\eqref{eq:markov-resolvent} makes infinite-horizon comparison computable.
It cannot be applied to hidden-state transitions as though those were
observed laws. Proposition~\ref{prop:markov-reduction} also explains why
merely extending a fully observed common-model horizon can add nothing.

\begin{enumerate}[label=,leftmargin=0em,labelsep=4mm]
\item {{Process-aware MMD: compare populations of laws.}}
\end{enumerate}

\Cref{sec:population} identifies the interactions lost by low kernel
powers even when every individual law is known. Thus the identity
$\MMD_k^2(\delta_P,\delta_Q)=2[1-k(P,Q)]$ does not establish identification
of arbitrary populations. Recurrence can change this conclusion by changing
the represented object (Proposition~\ref{prop:pop-recurrent}); an ergodic
restriction provides another sufficient route
(Proposition~\ref{prop:pop-ergodic}). Neither gives a finite-data power
guarantee. Learning the kernel by minimizing MMD introduces a further issue:
a constant representation can erase the discrepancy and the predictive
signal together.

\begin{enumerate}[label=,leftmargin=0em,labelsep=4mm]
\item {{Direct dynamics fitting: match an observed law to a model.}}
\end{enumerate}

Fixing the discrepancy and varying the candidate dynamics avoids that
kernel-collapse mechanism. It still requires identifying observations:
Proposition~\ref{prop:hidden-orientation} shows that shorter blocks can
make two distinct mechanisms exactly indistinguishable. The empirical
criterion in \Cref{sec:prefix-rates} quantifies error for raw laws
estimated from independent trajectories. It supplies neither an automatic rate for fitted HMMs or overlapping windows nor a parameter-error bound without an inverse-identification condition. The separate structured bounds in \Cref{sec:dependent-estimation} require their own coverage, positivity and identification assumptions.

\begin{enumerate}[label=,leftmargin=0em,labelsep=4mm]
\item {{Operator dictionaries: share estimation structure.}}
\end{enumerate}

Conditional transport controls finite-state operator errors under the
coverage assumptions of Proposition~\ref{prop:conditional-operator}.
This supports fitting transitions rather than occupancy, but a similarity
between whole systems does not itself supply time-indexed observables.
Dictionary transfer additionally needs a common feature map and a specified
decoder. Spectral recovery requires further separation and conditioning;
neither the prefix-kernel theorem nor a spectral decomposition guarantees
that a fitted lag operator is a stochastic matrix. The experiments, therefore,
separate gains from sharing and compression from gains attributable to AOT.

\begin{enumerate}[label=,leftmargin=0em,labelsep=4mm]
\item {{Finite coding priors: specify which mechanisms are plausible.}}
\end{enumerate}

A declared program library and prior allocate evidence across mechanisms;
the finite-episode information limit (Theorem~\ref{thm:pop-information})
still constrains what observations can reveal. The finite-mixture comparator
applies to members of that library, without conferring universal-program
dominance. A mechanism shared across episodes or future steps must remain
shared in the predictive law. Repeatedly applying a posterior-averaged
transition matrix changes that model. Uniform-library, disfavored-mechanism
and omitted-family comparisons distinguish a useful model class from a
benefit of its code weights.

\section{Controlled Validation and Reproducibility}\label{sec:controlled-validation}

The numerical studies check finite identities in exact arithmetic, isolate
representation or observation mechanisms in controlled comparisons, and
evaluate forecasts at specified budgets. The protocols identify the law
families, comparators and solver settings for each comparison. Appendices
\ref{sec:methods}--\ref{sec:heterogeneous-symbolic-benchmark} give the
complete designs, evidence and sensitivity studies.

\paragraph{Statistical and reporting conventions}
For $s$ independent replicate-level values, the default descriptive 95\%
Student-$t$ half-width is $t_{0.975,s-1}\widehat\sigma/\sqrt{s}$.
Paired comparisons use within-replicate differences. Shared observations,
nested budgets and fixed regimes within a seed are aggregated or paired
as specified by each study. Overlapping windows in the environmental
series belong to one chronological test record. The tables identify the unit of replication,
Wilson intervals for rejection frequencies and any multiplicity adjustment.
The proved confidence radii for model parameters are reported separately
from descriptive intervals. Each study specifies its fitting and selection
data. Reported test outcomes are evaluated after configuration selection.
Timings describe the specified
operations on the recorded host and numerical environment. Readback
checkers recompute scores and validation winners from retained outputs;
the tests document internal verification. Appendix~\ref{sec:reproduction-index}
lists the protocols, execution records and data used in these checks.

Table~\ref{tab:empirical-outcomes} summarizes the principal controlled
comparisons. The complete grids and intervals accompany each study.

\begin{table}[H]
\caption{Selected outcomes at the stated observation budgets. Each row compares
methods within one design. Changes in model class or information budget are
identified with the corresponding comparison.}
\label{tab:empirical-outcomes}
\small

\centering
\begin{tabularx}{\textwidth}{m{3.1cm}<{\raggedright}LL}
\toprule
\textbf{Study} & \textbf{Controlled Design} & \textbf{Outcome and Comparator} \\
\midrule
Population discrimination (App.~\ref{sec:separating-tests}) & Centered depth-two witness at $h=0.08$. The primary unnormalized test uses 300 exact laws per group. & Rejection fractions were $0.045$ for ordinary squared overlap, $0.060$ for bicausal squared overlap and $1.000$ for multiscale RBF over 200 alternative trials. \\
Parity prediction (App.~\ref{sec:parity-study}) & Four contexts, 128 labeled systems and 45 observed episodes per system. & Raw overlap had mean squared loss $0.2508$, compared with $0.0040$ for the bicausal context product, parameter RBF and the oracle mask reference. \\
Predictive horizon (App.~\ref{sec:learning-experiments}) & Lead-two forecasting from 24-symbol histories using the same fitted HMM. & Bicausal Brier decreased from $0.252047$ at $H=1$ to $0.212958$ at $H=2$. Ordinary $H=2$ scored $0.212933$ and the direct fitted-HMM forecast scored $0.203826$. \\
Process fitting (App.~\ref{sec:direct-fitting-study}) & 1,024 binary episodes and the same 41 candidates. The stationary occupancy is common to the candidates. & Mean full-block KL was $0.0015$ for bicausal, $0.0013$ for ordinary, $0.0009$ for RBF-MMD and $0.0007$ for likelihood. \\
Discrepancy selection (App.~\ref{sec:mmd-selection}) & Translation mechanisms at 66 training episodes. Supervised selectors receive 66 independent validation episodes. & Mean excess Brier was $0.4564$ with subsampling MMD, $0.1295$ with validation NLL and $0.0749$ with tuned row counts. \\
Finite code prior (App.~\ref{sec:finite-code-study}) & Two training transitions. The code and uniform prior use the same 122-model library. & Code-minus-uniform mean excess Brier was $-0.074321$ for translations and $+0.144826$ for general affine mechanisms. \\
Shared operators (App.~\ref{sec:operator-dictionary-study}) & 32 observed transitions per held-out system, four features and four atoms. & Bicausal-feature MSE fell from $0.027147$ with independent fitting to $0.005373$ with shared operators. Ordinary and Bhattacharyya dictionaries scored $0.005327$ and $0.005170$. \\
Symbolic forecasting (App.~\ref{sec:heterogeneous-symbolic-results}) & Six families at $q=4$, $L=12$ and lead three. & Direct context forecasts had lower mean Brier than bicausal context kernels in all six families. In the HMM family, the direct fitted-HMM forecast scored $0.18258$ and the bicausal kernel on the same fitted HMM $0.21493$. \\
PM2.5 forecasting (App.~\ref{sec:additional-forecasting}) & Chronological split of one series for a binary event. & Depth-five bicausal Brier was $0.1694$, compared with $0.1583$ for Bhattacharyya and $0.1501$ for calibrated persistence. Logistic regression with richer continuous inputs scored $0.1322$. \\
\bottomrule
\end{tabularx}

\end{table}

The rational depth-two witness has ordinary squared MMD exactly zero and
bicausal squared MMD $3646438/5151650625$ at $\alpha=1/2$. The rejection
frequencies in Table~\ref{tab:empirical-outcomes} compare the finite-sample
power of the overlap-kernel tests with that of a predeclared multiscale
RBF test. On a separate grid, classical
covariance normalization amplifies a direction already present in the
bicausal features. The parity-learning study varies interaction order and
episode budget. It supplies the routing family and observation channel to
every method, with the finite parity mixture as a model-based comparator.

The hidden-process experiment varies predictive horizon at a fixed
lead-two target. It uses 24-symbol histories and 256 training, 256 validation
and 1024 independent test trajectories per seed. Across ten datasets, the paired
reduction from bicausal $H=1$ to $H=2$ is
$0.039089\pm0.003259$ (descriptive 95\% Student-$t$ half-width, nine degrees
of freedom). Ordinary $H=2$ ($0.212933$), Bhattacharyya $H=2$ ($0.212522$)
and belief-RBF ($0.212528$) are competitive. The last-symbol conditional
frequency baseline scores $0.212159$, and direct prediction from the same
fitted HMM has the lowest reported mean. The improvement from extending
the predictive law is consistent with the one-step information limit for
predictors whose input is that law alone. All predictive-law methods share
the training-only fitted HMM;
kernel width and ridge use validation-only selection over the same
20-point grid. Oracle-law results are separately labeled diagnostics.

The six-family study in Appendix~\ref{sec:heterogeneous-symbolic-benchmark}
asks whether predictive gains survive training-only prevalence and
persistence controls as memory and observation conditions change.
Tables~\ref{tab:training-reference-brier} and
\ref{tab:reference-skill-calibration} report scored references, paired
Brier differences, skill and calibration diagnostics. In the displayed
sparse-Markov and linear-Gaussian settings, small positive skill against
the estimated prevalence reference coexists with bicausal Brier means
above $0.25$. The direct context forecast has lower mean Brier than the
bicausal kernel in all six families. The family-to-assumption map in
Table~\ref{tab:benchmark-assumption-links} specifies what each comparison
examines and where the theorems do not apply.

The Beijing PM2.5 analysis is one descriptive binary-event diagnostic,
with chronological 2010--2012/2013/2014 train/validation/test splits. The
depth-five bicausal Brier score $0.1694$ exceeds Bhattacharyya's $0.1583$
and calibrated persistence's $0.1501$. A continuous-lag logistic baseline
has richer inputs and scores $0.1322$. Dependent windows from one series
are not independent replications, and these binary scores do not measure
continuous-concentration accuracy. The fixed-target alphabet control and
local Gram-matrix timings qualify this diagnostic without extending it to
other domains.

\section{Discussion}
\label{sec:discussion}

The evidence in Appendices \ref{sec:experiments} and \ref{sec:heterogeneous-symbolic-benchmark} can now be interpreted against
the population thresholds of \Cref{sec:population}, the sampling
criteria of \Cref{sec:prefix-rates}, and the predictive obstructions
of \Cref{sec:predictive-theory}. Together they explain why a valid
transport kernel may preserve relevant information yet offer little
statistical advantage, and why changing the observation representation or
sharing estimation structure can matter more than the kernel geometry.
\subsection*{Choosing a representation and estimation route}

Use a direct conditional forecast as the reference when a fitted model
already provides the target probability. When identifying a parametric
transition model, use likelihood or an ordered-block discrepancy at an
observation depth that distinguishes the candidate laws. Shared operator
dictionaries suit short records from related systems when they admit a
common feature map and a transferable operator family. A bicausal
prefix-overlap kernel is appropriate when the task requires a
filtration-sensitive RKHS on process laws. For population discrimination,
the interaction threshold guides the choice of kernel power, and covariance
normalization can amplify an available direction. The direct, ordinary,
probability-product and shrinkage controls address the corresponding
predictive or estimation task.

\begin{enumerate}[label=,leftmargin=0em,labelsep=4mm]
\item {{Information, representation and statistical signal.}}
\end{enumerate}

The results separate obstacles that occur at different stages of learning.
The finite-episode theorem limits the information available before observations
reveal the necessary contexts and resolve their noisy responses. The
hidden-process example shows that a fitted next-symbol law can discard
information needed for a longer-horizon target. The finite-tree thresholds are population identifiability thresholds, not finite-sample cutoffs. They
concern a later operation: even exact individual laws can have identical
population mean embeddings under an insufficient kernel power. Finally, the
small recurrent and exponential parity signals show that an identifying
representation can remain difficult to use statistically. Each stage therefore needs its own information or estimation check. The exact separation and the mixed empirical outcomes reflect the
different information requirements at those stages.

\begin{enumerate}[label=,leftmargin=0em,labelsep=4mm]
\item {{Equivalent metrics can retain different population interactions.}}
\end{enumerate}

Ordinary and bicausal prefix distances are uniformly equivalent at a fixed
discount, yet their population kernels have different minimum universal
powers. Metric equivalence on individual laws does not determine the
information retained by a population mean embedding. The two-step separating
population makes this distinction exact at a common horizon and polynomial
degree. Covariance normalization makes the available bicausal direction
useful in the controlled discrimination experiment, but generic Gaussian
kernels also distinguish the populations in these experiments. The
argument uses classical minimum kernels,
tensor products, finite-projection nonuniqueness, mixture dominance and
ergodic decomposition; higher-order filtration embeddings also predate this
work \cite{salvi2021}. The sharp powers and their separating example specify
what these tools imply for this process-law geometry.

\begin{enumerate}[label=,leftmargin=0em,labelsep=4mm]
\item {{Learning predictive representations and objectives.}}
\end{enumerate}

Pulling the overlap kernel back through a shared predictive-law estimator
provides a valid history kernel. Its usefulness depends on what that estimator
preserves for the target. Longer future laws resolve the constructed hidden
history obstruction, whereas a fully observed common Markov model reduces
exactly to one-step row total variation. Thus a longer nominal horizon alone
is not a source of additional information. In the hidden-process experiment,
other predictive kernels share the horizon benefit and direct prediction
from the fitted law is stronger. That direct forecast is an essential
comparator whenever an additional kernel stage uses the same law.

The training objective must also retain the relevant information. Unrestricted
subsampling MMD can make samples agree by selecting a constant kernel or
discarding predictive distinctions. Held-out prediction, proper conditional
likelihood, or appropriate restrictions on the kernel and representation can
exclude such solutions. MMD remains useful as a diagnostic or additional
stability term; the collapse example does not establish failure of every
constrained Kernel Flow method. Shared representations across systems or
targets different from the model's own conditional mean are natural settings
in which to assess the additional kernel stage.

\begin{enumerate}[label=,leftmargin=0em,labelsep=4mm]
\item {{Identifying dynamics and sharing operator structure.}}
\end{enumerate}

Conditional and ordered-block laws can distinguish dynamics that stationary
occupancy cannot. The exact orientation example specifies the observation
depth needed in one hidden family; likelihood and fixed-kernel MMD on the
same blocks can exploit the same information. Conditional transport bounds
control finite-state operator errors under common-state and coverage
assumptions. They do not establish spectral recovery or general robustness to misspecification, irregular sampling, or measurement noise. Corollary \ref{cor:approximately-markov} allows a stated uniform conditional-row bias, without certifying that assumption from a small fitting loss. Those questions
require separate analysis and experiments with matched likelihood,
transition-count and fixed-kernel comparators.

The operator experiments support transfer of shared structure into estimation
from short trajectories. Common coordinates are essential. At full span,
the tested orthogonal changes of basis give the same predictions; a feature
advantage must, therefore, arise through compression, regularization,
conditioning or prior information. Other predictive features share the
dictionary benefit, and the spectral-OT extension establishes no reliable
additional improvement. This concerns the specified prototype rather than
DOODL's full algorithm. Spectral estimation needs gap and conditioning
control, and improved dictionary prediction does not identify its atoms
uniquely as physical mechanisms.

\begin{enumerate}[label=,leftmargin=0em,labelsep=4mm]
\item {{Mechanism classes and coding priors.}}
\end{enumerate}

Known routing contexts, known noise and a library containing the parity
mechanism are favorable assumptions. Equal performance of coded and uniform
mask priors attributes their success to the structural model class. The
transition-model study separately shows that unequal code weights can help
favored mechanisms and hurt disfavored ones; an omitted-family control tests
failure of the library itself. A computable grammar, its lengths and its
scope must, therefore, be stated. The finite-mixture log-loss comparator
applies within that class, without computing Kolmogorov complexity or
inheriting universal Solomonoff dominance. For multistep prediction,
\Cref{sec:theory-to-applications} explains why the latent-program
posterior must evolve along hypothetical futures.

\begin{enumerate}[label=,leftmargin=0em,labelsep=4mm]
\item {{Sampling, recurrence and empirical scope.}}
\end{enumerate}

The R\'enyi criterion shows why Shannon entropy alone does not determine raw
empirical transport convergence. It is specific to the stated estimator
and independent-trajectory observation model. A structured fitted law can have a different rate. Theorem~\ref{thm:one-record-markov} gives one-record count and coverage bounds for finite chains; \Cref{sec:hmm-finite-history} treats positive hidden models. These results do not turn the raw-law theorem into a general dependent-window guarantee.
The fixed alphabet and sampling clock are part of the model. Likewise, the
recurrent construction changes the represented object from one episode to
an infinite process and is not claimed to be stationary at its fixed phase.
Characteristicness on stationary ergodic components is a separate sufficient
identifiability result, with no uniform finite-record error~guarantee.

The experiments isolate these issues in controlled finite systems and test
one public binary environmental forecasting task. The latter favors simpler
comparators and provides no evidence of broad AOT superiority. The matched
alphabet control in Appendix \ref{sec:alphabet-control} shows that retaining
more concentration levels helps only up to a point within this series;
it does not demonstrate generalization across domains. The timing study
in Appendix~\ref{sec:runtime-control} exposes costs that increase with the
number of histories and alphabet size. Positive
findings concern the specified population-discrimination experiment,
informative predictive horizons and shared estimation structure. Their
benefits must be distinguished from a unique advantage of bicausality,
prefix overlap or code weights.

\begin{enumerate}[label=,leftmargin=0em,labelsep=4mm]
\item {{Future work.}}
\end{enumerate}

The affine path-rank theorem covers nonbinary conditional simplexes and fixed-support tied mechanisms. Further questions include nonlinear parameter sharing, efficient tests exploiting the available directions, and finite-trajectory guarantees beyond the stated finite-state and positivity assumptions. Learned observation
partitions require observability analysis. Continuous-time limits also depend
on the sampling convention: the supporting diagnostics compare finite
Markov perturbations, continuous-time chains and Brownian increments with
maximal-agreement and Markov-testing results \cite{ernst2019,daskalakis2018}.
Broader applications should retain direct-predictor, likelihood,
probability-product and shrinkage controls, while testing misspecification
and measurement conditions beyond the supplied~families.

A broader predictive assessment would fix datasets and chronological splits
from Monash or TFB before tuning, use identical histories and forecast
horizons, fit observation partitions on training data only, and report
per-dataset loss and computational cost. A continuous-forecast comparison
would require an explicit decoding rule from finite symbols, including
within-bin uncertainty; the binary Brier scores here cannot be compared
directly with continuous forecast errors. WTK and time-augmented signature
kernels should receive the same histories and validation budgets; Chronos
and TimesFM should be identified by fixed checkpoints with their pretraining
information budget disclosed. No such broad benchmark, dedicated foundation
model evaluation, or COT-GAN training comparison is reported here.

\section{Conclusions}\label{sec:conclusion}

The mathematical results separate individual-law geometry, population
embedding and predictive sufficiency. On the stated full positive $q$-ary
depth-$H$ family, ordinary and bicausal prefix overlap have sharp minimum
powers $q^H-1$ and $(q-1)q^{H-1}$, with an exact binary separating
population. Affine path rank characterizes the changes
caused by fixed sparse support and parameter tying. Their individual-law
distances nevertheless admit a sharp uniform comparison. Raw independent-path
empirical estimation has a R\'enyi, rather than Shannon, criterion; structured
transition estimation from one dependent record has separate count-based
and occupancy guarantees. Positive finite-HMM filtering gives finite-history and model-perturbation bounds; a known full-rank emission matrix permits constructive transition estimation and expected law-error control from a dependent record. Conditional
transport and kernel perturbation connect these law errors to finite-state
operators, Gram matrices and regularized fixed-design predictions.

The experiments establish narrower empirical findings. The fixed lead-two
hidden-process study supports an informative predictive horizon, with
competitive ordinary AOT, Bhattacharyya and belief-RBF representations;
direct prediction from the same fitted HMM has the lowest reported mean
Brier score. The broader controlled comparisons vary sparse transitions,
variable memory, hidden observations, continuous latent dynamics and
quantization under specified information budgets. They separate law or
forecast estimation diagnostics from observed-target prediction and retain
unfavorable comparisons. The environmental-series diagnostic favors simpler
forecasts. These comparisons identify the effects of the tested
representations, fitted models and observation budgets.

Open questions include nonlinear parameter sharing, efficient interaction
representations, guarantees under weaker coverage or filtering assumptions,
and general estimation of unknown hidden models. The finite-state theorem
does not certify an arbitrary data-dependent observation map, and symbolic
diagnostics of continuous dynamics do not establish physical-state recovery.
Model misspecification and broader chronological application studies require
separate evidence. The complete proofs, methods and controlled studies in
Appendices \ref{sec:proofs}--\ref{sec:heterogeneous-symbolic-benchmark} support the stated conclusions without
extending them beyond their law families and observation regimes.

\vspace{6pt}

\section*{Supplementary Materials}
The following supporting information can be downloaded at \url{https://www.mdpi.com/article/10.3390/e28121358/s1}, Supplementary Materials S1 provide the exact-arithmetic calculations,
experimental programs and protocols, complete parameter grids, predictions,
permutation statistics, operator dictionaries, and supporting forecasting
and dynamical-system diagnostics. Raw observations or sufficient counts are
retained for the principal studies; the MMD and finite-code transition
episodes are regenerated from supplied seeds and deterministic generators.
Appendices \ref{sec:methods}--\ref{sec:heterogeneous-symbolic-benchmark} provide the full methods, tables and diagnostics. Appendix~\ref{sec:reproduction-index} indexes the numerical files by study. The S1 numerical directory contains execution records and data provenance; its README specifies dependencies and reproduction commands. A SHA-256 manifest identifies the supplied~files.

\section*{Author Contributions}
Conceptualization, B.H. and M.H.; Methodology, B.H., K.D. and M.H.; Software, B.H.; Validation, B.H. and M.H.; Formal analysis, B.H.; Investigation, B.H.; Writing---original draft, B.H., K.D. and M.H.; Writing---review and editing, B.H. and M.H.; Funding acquisition, K.D. All authors have read and agreed to the published version of the manuscript.%

\section*{Funding}
The article processing charge was paid by Gulf University for Science and Technology (GUST), P.O. Box 7207, Hawally 32093, Kuwait.

\section*{Institutional Review Board Statement}
Not applicable. The work contains mathematical analysis, synthetic experiments,
and analysis of a publicly available environmental time series; no human or
animal participants were recruited.

\section*{Informed Consent Statement}
Not applicable.

\section*{Data Availability Statement}
All code, saved results and generators supporting the findings are provided
in Supplementary Materials S1. The Beijing PM2.5 data are available from the UCI
Machine Learning Repository \cite{uci_pm25} under the Creative Commons
Attribution 4.0 license; the unchanged source archive and processing
provenance are included in the supplementary files.

\begin{samepage}
\section*{Acknowledgments}
Parts of this work were carried out while the first author was a resident
scholar at the Isaac Newton Institute for Mathematical Sciences, Cambridge, UK.

During the preparation of this manuscript, the authors used large language models (OpenAI Codex, Claude, and Gemini) under the authors’ direct supervision and iterative instruction. These tools assisted with drafting and editing the manuscript text, refining analysis code, checking the proofs, and cross-checking references. The authors designed and directed all prompts and critically reviewed and revised the AI-assisted output. They reviewed and edited the AI-assisted material within their area of contribution and verified the analyses and experiments for which they were responsible.
\end{samepage}

\section*{Conflicts of Interest}
The authors declare no conflict of interest.

\appendix
\appendixnumbering

\section{Proofs of the Principal Results}
\label{sec:proofs}
The proof details are collected here; all statements and hypotheses appear in the main~text.

\subsection{Proof of Theorem~\ref{thm:pop-threshold}}\label{proof:thm:pop-threshold}

\begin{proof}
Put $d_{\mathrm{br}}=2^{H-1}$. First we prove sufficiency.
The scalar kernel $h(x,y)=\min(x,y)$ is universal on
$I=[\varepsilon,1-\varepsilon]$: its sections contain the nonzero constant
$h(x,\varepsilon)=\varepsilon$ and the linear function
$h(x,1-\varepsilon)=x$, and their linear span contains continuous piecewise
linear functions with arbitrary knots in $I$. Such functions are uniformly
dense in $C(I)$. Reflection proves the same for
$\bar h(x,y)=\min(1-x,1-y)$.
Both $h-\varepsilon$ and $\bar h-\varepsilon$ are PSD (shifted Brownian
minimum kernels). Hence, for nonnegative integers $a,b$ with $a+b\ge1$,
the kernel $h^a\bar h^b$ contains as a positive PSD summand either
$\varepsilon^{a+b-1}h$ or $\varepsilon^{a+b-1}\bar h$.
It is, therefore, universal. Here and below ``contains'' means the difference
is PSD, which yields inclusion of the smaller kernel's RKHS in the larger
one via concatenation of feature maps.

Choose the $d_{\mathrm{br}}$ length-$H$ words $w_v=v0$, one for each
$v\in\{0,1\}^{H-1}$. Their root-to-leaf paths cover every node in
$\mathcal V_H$. Expand the $d_{\mathrm{br}}$th power of \eqref{eq:pop-finitekernel}.
One of its positive PSD summands, with coefficient $b_H^{d_{\mathrm{br}}}$, is the product
of the $d_{\mathrm{br}}$ word kernels indexed by these words. Regrouping factors by tree
node gives
\[
 b_H^{d_{\mathrm{br}}}\prod_{u\in\mathcal V_H}
 h(\theta_u,\theta'_u)^{a_u}
 \bar h(\theta_u,\theta'_u)^{c_u},\qquad a_u+c_u\ge1.
\]
Every scalar factor is universal, as proved above. Their finite tensor
product is universal on the product cube: finite sums of products of
continuous one-coordinate functions are dense by Stone--Weierstrass, and
each factor can be uniformly approximated in its scalar RKHS.
Thus $\kappa_H^{d_{\mathrm{br}}}$ is universal. Also $\kappa_H$ contains the positive
constant kernel $b_1\varepsilon$, since even one length-one word term
contains this constant. Expanding its powers shows that, for $r\ge d_{\mathrm{br}}$,
$\kappa_H^r$ contains $(b_1\varepsilon)^{r-d_{\mathrm{br}}}\kappa_H^{d_{\mathrm{br}}}$, so it too is
universal. A continuous universal kernel on a compact space is
characteristic: equal mean embeddings imply equal integrals of its RKHS
functions, then of all continuous functions, and hence equal measures.

For necessity, fix $\theta_v=1/2$ for $|v|<H-1$ and vary only the $d_{\mathrm{br}}$
last-level parameters. Index them by $j=1,\ldots,d_{\mathrm{br}}$. For
$z\in\{0,1\}^{d_{\mathrm{br}}}$, let $\theta_j=\varepsilon+(1-2\varepsilon)z_j$.
The first $H-1$ observations are uniform. At the final step,
\[
 \kappa_H(z,z')=1-\beta\,\operatorname{Ham}(z,z'),\qquad
 \beta=\frac{\alpha^{H-1}(1-2\varepsilon)}{d_{\mathrm{br}}}>0.
\]
Let $\Pi_+$ and $\Pi_-$ be the uniform measures on even and odd parity
vectors, respectively. They have equal marginals on every proper subset
of the $d_{\mathrm{br}}$ coordinates. For each fixed $z'$, the function
$\kappa_H(z,z')^r$ is a sum of functions depending on at most $r$
coordinates of $z$. Therefore, its expectations under $\Pi_+$ and
$\Pi_-$ agree when $r<d_{\mathrm{br}}$. Integrating this equality against the signed
endpoint population gives zero squared MMD. Its Hilbert norm being zero,
the full RKHS mean embeddings are equal, although the measures are distinct.
Thus the kernel is not characteristic and
cannot be universal. For every fixed $r$, choose $H$ with $2^{H-1}>r$;
the same finite family, extended deterministically, is a counterexample
in the space of infinite binary process laws.
\end{proof}

\subsection{Proof of Theorem~\ref{thm:pop-ordinarythreshold}}\label{proof:thm:pop-ordinarythreshold}

\begin{proof}
Write $N=2^H-1$ and use the first $N$ leaf masses as coordinates
$x\in\mathbb R^N$; the final leaf mass is $1-\sum_i x_i$.
The image $\Omega$ of $\Theta_H$ is a compact full-dimensional polytope:
The conditional constraints are the linear inequalities
$\varepsilon P([v])\le P([v1])\le(1-\varepsilon)P([v])$.
The uniform leaf distribution satisfies them strictly, so $\Omega$ has
nonempty interior. All leaf masses are at least $\varepsilon^H>0$.
The coordinate map and its inverse are continuous because all node
masses stay positive.

For sufficiency, expand $\kappa_{\mathrm{ord},H}^N$ and select the summand using
the first $N$ leaf coordinates once each. This is a positive multiple
of $\prod_{i=1}^N\min(x_i,x_i')$. It is universal on a box containing
$\Omega$ and bounded away from zero, by the scalar minimum-kernel and
tensor-product arguments above. Its restriction is universal on
$\Omega$: extend any continuous function on the compact subset
$\Omega$ to the box and approximate it there. The positive constant
summand of $\kappa_{\mathrm{ord},H}$ then handles all powers $r\ge N$.

For necessity, every cylinder mass is an affine linear functional of
$x$. The feature expansion of $\kappa_{\mathrm{ord},H}^r$ consists of products
of thresholds in at most $r$ such functionals. There are finitely many
tuples of these functionals. If $r<N$, for each tuple $S$ choose a
nonzero vector $v_S$ in the nullspace of its linear part $A_S$.
Choose a nonzero smooth function $g$ with compact support in the interior
of $\Omega$ and set
\[
 f=\prod_S(v_S\cdot\nabla)g.
\]
This $f$ is not identically zero. Indeed, the Fourier multiplier of the
differential operator is a nonzero polynomial; the continuous Fourier
transform of nonzero $g$ is nonzero on an open set, where that polynomial
cannot vanish everywhere. Also $\int f=0$.
For every tuple $S$, the signed measure $f(x)\,dx$ pushes forward to
zero under $A_Sx$: factor out $v_S\cdot\nabla$ and integrate by parts
against a smooth function of $A_Sx$. Its directional derivative vanishes
since $A_Sv_S=0$. Equality against smooth test functions determines the
finite pushforward measure, so all its bounded measurable integrals
also vanish.

Let $u$ be the uniform probability density on $\Omega$. For sufficiently
small $c>0$, $u+cf$ and $u-cf$ are distinct probability densities.
They have identical pushforwards under all the chosen tuples of cylinder
functionals, hence identical mean features for $\kappa_{\mathrm{ord},H}^r$.
The kernel is not characteristic and, therefore, not universal.
\end{proof}

\subsection{Proof of Proposition~\ref{prop:pop-signal}}\label{proof:prop:pop-signal}
\begin{proof}
\textls[-25]{Write $\chi(z)=(-1)^{\sum_i z_i}$ and let $U$ be uniform on the cube.
The signed measure $\Pi_+-\Pi_-$} has density $2\chi$ relative to $U$.
For two independent uniform vectors, their coordinatewise XOR is uniform
and $\chi(z)\chi(z')=\chi(z\mathbin{\mathrm{xor}}z')$.
\textls[--15]{Thus the MMD squared is four times the degree-$d_{\mathrm{br}}$ Fourier coefficient
of the kernel as a function of this XOR, proving
\eqref{eq:pop-allpowers}. Finite differences annihilate polynomials of
degree less than $d_{\mathrm{br}}$ and give $d_{\mathrm{br}}!\beta^{d_{\mathrm{br}}}$ at degree $d_{\mathrm{br}}$, which proves
\eqref{eq:pop-firstsignal}. The exponential coefficient factors over
coordinates, each contributing} $(1-e^{-\eta\beta})/2$, proving
\eqref{eq:pop-gaussiansignal}.
\end{proof}

\subsection{Proof of Theorem~\ref{thm:affine-component-threshold}}
\label{proof:thm:affine-component-threshold}
\begin{proof}
Each scalar factor $h_j(\theta,\theta')=
\min\{\ell_j(\theta),\ell_j(\theta')\}$ is PSD by its threshold feature
representation. Moreover, $h_j-\varepsilon$ is PSD, since it is the minimum
kernel of the nonnegative forms $\ell_j-\varepsilon$. Products and positive
sums are PSD, so all the displayed kernels and their integer powers are
continuous PSD kernels.

Suppose $r\ge r_*$. Choose $r$ components, repeating any component if
necessary, whose combined coefficient vectors span $\mathbb R^D$.
In the expansion of $K^r$, their product occurs with a strictly positive
coefficient. Choose $D$ factors in that product with independent coefficient
vectors, say $j_1,\ldots,j_D$. Expanding every other factor as
$\varepsilon+(h_j-\varepsilon)$ shows that the product contains a positive
multiple of
\[
 L(\theta,\theta')=\prod_{i=1}^D
     \min\{\ell_{j_i}(\theta),\ell_{j_i}(\theta')\}
\]
as a PSD summand. Here ``contains'' means that subtraction leaves a PSD
kernel. Concatenating feature maps gives inclusion of the smaller kernel's
RKHS in that of the larger~one.

The affine map
$F(\theta)=(\ell_{j_1}(\theta),\ldots,\ell_{j_D}(\theta))$ is injective
and is a homeomorphism from $\Omega$ onto its compact image in
$[\varepsilon,M]^D$. The scalar minimum kernel is universal on the positive
interval $[\varepsilon,M]$: its sections span constants, linear functions
and continuous piecewise linear functions with arbitrary knots. Its finite
tensor product is universal on the box by Stone--Weierstrass and scalar
approximation. Restriction to the compact image of $F$ preserves
universality, by continuous extension from that image to the box.
Consequently $L$, and hence $K^r$, is universal on $\Omega$.
Universality on a compact space implies characteristicness, since equality
of mean embeddings then gives equality of integrals of all continuous
functions and, therefore, equality of Borel probability measures.

For necessity, suppose $r<r_*$. For each ordered tuple
$S=(C_1,\ldots,C_r)$, let $A_S$ have as rows all coefficient vectors of
the forms occurring in those components. Its rank is less than $D$.
Choose a nonzero $v_S\in\ker A_S$. There are finitely many tuples.
Choose a nonzero real $g\in C_c^\infty(\Omega^\circ)$ and put
\[
 f=\prod_S(v_S\cdot\nabla)g.
\]
These constant-coefficient directional derivatives commute. The resulting
compactly supported smooth function is not identically zero: its Fourier
transform is the product of the Fourier transform of $g$ with a nonzero
polynomial, and that polynomial cannot vanish on the open set where the
continuous Fourier transform of $g$ is nonzero. Also $\int f=0$.

For a fixed $S$, factor out $v_S\cdot\nabla$ and integrate by parts
against any smooth function of $A_S\theta+c_S$. The derivative of that
function along $v_S$ vanishes because $A_Sv_S=0$. Thus the pushforward
of $f(\theta)\,d\theta$ under the affine projection
$A_S\theta+c_S$ is zero. Testing against smooth functions determines this
finite compactly supported signed measure, so its integrals against all
bounded measurable functions vanish as well.

Let $u=1/\operatorname{vol}(\Omega)$ be the uniform density on $\Omega$.
For sufficiently small $t>0$, $u+tf$ and $u-tf$ are distinct nonnegative
probability densities. Every product term in $K^r(\theta,\theta')$,
with $\theta'$ fixed, is a bounded function of one of the affine
projections just considered. Hence its integral against $f$ is zero.
Summing the finitely many terms and integrating again shows that the
squared MMD between these two populations is zero. Thus $K^r$ is not
characteristic and cannot be universal.

If all coefficient vectors span $\mathbb R^D$, select a basis among them
and one component containing each basis vector; at most $D$ components
suffice. Otherwise, a nonzero vector annihilates every form's linear part.
Two nearby parameter points along that vector inside $\Omega^\circ$ have
identical values of all forms and, therefore, identical kernel features.
This also proves the asserted pointwise nonidentifiability when $r_*=\infty$.
\end{proof}

\subsection{Proof of Corollary~\ref{cor:qary-interaction-thresholds}}
\label{proof:cor:qary-interaction-thresholds}
\begin{proof}
Use the first $q-1$ conditional probabilities at each node as independent
coordinates; the last is one minus their sum. The parameter domain is a
compact full-dimensional product of truncated simplexes, of total dimension
$q^H-1$. Every allowed conditional is affine and at least $\varepsilon$.
The bicausal kernel, therefore, satisfies the affine component theorem, with
components given by allowed paths.

For the lower bound, project coefficient vectors onto the coordinates at
the $q^{H-1}$ last-level nodes. This subspace has dimension
$(q-1)q^{H-1}$. Each path contributes at most one coefficient vector
nonzero in this subspace, so $r$ paths cannot span it if
$r<(q-1)q^{H-1}$.

For the matching upper bound, at each last-level node select the $q-1$
terminal paths ending in its first $q-1$ outgoing edges. Their coefficient
vectors span all last-level coordinates. If $H\ge2$, every earlier
outgoing edge lies on one of these paths: extend that edge to any
last-level node and then take a selected final edge. Thus the paths also
span every earlier node's conditional coordinates. At $H=1$, the selected
$q-1$ edges already form a basis. The minimum path rank count is exactly
$(q-1)q^{H-1}$.

For ordinary overlap, use leaf masses as coordinates instead. Write
$N=q^H-1$, use the first $N$ leaf masses as $x\in\mathbb R^N$, and write
the last as $1-\sum_i x_i$. The image of the conditional domain is the
polytope specified by nonnegative leaf masses summing to one and
\[
 P([va])\ge\varepsilon P([v])
 \quad\text{for every node $v$ before depth $H$ and every child $a$.}
\]
These are affine inequalities in the leaf coordinates. The uniform leaf
distribution satisfies every conditional inequality strictly because
$\varepsilon<1/q$, so the image is full-dimensional in the leaf simplex.
Every leaf mass is at least $\varepsilon^H$, and all ancestor masses are
positive. Consequently, the conditional-to-leaf map and its inverse,
obtained by cylinder ratios, are~continuous.

Every ordinary overlap component is the scalar minimum of an affine
cylinder-mass functional. In the affine component theorem, each component,
therefore, contains just one vector; fewer than $N$ components cannot
span $\mathbb R^N$. The first $N$ leaf functionals do span it, and all
their weights are positive. The ordinary threshold is exactly $N$.
Universality and characteristicness transfer through the displayed
homeomorphism. The proof uses positivity of the weights, not their
particular discount-dependent values.
\end{proof}

\subsection{Proof of Corollary~\ref{cor:pruned-tree-threshold}}
\label{proof:cor:pruned-tree-threshold}
\begin{proof}
Use independent conditional-simplex coordinates at every nonterminal
node. At a node with $s_v$ children, its $s_v$ outgoing coefficient
vectors are $e_1,\ldots,e_{s_v-1},-\sum_i e_i$ in that node's coordinate
block. Any $s_v-1$ distinct vectors form a basis, and fewer cannot span.
For $s_v=1$, the edge vector is zero. Different nodes have disjoint blocks.
Thus a collection of terminal paths spans precisely when it visits at
least $s_v-1$ distinct outgoing children at every nonterminal node.

Induct from the leaves. Each child with $n_{va}>0$ requires at least
$n_{va}$ paths entering its subtree, and those choices already visit
exactly that collection of children at $v$. If their number is smaller
than $s_v-1$, at least one additional path must enter each of
$s_v-1-\#\{a:n_{va}>0\}$ other child subtrees. This is a lower bound
equal to \eqref{eq:pruned-tree-recursion}. It is attained by taking optimal
collections in the positive-count child subtrees and one arbitrary terminal
path in each necessary additional subtree. The zero-count subtrees have
no further coordinate requirements. This proves the recursion and hence,
by the affine component theorem, the exact threshold at the root.
\end{proof}

\subsection{Proof of Theorem~\ref{thm:pop-information}}\label{proof:thm:pop-information}
\begin{proof}
Condition first on the full sequence of contexts, whose distribution is
common to both hypotheses. Group the responses by context $j$ and let
$f_{j,0},f_{j,1}$ be their two probability mass functions conditional on
$Z_j=0,1$. Put $m_j=(f_{j,0}+f_{j,1})/2$ and
$a_j=(f_{j,0}-f_{j,1})/2$. Expanding the parity-restricted mixture gives
the exact conditional densities
\[
 q_+=\prod_jm_j+\prod_ja_j,\qquad
 q_-=\prod_jm_j-\prod_ja_j.
\]
Their total variation is
\[
 \frac12\sum_{\text{responses}}2\left|\prod_ja_j\right|
 =\prod_j\sum|a_j|
 =\prod_j\operatorname{TV}(f_{j,0},f_{j,1})
 =\prod_j\tau_{N_j}(\varepsilon).
\]
Average over the common context sequence; the expression depends only
on its counts, proving \eqref{eq:pop-information}.
Since $0\le\tau_\ell\le1$ and $\tau_0=0$, coverage is necessary.
With noiseless observations $\tau_\ell=1$ for every $\ell\ge1$.
The density difference has the sign of $\prod_ja_j$, and each $a_j$
has the sign favoring the majority bit when $\varepsilon<1/2$.
Any tie makes the two parity likelihoods equal, proving the Bayes-rule
claim.
\end{proof}

\subsection{Proof of Proposition~\ref{prop:pop-recurrent}}\label{proof:prop:pop-recurrent}
\begin{proof}
At depth $jL_{\mathrm{cyc}}+s$, $j\ge0$, $1\le s\le L_{\mathrm{cyc}}$, the sequential overlap is
$\rho^j$ for $s\le m$ and $\rho^{j+1}$ for $s=L_{\mathrm{cyc}}$. Summing the geometric
weights first within and then over cycles gives \eqref{eq:pop-recurrent}.
Expanding the reciprocal of its denominator yields the nonnegative
constant $1-\alpha^m$ and strictly positive coefficients of all positive
powers of $\rho$. In particular it
contains a positive multiple of $\rho^{d_{\mathrm{br}}}$. The latter contains a positive
multiple of the tensor product of the $d_{\mathrm{br}}$ scalar Bernoulli-overlap kernels
$1-|\theta_j-\theta'_j|$. Each scalar kernel is universal by the same
minimum-kernel argument used above. Thus $\rho^{d_{\mathrm{br}}}$, and, therefore, the
recurrent kernel, is universal.

On endpoint vectors $\rho=1-\gamma h$, where $h$ is Hamming distance.
With $B=1-t$ and $C=t\gamma$, rewrite
$\kappa_{\rm rep}=1-\alpha^{-1}+B/[\alpha(B+Ch)]$.
The constant vanishes in the parity Fourier coefficient. The identity
\[
 \sum_{j=0}^{d_{\mathrm{br}}}\frac{(-1)^j\binom{d_{\mathrm{br}}}{j}}{B+Cj}
 =\int_0^\infty e^{-Bx}(1-e^{-Cx})^{d_{\mathrm{br}}}\,dx
 =\frac{d_{\mathrm{br}}!C^{d_{\mathrm{br}}}}{\prod_{j=0}^{d_{\mathrm{br}}}(B+Cj)}
\]
and multiplication by $4B/(\alpha2^{d_{\mathrm{br}}})$ prove
\eqref{eq:pop-recurrent-signal}.
\end{proof}

\subsection{Proof of Proposition~\ref{prop:pop-ergodic}}\label{proof:prop:pop-ergodic}
\begin{proof}
For a word $w$ of length $k$, the bicausal feature component is
\[
 \Psi(P)_w(u)=\sqrt{(1-\alpha)\alpha^{k-1}}
 \prod_{s=1}^k\mathbf1\{u_s\le P(w_s\mid w_{<s})\}.
\]
Its integral over $[0,1]^k$ is
$\sqrt{(1-\alpha)\alpha^{k-1}}P([w])$.
The feature map is Borel measurable into a separable Hilbert direct sum
and has norm one, so all population means are well-defined Bochner
integrals. Equal population mean features imply, by integrating each
component, equal barycenter probabilities for every cylinder $[w]$.
Thus the barycenter path laws are equal. The uniqueness part of the
classical ergodic decomposition theorem identifies a probability measure
on stationary ergodic components from this barycenter. Hence the two
populations coincide.

Equivalently, Birkhoff's theorem gives a Borel reconstruction map which
assigns to a path its limiting empirical frequencies of all finite
words whenever they determine a stationary law. Under every stationary
ergodic law $P$, that map equals $P$ almost surely. Applying it to a
barycenter with mixing population $\Pi$ recovers $\Pi$, which proves
injectivity directly. For ordinary overlap, integrate the scalar
threshold feature $\mathbf1\{u\le P([w])\}$ and use the same argument.
\end{proof}

\subsection{Proof of Theorem~\ref{thm:sharp-discounted-comparison}}\label{proof:thm:sharp-discounted-comparison}
\begin{proof}
Write $\delta_k=\TV(P_k,Q_k)$, $\delta_0=0$, and
$e_s=\mathbb E_{X\sim P}[\TV(P(\cdot\mid X_{<s}),Q(\cdot\mid X_{<s}))]$.
Choose arbitrary conditional versions at null histories. The law
$R_s(h,a)=P_{s-1}(h)Q(a\mid h)$ satisfies
\[
 e_s=\TV(P_s,R_s)
 \le\TV(P_s,Q_s)+\TV(Q_s,R_s)=\delta_s+\delta_{s-1}.
\]
The synchronous maximal-diagonal coupling has depth-$k$ disagreement
probability at most $\sum_{s\le k}e_s$. Hence
\[
 W_{\bc,\alpha}\le\sum_{s\ge1}\alpha^{s-1}e_s
 \le\sum_{s\ge1}\alpha^{s-1}(\delta_s+\delta_{s-1})
 =\frac{1+\alpha}{1-\alpha}W_{\mathrm{ord},\alpha}.
\]
The lower bound follows by restricting the coupling set. For padded laws,
choose the common deterministic padding conditional also at null histories
after time $H$, giving $e_s=0$ for $s>H$. Prefix TV is nondecreasing, so the increments
$\Delta_j=\delta_j-\delta_{j-1}$ are nonnegative. Interchanging finite sums,
\[
 W_{\mathrm{ord},\alpha}=\sum_{j=1}^H\alpha^{j-1}\Delta_j,\quad
 W_{\bc,\alpha}\le\sum_{j=1}^H\alpha^{j-1}
 \left(1+2\sum_{r=1}^{H-j}\alpha^r\right)\Delta_j
 \le C_{\alpha,H}W_{\mathrm{ord},\alpha}.
\]

For sharpness, fix $H\ge2$, $0<p<1$, set
$\epsilon=p^{H-1}/10$ and $b=(1+\epsilon)/2$.
On each initial branch $z\in\{0,1\}$, consider the paths
$(z,0^r,1^{H-1-r})$, $0\le r\le H-1$.
Define two tail components: both put mass $b(1-p)p^r$ on each
$r<H-1$ path, while the large component puts $bp^{H-1}$ on the
all-zero tail and the small component puts $bp^{H-1}-\epsilon$ there.
These masses are positive and the component totals are, respectively,
$(1+\epsilon)/2$ and $(1-\epsilon)/2$.
Let $P$ have the small component on branch zero and the large on branch
one, and let $Q$ interchange the branches; pad by zeros after $H$.
Only the two surviving zero spines have different prefix masses, so
$\delta_k=\epsilon$ for $1\le k\le H$.
At each escape, the sequential common mass is the ordinary common mass
minus $\epsilon(1-p)$ on either branch. Thus
\[
 1-S_k^{\bc}=\epsilon[1+2(k-1)(1-p)],\quad
 W_{\mathrm{ord},\alpha}=\epsilon,\quad
 \frac{W_{\bc,\alpha}}{W_{\mathrm{ord},\alpha}}
 =1+2(1-p)\sum_{s=1}^{H-1}\alpha^s.
\]
Sending $p\downarrow0$ proves finite-horizon sharpness, then
$H\to\infty$ proves the infinite-horizon constant. The lower constant
is attained by laws differing only at time one with a common
deterministic future.
\end{proof}

\subsection{Proof of Theorem~\ref{thm:exact-prefix-mean-scaling}}\label{proof:thm:exact-prefix-mean-scaling}
\begin{proof}
For each fixed prefix $w$, its empirical frequency is a binomial
proportion. The scalar central limit theorem, together with uniform
integrability from its bounded scaled second moment, yields
\[
 \sqrt n\,\E|\widehat P_n(w)-P(w)|
 \longrightarrow\sqrt{2/\pi}\sqrt{P(w)(1-P(w))}.
\]
Jensen's inequality also gives
$\sqrt n\,\E|\widehat P_n(w)-P(w)|
\le\sqrt{P(w)(1-P(w))}$.
Multiply by $a_k/2$ and sum. If $S_\alpha(P)$ is finite,
dominated convergence proves \eqref{eq:exact-prefix-mean-scaling}.
If it is infinite, finite-prefix truncation followed by Fatou's lemma
gives divergence to infinity. A non-Dirac law has a prefix with
probability strictly between zero and one, making the finite limit
positive. The bicausal statements follow from
Theorem~\ref{thm:sharp-discounted-comparison}.
\end{proof}

\subsection{Proof of Corollary~\ref{cor:renyi-threshold}}\label{proof:cor:renyi-threshold}
\begin{proof}
For $p_{\max}=\max_i p_i<1$,
\[
 \sqrt{1-p_{\max}^k}\,Z^k
 \le\sum_{|w|=k}\sqrt{P(w)(1-P(w))}\le Z^k.
\]
The criterion, therefore, follows from a geometric series.
At $\alpha Z=1$, the expected TV at level $k$ is at most
$\min(1,Z^k/(2\sqrt n))$.
Truncating at $k_n=\lceil\log n/(2\log(1/\alpha))\rceil$
gives $O(k_n/\sqrt n)$ for the initial levels and $O(n^{-1/2})$
for the remaining geometric tail.

For the lower bound, let $p_{\min}=\min_i p_i>0$ and
$k_n'=\lfloor\log n/\log(1/p_{\min})\rfloor$.
For $k\le k_n'$ all prefixes have $nP(w)\ge1$.
If $Y\sim\operatorname{Bin}(n,p_w)$ with $p_w=P(w)$ and
$v=np_w(1-p_w)$, then $v\ge1-p_{\max}>0$ and
\[
 \E(Y-np_w)^4=3v^2+v[1-6p_w(1-p_w)]
 \le\left(3+\frac{1}{1-p_{\max}}\right)v^2.
\]
Paley--Zygmund applied to $(Y-np_w)^2$ gives
$\E|Y-np_w|\ge c\sqrt v$, with $c>0$ depending only on $p$.
Consequently, the expected level-$k$ TV is bounded below by
$c'Z^k/\sqrt n$. Each of the $k_n'$ retained depths contributes
a positive constant times $n^{-1/2}$ when $\alpha Z=1$.
This proves the ordinary lower bound; the sharp metric comparison
transfers both bounds to the bicausal~distance.
\end{proof}

\subsection{Proof of Proposition~\ref{prop:conditional-operator}}\label{proof:prop:conditional-operator}
\begin{proof}
\textls[--15]{A mismatch at the first future symbol costs one, so every coupling has
expected cost at least the total variation of the first marginals. Couple
maximally whenever the pasts agree. The probability of a new mismatch at time
$t+1$ is at most $\mathbb E_{A,x}\Delta_{\mathrm{row}}(X_t)$, and its cost is $\alpha^t$.
Summing proves the upper bound. Stationarity proves its averaged version.
The coverage condition gives $\Delta_{\mathrm{row},*}\le\varepsilon/m$. The total-variation
duality bound gives} $\|(A-B)f\|_\infty\le2\|f\|_\infty\Delta_{\mathrm{row},*}$.
Use the telescoping identity for $A^t-B^t$ and the sup-norm contraction of
Markov operators for the last claim.
\end{proof}

\subsection{Proof of Theorem~\ref{thm:one-record-markov}}\label{proof:one-record-markov}
\begin{proof}
For a row $i$ and a subset $S\subseteq\mathcal S$, let
$M_t=\sum_{s<t}\ind\{X_s=i\}[\ind\{X_{s+1}\in S\}-A_i(S)]$.
With $N_i(t)=\sum_{s<t}\ind\{X_s=i\}$, conditional Hoeffding's lemma gives
\[
 Z_t=\exp\{\xi M_t-\xi^2N_i(t)/8\},\qquad \E Z_t\le1,
\]
for every real $\xi$. In fact, $Z_t$ is a nonnegative supermartingale for
the observed filtration. Stop it when the $k$th transition out of $i$ has
been observed, or at time $T$ if that visit has not occurred. Optional
stopping at this bounded time and the exponential Markov inequality~give
\[
 \Pr\{N_i\ge k,\ |M_{\tau_k}|\ge kx\}\le2e^{-2kx^2}.
\]
The stopping rule counts the $k$th exit at the time its destination
$X_{s+1}$ is observed. Thus the stopping time uses the observed-state
filtration through that time, and the bound applies without conditioning
on the final number of exits. Apply this inequality for $1\le k\le T$, each of the $d_{\mathrm{obs}}$ rows, and
all $2^{d_{\mathrm{obs}}}$ subsets, with $x_k$~=~$\sqrt{L_T/(2k)}$. The union bound is
$\delta_r$. Since TV is the maximum subset discrepancy, the empirical row
$N_{i\cdot}/N_i$ has TV error at most $x_{N_i}$ on this event.
The estimator is its mixture with $u_i$, whose extra TV error is at most
$\lambda_s/(N_i+\lambda_s)$. Empty rows have the trivial bound one.

\textls[-15]{For coverage, split times $0,\ldots,T-1$ into $m$ residue classes and
omit the first time in each class. For residue $r$, the remaining count is
$L_r=\lfloor(T-1-r)/m\rfloor\ge\lfloor T/m\rfloor-1$.
Successive state indicators on this skeleton have conditional success
probability at least $c$ by \eqref{eq:markov-minorization}. The elementary
multiplicative Chernoff argument for adapted Bernoulli variables, therefore,
gives probability at most $e^{-cL_r/8}$ that fewer than $cL_r/2$ visits
occur. For completeness, for $\theta>0$}, its conditional exponential moment
is at most $1-c+ce^{-\theta}$, so iteration and exponential Markov give the
usual Bernoulli lower-tail bound; $e^{-cL_r/8}$ is conservative at a
one-half deviation. Union over rows and residues. Since
$\sum_r L_r=T-m$, all $N_i\ge c(T-m)/2$ except on the displayed
$\delta_c(T)$ event. Combining this with the row event proves the uniform
bound and its sufficient sample-length condition.

Finally write $A^m=d_{\mathrm{obs}}c\,\boldsymbol1 u^\top+(1-d_{\mathrm{obs}}c)R$, where $u$ is uniform
and $R$ is stochastic (the case $d_{\mathrm{obs}}c=1$ is immediate). The TV contraction
of $R$ yields the claimed mixing bound by iteration and the remaining
fewer-than-$m$ Markov steps. Positivity of $A^m$ makes the finite chain
irreducible and aperiodic; the proof of coverage never requires stationary~initialization.
\end{proof}

\subsection{Proof of Proposition~\ref{prop:kernel-ridge-perturbation}}\label{proof:kernel-ridge-perturbation}
\begin{proof}
Triangle inequalities give an error of at most $2\varepsilon$ between the two
law distances. The ordinary distance is at most the bicausal one, so the
same argument applies to both. The overlap map has Lipschitz constant one
and $x\mapsto e^{-\gamma x}$ has Lipschitz constant $\gamma$ on $[0,1]$.
Both kernel values lie in $[0,1]$. A matrix with $n^2$ entries bounded by
$\eta$ has operator norm at most $n\eta$.

Put $R=(G+n\lambda_R I)^{-1}$ and
$\widehat R=(\widehat G+n\lambda_R I)^{-1}$. PSD gives both resolvent norms
at most $(n\lambda_R)^{-1}$. Kernel values bounded by one imply
$\|k_z\|_2,\|\widehat k_z\|_2\le\sqrt n$,
$\|k_z-\widehat k_z\|_2\le\sqrt n\eta$ and $\|y\|_2\le\sqrt nM$.
Use
\[
 \widehat f-f=(\widehat k_z-k_z)^\top\widehat R y
                 +k_z^\top(\widehat R-R)y,\qquad
 \widehat R-R=\widehat R(G-\widehat G)R.
\]
The two terms are bounded by $M\eta/\lambda_R$ and
$M\eta/\lambda_R^2$. Clipping is nonexpansive, and squared binary loss on
$[0,1]$ is two-Lipschitz in its prediction.
\end{proof}

\subsection{Proof of Corollary~\ref{cor:approximately-markov}}\label{proof:approximately-markov}
\begin{proof}
Center each active subset indicator at its true conditional probability
$p_t(S\mid X_{0:t})$. The same supermartingale proof bounds the discrepancy
between the empirical row and the average of these true conditional rows
by $x_{N_i}$ in TV. That average is within $b_{\mathrm{mis}}$ of $A_i^\circ$ by convexity
of TV. Smoothing adds at most $\lambda_s/(N_i+\lambda_s)$.
The separate conditional $m$-step assumption gives the identical skeleton
coverage argument. At every future history ending in $i$, its true next
row is then at most $2b_{\mathrm{mis}}+x_{N_i}+\lambda_s/(N_i+\lambda_s)$ from the fitted
row. Couple maximally while histories agree. The probability of a first
mismatch at future time $t+1$ is at most this common row-error bound, and
its cost is $\alpha^t$. Summing the geometric costs and then adding the
padding tail proves the result.
\end{proof}

\subsection{Proof of Theorem~\ref{thm:hmm-forgetting}}
\label{proof:thm:hmm-forgetting}
\begin{proof}
We first record the elementary projective estimates, including their
constants. For positive probability vectors $p,z$, write
$R=\exp(d_{\rm H}(p,z))$ and let $a=\min_i p_i/z_i$ and
$c=\max_i p_i/z_i$, so $c/a=R$ and $a\le1\le c$.
The convex chord bound for $|u-1|$ on $[a,c]$, integrated against $z$,
gives
\[
 \operatorname{TV}(p,z)
 \le\frac{(1-a)(c-1)}{c-a}
 \le\frac{\sqrt R-1}{\sqrt R+1}
 =\tanh\bigl(d_{\rm H}(p,z)/4\bigr).
\]
The middle inequality follows by substituting $c=Ra$ and maximizing over
$1/R\le a\le1$, whose maximum is attained at $a=R^{-1/2}$; the case
$R=1$ follows by continuity.

Every entry of $A$ lies in $[m,M]$. To prove its contraction without an
unproved filtering theorem, take positive vectors $x,z$, put
$u_i=\log(x_i/z_i)$ and $x_i(t)=z_i e^{tu_i}$. For an output coordinate
$j$, the derivative of $\log(A^\top x(t))_j$ is an average of $u_i$ under
weights
\[
 \pi_i^{(j)}(t)=\frac{A_{ij}x_i(t)}{\sum_s A_{sj}x_s(t)}.
\]
For any $j,k$, the range of the likelihood ratios of
$\pi^{(j)}(t)$ and $\pi^{(k)}(t)$ has quotient at most $(M/m)^2$.
The preceding TV estimate gives
$\operatorname{TV}(\pi^{(j)}(t),\pi^{(k)}(t))\le\frac{M-m}{M+m}=\rho_A$.
For any real vector $u$, the difference of its averages under two
probability laws is at most their TV times $\max u-\min u$.
Integrating the derivative difference from zero to one yields
\[
 d_{\rm H}(A^\top x,A^\top z)\le\rho_A d_{\rm H}(x,z).
\]
Multiplication by one common positive emission vector and subsequent
normalization leave $d_{\rm H}$ unchanged, proving the same contraction
for every $F_{\eta,y}$.

For arbitrary initial probability vectors, including boundary points,
each coordinate of $A^\top\mu$ and $A^\top\nu$ lies in $[m,M]$.
Their first updated beliefs consequently have projective distance at most
$D_A=2\log(M/m)$. They are strictly positive, so the contraction can be
iterated for the other $L-1$ observations. The TV estimate proves
\eqref{eq:hmm-filter-forgetting}.

The future observation law is a probability channel applied to the current
hidden belief. The channel contracts TV on every finite prefix and on the
complete future path space. The weighted prefix-TV identity then gives the
ordinary bound, and Theorem~\ref{thm:sharp-discounted-comparison} gives the
bicausal bound. For a window $Y_{t-L+1:t}$, start the full-past filter at
$\nu=\operatorname{Law}(S_{t-L}\mid Y_{-\infty:t-L})$. Conditional independence
justifies the same $L$ updates on the observed word. Uniformity in $\nu$
gives the full-past comparison almost surely.

For comparison at future horizon $H$, the two exact $H$-prefix laws can
first be padded in the same way. Their ordinary distance is at most $v_L$,
and their bicausal distance is at most $C_{\alpha,H}v_L$ by the finite
comparison theorem. The true future law is within $\alpha^H$ of its own
padded law in either distance: couple their first $H$ symbols identically
and then use the full law and deterministic padding. This coupling is
bicausal for this particular identical-prefix comparison. The metric
triangle inequality proves \eqref{eq:hmm-known-prefix-bound}.

Finally, a $[0,1]$-valued measurable function of the future has expectation
difference at most the TV distance. For a binary target, the standard
conditional squared-loss projection identity makes excess Bayes risk the
mean square of the conditional-probability error, at most $v_L^2$.
\end{proof}

\subsection{Proof of Theorem~\ref{thm:hmm-parameter-bridge}}
\label{proof:thm:hmm-parameter-bridge}
\begin{proof}
For any probability vector $x$, entrywise log-ratio bounds imply
\[
 e^{-\ell_A}\le
 \frac{(A^\top x)_j}{(\widetilde A^\top x)_j}
 \le e^{\ell_A}.
\]
\textls[-15]{After multiplication by the respective emission likelihoods, every
coordinate log ratio lies in $[-\ell_A-\ell_E,\ell_A+\ell_E]$.
Normalization does not change its oscillation, so
$d_{\rm H}(F_{\eta,y}(x),F_{\widetilde\eta,y}(x))\le\Delta_{\log}$.}
The triangle inequality and the contraction just proved show, for positive
beliefs, that the projective discrepancy $d_t$ satisfies
$d_t\le\rho_A d_{t-1}+\Delta_{\log}$.
At the first observation, insert the true-model update of the second
starting belief; the finite first-step diameter gives $d_1\le D_A+\Delta_{\log}$
even for boundary starting beliefs. Thus
\[
 d_L\le D_A\rho_A^{L-1}
       +\Delta_{\log}\sum_{s=0}^{L-1}\rho_A^s.
\]
The projective-to-TV inequality proves \eqref{eq:hmm-perturbed-filter}.

\textls[-15]{For the future channel, maximally couple the current hidden states with
agreement probability $1-v$, where
$v=\operatorname{TV}(x_L,\widetilde x_L)\le v_{L,\Delta_{\log}}$.
While the paired hidden states agree, maximally couple their joint
next-state/observation distributions. The probability that all hidden
states and observations remain paired through $k$ future steps is at least
$(1-v)(1-e)^k$.} This is an ordinary joint construction used only to bound
prefix TV, not a claim about bicausality of the observed paths. It proves
\[
 \operatorname{TV}(Q^{[k]}_\eta(x_L),
                   Q^{[k]}_{\widetilde\eta}(\widetilde x_L))
 \le 1-(1-v)(1-e)^k.
\]
The one-step joint-law estimate $e\le e_A+e_E$ follows by first changing
the transition row and then the emission channel, using the triangle
inequality and TV contraction.

For padded horizon $H$, let $b_k=(1-\alpha)\alpha^{k-1}$ for $k<H$
and $b_H=\alpha^{H-1}$. Since $\sum b_k=1$, the prefix identity yields
\[
 W_{\mathrm{ord},\alpha}\le v+(1-v)\sum_{k=1}^H b_k[1-(1-e)^k]
   =v+(1-v)e\sum_{t=0}^{H-1}[\alpha(1-e)]^t.
\]
The last equality follows by interchanging the finite sums for
$1-(1-e)^k=e\sum_{t=0}^{k-1}(1-e)^t$ and using
$\sum_{k=t+1}^H b_k=\alpha^t$.
This bound is nondecreasing in $v$, and substituting $v_{L,\Delta_{\log}}$ gives
$R_{L,H}$. Applying the finite-horizon comparison proves the bicausal
bound. The additional $\alpha^H$ term follows by padding the true law
before this comparison, as in the preceding proof.

For a binary event of the next $J$ observations, the same channel coupling
gives probability error at most
$1-(1-v_{L,\Delta_{\log}})(1-e)^J\le v_{L,\Delta_{\log}}+Je$, capped by one.
Conditional on independent learning data, the true full-past conditional
probability remains the Bayes predictor for the test process. Squared-loss
projection bounds conditional excess Brier risk by the square of the
uniform probability bound.
\end{proof}

\subsection{Proof of Corollary~\ref{cor:hmm-conditional-rate}}
\label{proof:cor:hmm-conditional-rate}
\begin{proof}
On $\mathcal E_n$, the mean value theorem for $\log$ on $[m,1]$ and
$[e_{\min},1]$ gives $\ell_A\le u_n/m$ and $\ell_E\le w_n/e_{\min}$.
The row-wise $\ell^1$ bounds give $e_A\le d_{\mathrm{hid}}u_n/2$ and
$e_E\le qw_n/2$. Theorem~\ref{thm:hmm-parameter-bridge} is deterministic
and uniform in the observation word, proving the asserted substitution.
For fixed positivity constants, $\tanh t\le t$ and
$\sum_{s=0}^{L-1}\rho_A^s\le1/(1-\rho_A)$ imply
\[
 v_{L,\Delta_{\log,n}}
 \le\tfrac14D_A\rho_A^{L-1}
       +\frac{\Delta_{\log,n}}{4(1-\rho_A)}.
\]
Moreover $G_{\alpha,H}(e_n)\le e_n/(1-\alpha)$ and
$C_{\alpha,H}\le C_\alpha$.
The indicated choices of $L_n,H_n$, therefore, make each term in the
transport bound $O(n^{-1/2})$ on $\mathcal E_n$.
On its complement, the distance is at most one; averaging adds at most
$\Pr(\mathcal E_n^c)\le\beta_n$. No assertion about the existence or
coverage of a particular parameter confidence procedure is used beyond
the corollary's stated assumption.
\end{proof}

\subsection{Proof of Proposition~\ref{prop:hmm-observability}}
\label{proof:prop:hmm-observability}
\begin{proof}
Full column rank provides a left inverse, and
$x-z=L_h(O_hx-O_hz)$ gives the induced $\ell^1$ norm bound after dividing
both sides by two. Alternatively,
\[
 \|x-z\|_1\le\sqrt {d_{\mathrm{hid}}}\|x-z\|_2
 \le\frac{\sqrt {d_{\mathrm{hid}}}}{\sigma_{\min}(O_h)}\|O_h(x-z)\|_2
 \le\frac{\sqrt {d_{\mathrm{hid}}}}{\sigma_{\min}(O_h)}\|O_h(x-z)\|_1.
\]
The one-step identity follows by summing over the next hidden state;
full column rank of $E^\top$ and invertibility of $A$ imply that of
$E^\top A^\top$.
Conversely, if $O_h$ is rank deficient, take nonzero $z\in\ker O_h$.
Column stochasticity gives
$\boldsymbol1^\top z=\boldsymbol1^\top O_hz=0$.
For the uniform interior belief $u$, choose $t>0$ small enough that
$u\pm tz$ are both strictly positive. They are distinct probability
vectors with the same image under $O_h$. Thus injectivity on all beliefs
fails. This argument concerns a fixed observation matrix; it does not
identify the model that generated~it.
\end{proof}

\subsection{Proof of Theorem~\ref{thm:hmm-known-emission-confidence}}
\label{proof:thm:hmm-known-emission-confidence}
\begin{proof}
Let $W_r=(S_{2r},Y_{2r},S_{2r+1},Y_{2r+1})$.
This is a finite-state Markov chain. From a block ending in hidden state
$j$, its next-block probability at $w'=(i,u,k,v)$ is
\[
 P_W(w,w')=A_{ji}E_{iu}A_{ik}E_{kv}
 \ge\beta Q(w'),\qquad
 Q(i,u,k,v)=\frac1{d_{\mathrm{hid}}} E_{iu}A_{ik}E_{kv}.
\]
\textls[-25]{The function $Q$ sums to one. Writing
$P_W=\beta Q+(1-\beta)P_0$ shows that
$\operatorname{osc}(P_Wf)\le(1-\beta)$ $\operatorname{osc}(f)$,}
where $\operatorname{osc}(f)=\max f-\min f$. It also gives TV contraction
by $1-\beta$. The unique stationary hidden law satisfies
$\pi_j=\sum_i\pi_iA_{ij}\ge m$; the corresponding stationary block law
has observation pair matrix
$C=E^\top\operatorname{diag}(\pi)AE$.

Fix an observed pair $(u,v)$ and put
$g(W_r)=\ind\{Y_{2r}=u,Y_{2r+1}=v\}$.
For the Doob martingale of $\sum_{r=0}^{N-1}g(W_r)$, the conditional
increment range at step $r$ is bounded by the oscillation of
\[
 h_r(w)=\sum_{s=0}^{N-1-r}P_W^s g(w),\qquad
 \operatorname{osc}(h_r)\le\sum_{s\ge0}(1-\beta)^s=1/\beta.
\]
Indeed, the already observed terms cancel from the martingale increment,
and its remaining random part is $h_r(W_r)$ minus its conditional mean.
Conditional Hoeffding bounds, iterated over the $N$ increments, give
\begin{equation}
 \mathbb E\exp\{\lambda(\widehat C_{uv}
                       -\mathbb E\widehat C_{uv})\}
       \le\exp\!\left(\frac{\lambda^2}{8N\beta^2}\right),\qquad
 \Pr(|\widehat C_{uv}-\mathbb E\widehat C_{uv}|>t)
       \le2e^{-2N\beta^2t^2}.
 \label{eq:hmm-known-moment-concentration}
\end{equation}
The same argument covers $r=0$ by taking the preceding sigma-field to be
trivial. No stationary initial law or independence between blocks is used.
The difference between the expectation of each block indicator and its
stationary expectation is at most $(1-\beta)^r$. Consequently
\[
 \|\mathbb E\widehat C-C\|_{\max}
 \le\frac1N\sum_{r=0}^{N-1}(1-\beta)^r\le\frac1{N\beta}.
\]
A union bound over $q^2$ observed pairs proves
$\|\widehat C-C\|_{\max}\le\varepsilon_N(\omega)$ with probability
at least $1-\omega$.

For the mean bound, let
$Z=\max_{u,v}|\widehat C_{uv}-\mathbb E\widehat C_{uv}|$.
For every $\lambda>0$, Jensen's inequality and
\eqref{eq:hmm-known-moment-concentration} give
\[
 \mathbb E Z\le\frac{\log(2q^2)}{\lambda}
                        +\frac{\lambda}{8N\beta^2}.
\]
Optimizing $\lambda$ and adding the initialization bias proves
$\mathbb E\|\widehat C-C\|_{\max}\le\overline\varepsilon_N$.
This mean estimate is a moment argument, not an assertion obtained by
choosing a failure probability in the confidence inequality.

Since $RE^\top=I$, the stationary flow matrix
$J=\operatorname{diag}(\pi)A$ satisfies $J=RCR^\top$. If
$z=\|\widehat C-C\|_{\max}$, then
\[
 |\widetilde J_{ij}-J_{ij}|\le a_R^2z,\qquad
 \|\widetilde J_{i\cdot}-J_{i\cdot}\|_1\le d_{\mathrm{hid}}a_R^2z.
\]
Clipping a real entry below zero cannot increase its distance to the
nonnegative target entry. Let $V_i=(\widetilde J_i)_+$ and
$e_i=\|V_i-J_i\|_1$. For a nonzero row, its normalized version $B_i$
satisfies
\[
 \|B_i-A_i\|_1
 \le\frac{e_i+|\boldsymbol1^\top V_i-\pi_i|}{\pi_i}
 \le\frac{2e_i}{\pi_i}.
\]
If the row is zero, $e_i=\pi_i$ and the bound
$\operatorname{TV}(B_i,A_i)\le1\le e_i/\pi_i$ still holds for the
uniform fallback. Thus every row has TV error at most
$\min\{1,d_{\mathrm{hid}}a_R^2z/m\}$ before the final positivity~correction.

For a probability row $B_i$, let
$d=\sum_j(m-B_{ij})_+$ and
$s=\sum_j(B_{ij}-m)_+=1-d_{\mathrm{hid}}m+d>0$.
Formula~\eqref{eq:hmm-known-positive-projection} raises every below-floor
entry to $m$ and decreases the above-floor entries by total mass $d$.
For any target row $A_i$ with $A_{ij}\ge m$, raising the below-floor
entries reduces their $\ell^1$ error by exactly $d$. Changing the other
entries can increase their total error by at most $d$. Hence
\[
 \|\widehat A_i-A_i\|_1\le\|B_i-A_i\|_1.
\]
The corrected row sums to one and all its entries are at least $m$.
Write $A_i=m\boldsymbol1+(1-d_{\mathrm{hid}}m)p_i$ and
$\widehat A_i=m\boldsymbol1+(1-d_{\mathrm{hid}}m)\widehat p_i$, where
$\boldsymbol1$ is the all-ones row and $p_i,\widehat p_i$ are probability
rows. Then
$\operatorname{TV}(\widehat A_i,A_i)
=(1-d_{\mathrm{hid}}m)\operatorname{TV}(\widehat p_i,p_i)\le1-d_{\mathrm{hid}}m$.
We have proved the deterministic bound
$\max_i\operatorname{TV}(\widehat A_i,A_i)
 \le\min\{1-d_{\mathrm{hid}}m,d_{\mathrm{hid}}a_R^2z/m\}$.
The confidence statement follows from the event for $z$; the mean
statement follows from the bound for $\mathbb E z$ and
$\mathbb E\min\{1-d_{\mathrm{hid}}m,c z\}\le\min\{1-d_{\mathrm{hid}}m,c\mathbb E z\}$
for $c\ge0$.
For probability rows, each coordinate difference is at most their TV,
which proves the entrywise claim.
\end{proof}

\subsection{Proof of Corollary~\ref{cor:hmm-known-emission-prefix}}
\label{proof:cor:hmm-known-emission-prefix}
\begin{proof}
Write $r=\max_i\operatorname{TV}(\widehat A_i,A_i)$.
Because both transition matrices are bounded below by $m$,
$\max_{i,j}|\log\widehat A_{ij}-\log A_{ij}|\le r/m$.
The emission matrix is identical, so the one-update projective perturbation
is at most $2r/m$. The joint next-hidden-state/observation row difference
is exactly the transition-row TV difference:
\[
 \frac12\sum_{j,y}|A_{ij}E_{jy}-\widehat A_{ij}E_{jy}|
       =\frac12\sum_j|A_{ij}-\widehat A_{ij}|.
\]
This proves \eqref{eq:hmm-known-filter-substitution} on the confidence
event and supplies its deterministic counterpart for every realized fit.
Using $\tanh t\le t$ in
Theorem~\ref{thm:hmm-parameter-bridge} gives
\[
 v_{L,\Delta_{\log}}\le\frac{D_A\rho_A^{L-1}}4
                    +\frac{r}{2m(1-\rho_A)},\qquad
 G_{\alpha,H}(e)\le\frac{r}{1-\alpha}.
\]
Since $R_{L,H}\le v_{L,\Delta_{\log}}+G_{\alpha,H}(e)$, the pointwise prefix
bound is at most the right side of
\eqref{eq:hmm-known-mean-prefix} with $r$ in place of
$\overline r_N$. It is uniform in the history and its starting belief.
Taking expectations and using $\mathbb E r\le\overline r_N$ proves
the stated mean bound for any joint distribution of the learning record
and test history with the specified marginals. The ordinary bound uses
the ordinary part of the same theorem. For fixed constants,
$\overline r_N=O(N^{-1/2})$; the choices of $L_N,H_N$ make the
history and padding terms of that order as well.
\end{proof}

\subsection{Proof of Proposition~\ref{prop:history-kernel}}\label{proof:prop:history-kernel}
\begin{proof}
\textls[-15]{Proposition~\ref{prop:overlap-features} gives a unit-norm feature map for
either overlap kernel $k=1-W$.} Thus
$W(P,Q)=\frac12\|\Psi(P)-\Psi(Q)\|^2$ and
$e^{-\gamma W}=e^{-\gamma}\sum_{r\ge0}\gamma^r k^r/r!$ is a convergent
nonnegative sum of PSD kernels. Pullback through the fixed map
$h\mapsto Q_\psi^h$ preserves this property.
\end{proof}

\subsection{Proof of Proposition~\ref{prop:markov-reduction}}\label{proof:prop:markov-reduction}
\begin{proof}
After both future paths agree at $X_1=j$, their conditional continuations use
the same matrix $A$ from the same state. Ordinary and sequential overlap at
every positive depth, therefore, equals $\sum_j\min(A_{xj},A_{yj})$. The horizon
weights sum to one. If distinct fixed initial states are included, the first
symbols already disagree and their prefix cost is one.
\end{proof}

\subsection{Proof of Proposition~\ref{prop:hidden-orientation}}\label{proof:prop:hidden-orientation}
\begin{proof}
Uniform stationarity gives $A_{1-\theta}=A_\theta^\top$, so the second model
generates the time reversal of the first observation law. Every stationary
binary triple law is reversal invariant: stationarity gives
$p(001)=p(100)$ and $p(011)=p(110)$, and the other triples are palindromes.
For four symbols, the forward probability is
\[
 q_\theta(y_0y_1y_2y_3)
 =\tfrac13\boldsymbol1^\top E_{y_0}A_\theta E_{y_1}
       A_\theta E_{y_2}A_\theta E_{y_3}\boldsymbol1,
\]
where $E_1=\operatorname{diag}(e)$ and $E_0=I-E_1$.
Expanding shows that $q_\theta-q_{1-\theta}$ is zero on eight words, equals
\[
 f(\theta)=\frac{2079}{4\cdot10^6}(2\theta-1)
                    (243\theta^2-243\theta+73)
\]
on $0010,0101,1011,1100$, and equals $-f(\theta)$ on
$0011,0100,1010,1101$. Thus total variation is $4|f(\theta)|$.
The quadratic is $243(\theta-1/2)^2+49/4>0$.
The first three prefix laws coincide, and their conditional transitions can
be coupled identically. At the last step, ordinary and sequential overlap,
therefore, coincide; only the final padding weight $\alpha^3$ contributes.
\end{proof}

\subsection{Proof of Theorem~\ref{thm:history-floor}}\label{proof:thm:history-floor}
\begin{proof}
Let $T$ flip alternate observed bits, including the final history bit. Extend
that alternating pattern to a full path, with flip indicators $b_j$, and map
the hidden path by $R'_j=1-R_j$, $B'_j=B_j\oplus b_j$ and
$X'_j=X_j\oplus b_j$. This bijection preserves path probability:
uniform initialization is invariant, regime persistence is unchanged,
alternating bit flips exchange repeats and switches precisely when regime
complementation exchanges their probabilities, and the emission error is
unchanged. Thus $h$ and $Th$ have equal positive probability. Their final
filtered beliefs are related by $(r,b)\mapsto(1-r,1-b)$; consequently
$m_{uz}(Th)=m_{uz}(h)$ and $m_z(Th)=-m_z(h)$.

\textls[--15]{This symmetry holds at every fitted parameter in the family. Conditional on
$\mathcal D$, $S_{\mathcal D}(Th)=S_{\mathcal D}(h)$, while the true lead-two
probabilities satisfy $q_2(Th)=1-q_2(h)$. Pairing equal-mass histories gives
$\mathbb E[X_{L+1}\mid S_{\mathcal D}(\mathcal H),\mathcal D]=1/2$. Binary squared-loss
decomposition proves the equality and lower bound.} The oracle two-step law
contains $q_2$, so its Bayes risk is $\mathbb E[q_2(1-q_2)]$, giving the
displayed expression. Finally, for $V=2X_{L-1}-1$,
$\mathbb E[m_z(\mathcal H)V]=\mathbb E[Z_{L-1}V]=c$ and $\mathbb E[V^2]=1$.
\textls[-15]{Cauchy--Schwarz implies $\mathbb E[m_z(\mathcal H)^2]\ge c^2$.}
\end{proof}

\section{Learning Methods}
\label{sec:methods}
The distinctions in \Cref{sec:predictive-theory} determine what a
learning procedure must specify: its observed histories or episodes, the
law representation, and the objective applied to that representation.
We turn these choices into explicit methods. The constructions first use
the population results of \Cref{sec:population} and the finite-episode
calculation in Theorem~\ref{thm:pop-information}, then develop predictive fitting, shared operator coordinates and finite
coding priors with matched comparison methods.

\subsection{Interaction-Aware Prediction from Finite Episodes}
We first make the interaction requirement of \Cref{sec:population}
computable on the branching family used in
Theorem~\ref{thm:pop-information}. Comparing individual context affinities
with their products separates the information retained by each kernel from
the finite episodes used to estimate its inputs.

For the branching family, let $p=(p_1,\ldots,p_{d_{\mathrm{br}}})$ be the probabilities of a one response in its $d_{\mathrm{br}}=2^m$ contexts. Define
\[
 h_j(p,p')=1-|p_j-p'_j|,\qquad
 \rho(p,p')=d_{\mathrm{br}}^{-1}\sum_jh_j(p,p').
\]
The one-episode ordinary and bicausal kernels coincide in this restricted family:
$k=1-\alpha^m+\alpha^m\rho$.
The full-tree threshold comparison in Theorems~\ref{thm:pop-threshold} and~\ref{thm:pop-ordinarythreshold} uses independently varying earlier transitions and is strictly broader.

We compare the raw episode kernel, powers $\rho^2$ and $\rho^{d_{\mathrm{br}}}$, and the explicit product $\prod_jh_j$. The normalized depth component $\rho=(k-1+\alpha^m)/\alpha^m$ is PSD here because the common early-prefix contribution is a constant PSD summand. This subtraction would not be justified for arbitrary process families. The product selects a full-context interaction directly instead of retaining its potentially small coefficient in a power of a sum. It is an established tensor-kernel construction, not a new general kernel operation.

\textls[--25]{Classical comparators use context Bhattacharyya affinity}
$b_j(p,p')$ = $\sqrt{p_jp'_j}$ + $\sqrt{(1-p_j)(1-p'_j)}$, its mean and product, and an RBF kernel on the same parameter vector. The recurrent versions use Proposition~\ref{prop:pop-recurrent} with the mean min-overlap or mean Bhattacharyya affinity. The latter follows by summing repeated-cycle path products. These plug-in recurrent laws evaluate the model at the estimated branch probabilities. A full posterior predictive recurrent law averages over the shared uncertain mechanism, which induces dependence between cycles. Each comparison specifies whether it embeds one episode or a fitted recurrent~law.

\subsection{Separating Representational Blindness from Poor Conditioning}
Proposition~\ref{prop:pop-signal} shows that an expressive kernel can assign
very little weight to a useful direction. Once the preceding constructions
retain an interaction, its scale remains a statistical issue. Kernel Fisher methods address this familiar issue by covariance normalization~\cite{harchaoui2007}. Let $\phi$ be a feature map, $\Delta=\E_\Pi\phi-\E_\Lambda\phi$, and $C$ the covariance under the equal mixture of the two populations. For $\lambda>0$, define
\[
 J_\lambda=\langle\Delta,(C+\lambda I)^{-1}\Delta\rangle.
\]
This is an established statistic; the following specialization explains what it can and cannot repair in the separating example.

\begin{Proposition}[Whitening preserves blindness and rescales finite-support signal]
For bounded kernels, $J_\lambda=0$ if and only if $\MMD_K^2=0$.
Suppose the union of the two population supports consists of distinct laws $P_1,\ldots,P_M$, with weights $p_i,q_i$ and $\bar p_i=(p_i+q_i)/2>0$.
If $K$ is characteristic on this finite set, then
\[
 \lim_{\lambda\downarrow0}J_\lambda
 =\sum_{i=1}^M\frac{(p_i-q_i)^2}{\bar p_i}.
\]
In particular, the limit is four for disjoint supports. For the centered two-step witness it is four for squared bicausal overlap, whereas squared ordinary overlap has $J_\lambda=0$ for every $\lambda>0$.
\end{Proposition}
\begin{proof}
The positive operator $C+\lambda I$ has a bounded positive inverse and no null directions; its quadratic form vanishes exactly when $\Delta=0$. For the finite-support limit, set $\bar\phi=\sum_i\bar p_i\phi_i$ and define
$Av=\sum_i\sqrt{\bar p_i}v_i(\phi_i-\bar\phi)$.
Then $C=AA^*$ and $\Delta=Av$ for $v_i=(p_i-q_i)/\sqrt{\bar p_i}$, which is orthogonal to $(\sqrt{\bar p_i})_i$.
Characteristicness makes $A$ injective on that orthogonal subspace: any additional null vector would give a nonzero zero-mass signed measure with zero mean feature, whose positive and negative parts contradict characteristicness. A finite singular-value decomposition, therefore, gives
$A^*(AA^*+\lambda I)^{-1}A\to I$ on this subspace.
The limit is $\|v\|^2$. Disjoint supports give $\sum_i2(p_i+q_i)=4$.
For the centered two-step witness, Theorem~\ref{thm:pop-threshold} with
$H=2$ and $\varepsilon=1/10$ gives characteristicness of the squared bicausal
kernel on the entire parameter cube containing the witness. The squared
ordinary overlap has zero MMD on these populations, so it has zero
$J_\lambda$ for every $\lambda>0$.
\end{proof}

For a pooled sample of $N$ system laws, center its Gram matrix to obtain $G_c$ and use $F=G_c(G_c+N\lambda I)^{-1}$ in a quadratic two-sample contrast. An omitted factor $N$ is common to all permutations and does not change the permutation test. Pooled centering and whitening are label independent. Finite-sample calibration still requires applying exactly the same statistic and any scale aggregation to the original and permuted labels. The population limit above is not a finite-sample power theorem and does not establish superiority to an RBF kernel.

For equal group sizes $n=N/2$, put $s_i=\pm1/n$ and $T_b=s^\top F_b s$ at bandwidth $b$. The whitened RBF maximum is
\[
 \max_b\frac{n^2T_b-N\operatorname{tr}(F_b)/(N-1)}{\|F_b\|_F}.
\]
The subtraction is its exact balanced-permutation mean before division;
the Frobenius norm is a label-independent scale, not the exact permutation
standard deviation. The raw RBF maximum instead uses
$\max_b(s^\top G_{c,b}s)/\|G_{c,b}\|_F$.
Each maximum, including its fixed normalization, is recomputed for every
permuted contrast. Their scales need not be identical for either test
to be permutation-valid.

\subsection{A Specified Finite Code for a Shared Mechanism}
The kernel comparisons above use estimates of branch responses. The same
observation model in Theorem~\ref{thm:pop-information} also permits direct
Bayesian prediction within a declared mechanism library. This construction
makes the structural information supplied by the library and its prior
explicit.

Let the latent branch bits $Z_j$ be independent fair bits before labeling. A nonempty mask $a\in\{0,1\}^{d_{\mathrm{br}}}$ defines a response
$S_a=\prod_{j:a_j=1}(2Z_j-1)\in\{-1,1\}$.
For bag observations $D$ under a known binary symmetric channel, let
$m_j=\E[2Z_j-1\mid D]$. Conditional independence of the branch bits under this prior gives
\begin{equation}
 \Pr(S_a=s\mid D)=\frac{1+s\prod_{j:a_j=1}m_j}{2}.
 \label{eq:mask-likelihood}
\end{equation}
We place prior probability $1/2$ on a null model with response probability $1/2$, and distribute the remaining probability uniformly over the $2^{d_{\mathrm{br}}}-1$ nonempty masks. Bayesian updating over labeled systems then predicts a new system by averaging~\eqref{eq:mask-likelihood} under the posterior. The index of a parity program admits a fixed $d_{\mathrm{br}}$-bit mask code, with a flag distinguishing it from the null model; the displayed prior is the normalized finite-mixture convention. Description length refers to this declared model class, not to computed Kolmogorov complexity.

For a true mask in this class, the usual conditional mixture-dominance argument bounds cumulative expected log-loss regret by $\log[2(2^{d_{\mathrm{br}}}-1)]$. This is a classical guarantee for a correctly specified finite Bayesian model, not a new contribution or a guarantee under arbitrary mechanisms. The computation enumerates all masks and is exponential in $d_{\mathrm{br}}$; experiments use only $d_{\mathrm{br}}=4,8$. A uniform mask-only prior and a misspecified library containing masks of weight at most two test whether performance comes from the specified family rather than the extra null-model prior. The oracle that knows the true mask is reported only as an information reference.

\subsection{Observed Markov models and further sequential applications}
The branching construction gives one computable family. For the observed
Markov setting of \Cref{sec:predictive-theory}, sequential overlap
instead admits a finite linear solve. This provides a practical comparison
of conditional laws while preserving the distinction between observable
and hidden-state models.

For observed Markov laws $(p,A),(p',B)$ on common labeled states, put
$r_i=\min(p_i,p'_i)$ and $M_{ij}=\min(A_{ij},B_{ij})$. Then
\begin{equation}
 k_{\bc,\alpha}((p,A),(p',B))
 =(1-\alpha)r^\top(I-\alpha M)^{-1}\ind.
 \label{eq:markov-resolvent}
\end{equation}
Indeed, length-$k$ sequential overlap is $r^\top M^{k-1}\ind$ and $M$ is substochastic. A linear solve costs $O(s^3)$ for $s$ states. This compares observable Markov laws; inserting a hidden-state transition matrix compares hidden paths, and coarse bins of a continuous trajectory need not be Markov. When $A=B$, the kernel reduces to $1-\TV(p,p')$, independently of the discount. A long nominal horizon does not automatically add predictive information.

Conditional future laws can also support imputation, anomaly scores and regularized transition-operator estimation. For example, averaging $1-k_{\bc,\alpha}$ between empirical and candidate future laws at each current state tests transitions rather than occupancy. Imputation must preserve measured values and distinguish filtering from retrospective smoothing; a change score needs false-alarm calibration. A kernel operator fit does not by itself imply spectral convergence. Delay-coordinate representations can help under observability assumptions, but arbitrary quantization cannot inherit an embedding theorem. Globally shared mixtures of Markov path laws are generally not first-order Markov, so~\eqref{eq:markov-resolvent} need not apply. The conditional-kernel and operator-dictionary constructions below test specific learning routes; the imputation and anomaly-detection suggestions are not empirical achievements claimed here.

Finally, a path-space bridge can project onto a finite coded mixture of dynamical laws under marginal constraints. Mixture dominance provides a feasible-model comparator, but different stationary dynamics can fit the same marginals. A model drawn once per path, a model shared across a whole dataset, and one resampled at every step are distinct assumptions. The supplementary finite-mixture experiments illustrate this nonidentification and the dependence on the specified model family.

\subsection{Learning objectives and supported findings}\label{sec:application-overview}
The constructions above provide concrete kernels and finite mechanism
models. Their use in prediction and system identification still requires
the objective distinctions established in
\Cref{sec:theory-to-applications}. Hamzi and Owhadi's parametric
Kernel Flow study learns a kernel for a state- or delay-based dynamical
interpolant, with an MMD criterion comparing subsamples of the observed
series \cite{hamzi2021}. AOT can provide a PSD history kernel through
predictive laws, a law kernel inside an MMD statistic, or a fixed loss
between observed and modeled process laws. These uses, respectively, concern
learning a representation, comparing populations of representations, and
fitting a dynamical model. A fixed transport discrepancy
between fixed empirical samples cannot optimize a kernel parameter absent
from that~discrepancy.

All five routes admit explicit implementations, but their empirical conclusions
differ. The strongest supported practical idea is to learn dynamics from
\emph{{informative predictive representations and shared structure}}. AOT is one
mathematically valid way to build those representations. These experiments do
not isolate a general performance benefit from imposing bicausality, from the
prefix-overlap kernel rather than alternative predictive kernels, or from a
short-program prior independent of its modeling assumptions.

\begin{table}[H]
\centering\small
\caption{Five computational uses of AOT examined here and the conclusions supported by their controlled studies. These are findings within the stated model families and observation budgets, not general rankings of transport or kernel methods.}
\label{tab:application-routes}
\begin{tabularx}{\textwidth}{lL}
\toprule \textbf{Route} & \textbf{Supported Conclusion} \\
\midrule
Predictive kernel & A two-step future law resolves a one-step information obstruction; direct prediction from the fitted model remains strongest.\\
Process-aware MMD & A valid discrepancy, but unrestricted minimization selects an uninformative constant representation in the stress test.\\
Direct process fitting & Prefix-law discrepancies identify direction that stationary occupancy cannot; likelihood and fixed-kernel MMD are competitive or better.\\
Operator dictionary & Sharing training-system operators substantially improves short-trajectory estimation; generic predictive features share the benefit.\\
Finite coding prior & Specified short mechanisms benefit at low sample sizes, while mechanisms penalized or omitted by the code can suffer.\\
\bottomrule
\end{tabularx}
\end{table}\vspace{-3pt}

The study separates mathematical identities, population information limits,
finite-sample observations and proposed extensions. Every numerical study uses
its declared finite model class. None tests unrestricted physical-law discovery.

\subsection{Learning a Predictive Kernel by Held-Out Prediction}\label{sec:learning-methods}
The predictive-history construction in
Proposition~\ref{prop:history-kernel} and the objective distinctions in
Appendix \ref{sec:application-overview} lead to a direct learning procedure:
fit a shared future-law representation and select its kernel parameters
through predictive validation. This is an AOT extension of learning a kernel
for a state- or delay-based dynamical interpolant \cite{hamzi2021}. With training histories $h_i$, targets $y_i$
and kernel $K_\omega$, the fitted predictor is
\[
 \widehat f_\omega(h)=\bar y+K_\omega(h,\mathbf h)
 [K_\omega(\mathbf h,\mathbf h)+\lambda_{\rm reg}I]^{-1}
 (\mathbf y-\bar y\boldsymbol1).
\]
Here $\mathbf h=(h_1,\ldots,h_n)$ and
$K_\omega(h,\mathbf h)=(K_\omega(h,h_1),\ldots,K_\omega(h,h_n))$
is a $1\times n$ test--training row, the Gram matrix is $n\times n$,
and the residual vector is $n\times1$. Thus the fitted value is scalar.
The code uses a linear solve or eigendecomposition rather than forming an
explicit inverse. The law map is fitted on training trajectories only; kernel width and ridge
are chosen on independent validation trajectories. The target need not be
the next observation. A direct forecast from the same estimated law is an
essential comparator: a subsequent kernel stage has no automatic information
advantage over that law's conditional mean.

This procedure is predictive cross-validation, not an implementation of
every Kernel Flow objective. The MMD stress test separately uses a fixed-nugget
RKHS-stability surrogate and a positive conditional kernel smoother. It does
not use the noiseless relative-RKHS interpolant throughout. Specifically, let
$C_{xy}$ count training transitions on $q=11$ states, set
$P_0(y\mid x)=(C_{xy}+1/2)/(\sum_z C_{xz}+q/2)$, and use
$K_\gamma(x,x')=\exp[-\gamma\TV(P_0(\cdot\mid x),P_0(\cdot\mid x'))]$.
For a batch $B$ of 22 distinct transition indices, its uniformly chosen
11-index subset $C\subset B$, and one-hot response rows $Y_B$, define
\begin{equation}\label{eq:stability-surrogate}
 \rho_\gamma(B,C)=1-
 \frac{\operatorname{tr}(Y_C^\top G_C^{-1}Y_C)}
 {\operatorname{tr}(Y_B^\top G_B^{-1}Y_B)},\qquad
 G_B=K_\gamma(X_B,X_B)+0.01I,\quad G_C=(G_B)_{CC}.
\end{equation}
The selector averages four such batch/subset scores. It minimizes this average over
\begin{equation}
 \gamma\in\{0,0.01,0.1,0.3,1,3,10,30,100\}.\label{eq:mmd-gamma-grid}
\end{equation}
Sampling is without replacement
within a batch; batches may overlap. The index-specific nugget gives the
augmented kernel $K_\gamma(x_i,x_j)+0.01\ind\{i=j\}$ and remains fixed as
$\gamma$ changes. The ratio, therefore, measures interpolation energies in
that augmented RKHS, not in the unregularized state kernel. The resulting
conditional smoother is $(K_\gamma C+1/2)$ row-normalized. The supervised
alternatives minimize validation NLL, or validation NLL plus the mean of
four full-versus-half empirical MMD-squared values, on the same $\gamma$ grid.

\begin{enumerate}[label=,leftmargin=0em,labelsep=4mm]
\item {{Why discrepancy minimization needs constraints.}}
\end{enumerate}

For the scaled kernel $cK$, empirical MMD squared scales by $c$, while the noiseless
interpolant $K(x,X)K(X,X)^{-1}Y$ is unchanged for $c>0$. Unit-diagonal
normalization removes that amplitude path but still permits the constant
kernel, whose MMD is zero for all samples. Similarly, mapping every history
to the same law makes its subsampling discrepancy vanish. These are
obstructions to an unrestricted discrepancy being the sole learning
objective; they are not a claim that every constrained MMD-based method
fails. Held-out prediction or a proper conditional likelihood specifies the
information the representation must retain.

For the normalized overlap kernel there is an exact identity
\[
 \MMD_k^2(\delta_P,\delta_Q)=2[1-k(P,Q)]=2W(P,Q).
\]
It compares point masses on the space of process laws. MMD between
nontrivial populations of laws is a different object, governed by the
interaction results in \Cref{sec:population}. A fixed OT loss between
fixed empirical samples cannot learn a kernel parameter absent from that~loss.

\subsection{Direct Process Fitting and Common Operator Coordinates}\label{sec:dictionary-objective}

Appendix \ref{sec:learning-methods} selects a predictor using an estimated
law representation. Direct process fitting instead takes the observed
ordered blocks as its starting point and minimizes a fixed discrepancy
between their empirical law and a candidate process law. The prefix cost,
horizon and model family are specified before evaluation. Likelihood and
fixed-kernel MMD on the same blocks provide comparisons with the same
observations. A stationary occupancy loss can be constant across candidates
with different transitions. Proposition~\ref{prop:hidden-orientation}
shows that increasing observation depth can be necessary even when all
methods have the correct model family.

For transfer across systems, first construct a single history feature map
$\phi$ from training systems, then estimate lag operators in those common
coordinates. Our dictionary decoder~is
\[
 A(c)=\sum_{j=1}^{J}c_j A_j,\qquad c_j\ge0,\quad\sum_jc_j=1.
\]
Atoms are selected from training-system operators, and a short trajectory
fits the new system's coefficients. To make this fit explicit, write
$\phi(h)\in\R^{1\times d_\phi}$ with its first coordinate constant and let
$\phi_-(h)\in\R^{1\times(d_\phi-1)}$ omit that coordinate. Given $n$ observed
successive histories $(h_t,h_{t+1})$, the implemented fit is
\begin{equation}\label{eq:dictionary-fit}
 \widehat c=\arg\min_{c\in\Delta_J}
 \frac{1}{n(d_\phi-1)}\sum_{t=1}^n
 \|\phi(h_t)A(c)-\phi_-(h_{t+1})\|_2^2
 +10^{-4}\|c-J^{-1}\boldsymbol1\|_2^2.
\end{equation}
Here $A_j\in\R^{d_\phi\times(d_\phi-1)}$ and $\Delta_J$ is the probability simplex.
Atoms and $\phi$ are fitted only from the training systems. The convex
quadratic problem starts at uniform coordinates and uses SLSQP with its
exact gradient, tolerance $10^{-11}$ and at most 200 iterations. The constant
output is known, so it is excluded from the loss. Every feature family receives the same
constant feature, observable readout and training occupancy weights. A
full-span control checks whether a purported feature advantage is merely a
change of basis. These fitted lag operators need not be stochastic matrices;
their spectral decomposition does not guarantee positivity or conservation
of probability.

DOODL uses spectral OT and a projected spectral-factor decoder
\cite{germain2026dictionary}. Our spectral extension isolates OT medoid
selection and coefficient fitting while retaining the linear decoder above.
It is not a reproduction of DOODL's Riemannian atom optimization. The
specific spectral ground cost, uniform masses and exact assignment solver
are stated with the experiment. Proposition~\ref{prop:history-kernel}
does not assert that exponentiating this spectral cost gives a PSD kernel.

\subsection{Coding Priors for Shared Dynamical Mechanisms}\label{sec:finite-code-grammar}
The finite-mask model in Appendix \ref{sec:methods} tests whether a declared mechanism class helps
population prediction. A second study holds a finite library of transition
models fixed and compares a uniform prior with
$\pi(m)=2^{-L(m)}/\sum_j2^{-L(j)}$. For $x,y\in\{0,\ldots,10\}$ the 122-member library contains the uniform
transition and the noisy deterministic mechanisms
$P_m(y\mid x)=0.7\ind\{y=f_m(x)\}+0.3/11$.
The following complete grammar uses fixed-width unsigned binary strings
$\mathrm{bin}_r$; unused strings are not library members.\vspace{3pt}
\begin{center}\small
\begin{tabularx}{\textwidth}{LLrr}
\toprule
{Mechanism}
 & Binary code & Count & $L(m)$ \\
\midrule
Uniform & {\texttt{0}}
 & 1 & 1 \\
$f(x)=x+b$ & $\texttt{10}\,\mathrm{bin}_4(b)$ & 11 & 6 \\
$f(x)=10x+b$ & $\texttt{110}\,\mathrm{bin}_4(b)$ & 11 & 7 \\
$f(x)=ax+b$, $2\le a\le9$ & $\texttt{1110}\,\mathrm{bin}_3(a-2)\,\mathrm{bin}_4(b)$ & 88 & 11 \\
$f(x)=x^3+b$ & $\texttt{1111}\,\mathrm{bin}_4(b)$ & 11 & 8 \\
\bottomrule
\end{tabularx}
\end{center}
\vspace{3pt}
All arithmetic is modulo 11 and $0\le b\le10$. The five family prefixes
are prefix-free, and suffix widths are fixed within each family. Their
Kraft sum is $1/2+11/64+11/128+88/2048+11/256=27/32<1$.
Thus the normalized code prior is exactly $\pi(m)$~=~$(32/27)2^{-L(m)}$;
for example, its uniform-model mass is $16/27$, whereas the uniform library
prior gives every member mass $1/122$. This is a strong declared inductive
bias. For independent training transitions $(x_i,y_i)$, the conditional
likelihood is $p_m(D)=\prod_iP_m(y_i\mid x_i)$; the common uniform law of
$x_i$ cancels from the posterior. With a mechanism drawn once for a dataset,
\[
 \pi(m\mid D)\propto\pi(m)p_m(D),\qquad
 p(y\mid x,D)=\sum_m\pi(m\mid D)p_m(y\mid x).
\]
\textls[--15]{The standard finite-mixture log-loss comparator is $-\log\pi(m)$ for a
member of this class. It does not compute Kolmogorov complexity or provide
universal Solomonoff dominance. Disfavored mechanisms and an omitted-family
control test the cost of the modeling~assumptions.}

For multistep prediction, the latent mechanism remains shared: update its
posterior along hypothetical futures or average full path probabilities.
Iterating a posterior-averaged transition matrix instead describes a
different model. A convex combination of valid same-state transition
matrices is itself Markov; a globally shared mixture of their path laws
generally is not.
\subsection{Computational Implementation}
The procedures in Appendices \ref{sec:learning-methods}--\ref{sec:finite-code-grammar}
are evaluated through fixed grids and retained numerical records. The
implementation details below specify the environment and provenance needed
to connect those procedures to the empirical evidence.

The computations use Python with NumPy, SciPy, pandas, Matplotlib and
threadpoolctl. The exact interpreter and dependency versions are recorded
in the supplied execution records and requirements files. The supplement
provides fixed random seeds, protocols, complete parameter grids, raw predictions,
permutation statistics, and separately implemented exact-arithmetic and
full-matrix checks. All numerical observations are generated by the
specified stochastic models or read from the cited public dataset.

The mathematical arguments are stated in full, and the numerical findings
are outputs of the supplied executable programs.

The predictive-kernel, direct-fitting, MMD, finite-code and operator-dictionary
studies use synthetic observations generated by the supplied programs. Raw
observations or sufficient counts are retained for the predictive-kernel,
direct-fitting and operator studies; MMD and coding episodes are regenerated
deterministically from their seeds. The environmental forecasting diagnostic
uses the cited public dataset. Numerical checks are internal
validation, not external replication or formal proof certification.

\section{Experimental Evidence}
\label{sec:experiments}

The procedures in Appendix \ref{sec:methods} make it possible to test the
representational distinctions of \Cref{sec:population,sec:predictive-theory} under explicit observation budgets. We begin
with exact identities and population discrimination, then examine
forecasting, process fitting and transfer across systems. These exploratory
experiments distinguish arithmetic verification, statistical power and
predictive performance. Supplementary Materials S1 contain the complete
protocols, all evaluated grids, raw data and scores.

\subsection{Experimental Design and Information Budgets}
\label{sec:application-design}

To compare the methods of Appendix \ref{sec:methods}, we first state which
observations and shared information each procedure receives.
Table~\ref{tab:application-design} summarizes the predictive-kernel,
process-fitting, discrepancy, coding-prior and operator-transfer studies.
The population experiments have their own observation budgets and protocols
specified below. The exploratory protocols were recorded internally before
each main execution. The spectral-OT extension uses a separate protocol and
fresh seeds. Complete grids and unfavorable comparisons are retained.

\begin{table}[H]

\caption{Design and information budgets for the five application studies.}
\label{tab:application-design}
\small

    \centering
\begin{tabularx}{\textwidth}{lLL}
\toprule \textbf{Study} & \textbf{Data and Replication} & \textbf{Information Used} \\
\midrule
Predictive kernels & Four-state hidden process; 10 seeds; independent train/validation/test trajectories & Common fitted HMM; oracle model only as a labeled diagnostic \\
Direct fitting & Two cycle families; 4 parameters, 3 budgets, 20~seeds; 480 datasets & Same 41-candidate family; likelihood, MMD and AOT use the same blocks \\
MMD stress test & 11 states; 4 mechanism groups, 3 budgets, 20~seeds & Conditional counts and shared kernel grid; supervised selectors additionally use the declared validation set \\
Coding priors & 5 mechanism groups, 6 budgets, 30 seeds & Full or restricted finite program library; same known noise for all dictionary methods \\
Operator dictionary & 10 seeds; 24 training, 8 validation, 12 test systems per seed & Shared training-only features and operator dictionary; short test prefixes \\
\bottomrule
\end{tabularx}
\end{table}\vspace{-3pt}

The main numerical runs record Python 3.14.5, NumPy 2.5.3, SciPy 1.18.1 and
pandas 3.0.6. Execution records specify the software versions and hashes for the numerical calculations. Section~\ref{sec:controlled-validation} gives the reporting conventions.
The study-specific descriptions below identify the independent replicates. Ground-truth conditional laws enter
synthetic scoring and designated oracle controls only.

\subsection{Exact Identities and Independent Implementations}\label{sec:population-experiments}

We begin by checking the exact formulas underlying the population and
sampling arguments in \Cref{sec:population,sec:prefix-rates}.
Two rational-arithmetic implementations verify the centered two-step witness, including its 24 support laws and identical one- and two-cylinder projections. At $h=0.08$ and $\alpha=1/2$, ordinary squared MMD is exactly zero, bicausal squared MMD is $3646438/5151650625\simeq0.000707819$, and ordinary cubed MMD is $11/46875\simeq0.000234667$. These are exact fractions, not values rounded to zero. A second scale $h=0.04$ also separates the squared kernels.

The parity calculations check the vanishing powers, first nonzero interaction, exponential-kernel signal, and recurrent closed form. Independent direct likelihood enumeration checks the finite-episode information formula in tiny problems. At observation noise $0.1$, the exact Bayes error for $d_{\mathrm{br}}=8$ is about $0.25789$ with 32 episodes and $0.04677$ with 64. More observations change the information available even before a learning algorithm is~chosen.

\subsection{Unnormalized Two-Sample Tests on the Separating Populations}\label{sec:separating-tests}
The exact separation above establishes a nonzero population signal, but it
does not determine the power of the finite-sample methods in
Appendix \ref{sec:methods}. The unnormalized test samples 100 or 300 system laws per group from the centered populations. A system is observed either exactly or through 128 or 2048 independent depth-two trajectories, with Jeffreys pseudocount $1/2$ on the four leaf probabilities. The sensitivity scale $h$~=~0.04 uses exact laws only. An eight-setting exploratory grid has 20 independent null and 20~alternative trials per setting. For more precise power estimates, the two primary $h$~=~0.08, $n=300$~settings (exact laws and 2048 paths per law) each use a separate set of 200~independent null and 200 alternative trials, with disjoint seeds and unchanged kernels. All methods share the same systems and 199 balanced random permutations within a trial, with rejection level $0.05$.

The statistic was the equal-group biased MMD. Comparators included ordinary, bicausal and Bhattacharyya powers one to three, plus RBF kernels at four predeclared multiples of the pooled median distance. A multiscale RBF maximum was evaluated under every permutation using label-independent pooled normalizers. It did not select bandwidth by alternative power.
Precisely, on the four-dimensional leaf-mass vectors the witness RBF is
$K_b(p,p')=\exp[-\|p-p'\|^2/(2b m)]$, where $m$ is the median of
positive pooled squared distances and $b\in\{0.125,0.5,1,2\}$.
The covariance-normalized test uses the same bandwidth convention and grid.

The exact positive signal alone does not produce strong unnormalized power.
Table~\ref{tab:power-precision} reports the 200-trial primary estimates.
Squared bicausal power is only $0.060$ with exact laws and $0.065$ with
2048 trajectories per law. Cubing the kernel improves detection here, but
the multiscale RBF remains much stronger. The confidence intervals describe
repeated sampling at each fixed setting, not uncertainty about the exact
population MMD. A zero population witness does not imply that a finite-sample
test can never reject.

For exact-law and 2048-path null samples, respectively, ordinary and bicausal
squared rejection fractions are $0.045$ and $0.035$; multiscale RBF fractions
are $0.035$ and $0.025$. These 200-trial estimates are descriptive and do not
establish exact nominal size. Full Wilson intervals, all fourteen methods,
the broader exploratory grid and every permutation score are supplied.
The covariance-normalized test below evaluates the effect of rescaling the
available features on its independently specified grid.

\begin{table}[H]
\caption{Primary unnormalized two-sample power: rejection fractions and Wilson
95\% intervals over 200 independent alternative trials per setting, with
300 laws per group and $h=0.08$. All methods use identical systems and
permutation labels within each trial.}
\label{tab:power-precision}

\begin{tabularx}{\textwidth}{LRR}\toprule
\textbf{Kernel} & \textbf{Exact Laws} & \textbf{2048 Paths/Law} \\\midrule
Ordinary squared & $0.045\;[0.024,0.083]$ & $0.035\;[0.017,0.070]$ \\
Bicausal squared & $0.060\;[0.035,0.102]$ & $0.065\;[0.038,0.108]$ \\
Bicausal cubed & $0.175\;[0.129,0.234]$ & $0.100\;[0.066,0.149]$ \\
Multiscale RBF & $1.000\;[0.981,1]$ & $1.000\;[0.981,1]$ \\\bottomrule
\end{tabularx}\end{table}

\begin{enumerate}[label=,leftmargin=0em,labelsep=4mm]
\item {{Covariance normalization on the centered depth-two witness.}}
\end{enumerate}

The covariance-normalized experiment uses classical kernel Fisher
normalization \cite{harchaoui2007}. For the pooled sample of $N=2n$ process laws,
we form $G_c=C_N G C_N$ using the pooled Gram matrix $G$ and the centering matrix $C_N=I_N-\boldsymbol1\boldsymbol1^\top/N$. We then form $F=G_c(G_c+N\lambda I)^{-1}$, and $T=s^\top Fs$, where
$s_i=\pm1/n$. All preprocessing uses the pooled sample without labels, so the
same $F$ is used for the observed and 199 permuted labelings. The primary
$\lambda=10^{-4}$, three sensitivity values, 40 independent seeds, and the complete
comparison grid were fixed before the covariance-normalized run. Its seeds
are disjoint from those of the unnormalized test. Each process law is either
observed exactly or estimated from independent depth-two trajectories using
leaf pseudocount $1/2$.

\begin{table}[H]
\caption{Rejection fractions at level $0.05$ over 40 trials on the centered
$h=0.08$ witness. All whitened columns use the predeclared $\lambda=10^{-4}$.
RBF$0.125$ is one predeclared bandwidth; RBF max calibrates the maximum over
all four bandwidths by permutation. The full regularization and bandwidth
grids are retained in the experiment archive.}
\label{tab:whitenedwitness}

    \centering
\begin{tabularx}{\textwidth}{RRCCCCCC}

\toprule
\boldmath{$n$} & \textbf{Paths/Law} & \textbf{Raw} \boldmath{$(k_{\bc,1/2}^{(2)})^2$} & \textbf{White} \boldmath{$(k_{\bc,1/2}^{(2)})^2$} & \textbf{White} \boldmath{$(k_{\mathrm{ord},1/2}^{(2)})^2$} & \textbf{White} \boldmath{$k_{\rm BH}^2$} & \textbf{RBF0.125} & \textbf{RBF Max}\\
\midrule
100 & 128    & 0.100 & 0.225 & 0.075 & 0.050 & 0.950 & 0.425\\
100 & 2048   & 0.050 & 1.000 & 0.150 & 0.050 & 1.000 & 1.000\\
100 & oracle & 0.050 & 1.000 & 0.125 & 0.050 & 1.000 & 1.000\\
300 & 128    & 0.050 & 0.700 & 0.125 & 0.050 & 1.000 & 1.000\\
300 & 2048   & 0.000 & 1.000 & 0.150 & 0.000 & 1.000 & 1.000\\
300 & oracle & 0.075 & 1.000 & 0.075 & 0.025 & 1.000 & 1.000\\
\bottomrule
\end{tabularx}

\end{table}\vspace{-3pt}

The whitened squared bicausal-overlap test rejects in all 40 tested alternative trials in each setting
with exact laws or 2048 trajectories per law (40/40; Wilson 95\% interval $[0.912,1]$).
With 128 trajectories, power is $0.225$ at $n=100$ and $0.700$ at $n=300$;
their Wilson 95\% intervals are $[0.123,0.375]$ and $[0.546,0.819]$.
Generic RBF remains stronger. Across 240 null trials, primary rejection
rates are $.050$ for whitened squared bicausal overlap, $.054$ for ordinary squared, $.050$ for
BH squared, and $.0375$ for multiscale RBF. Whitening cannot create a missing
population mean feature; these results demonstrate the constructed
representation distinction using an established test, rather than a novel
test or superiority to generic kernels. Regularization is consequential:
at $n=300$ and 128 trajectories, power for whitened squared bicausal overlap across
$\lambda\in\{10^{-5},10^{-4},10^{-3},10^{-2}\}$ is
$0.975,0.700,0.175,0.050$, respectively; the primary setting is not replaced by
the best observed sensitivity result.
The exact zero-discrepancy assertion concerns the true process-law populations.
Estimating each law from finitely many paths changes those populations and
can introduce ordinary-kernel signal; an alternative rejection fraction
above $.05$ in those cells is not itself a null-calibration failure.

\subsection{Learning Labels of Shared Branching Mechanisms}\label{sec:parity-study}
\textls[-15]{The two-sample tests examine population discrimination. We now use the
finite-episode model of Theorem~\ref{thm:pop-information} for supervised
prediction, comparing the interaction kernels and specified mechanism
library introduced in Appendix \ref{sec:methods} at matched information
budgets.}

For $d_{\mathrm{br}}=4,8$, each system has independent fair branch types and a label given by their full parity. Repeated episodes query a uniform branch and observe its type through a channel with error $0.1$. Each system has
$n=\lceil c d_{\mathrm{br}}\log d_{\mathrm{br}}\rceil$ episodes for $c\in\{0.5,2,8\}$.
The six resulting episode budgets are 3, 12, 45 for $d_{\mathrm{br}}=4$, and 9, 34, 134 for $d_{\mathrm{br}}=8$. All methods receive the same vector of posterior branch means under the supplied channel and independent-bit prior. This vector is equivalent to the signed posterior means used by the mask model; its inversion does not require labels. Known routing structure and known noise are explicit favorable assumptions.
More precisely, the kernel input is the noisy next-response probability
$p_j=0.1+0.8\Pr(Z_j=1\mid D)=0.5+0.4m_j$, where
$m_j=\E[2Z_j-1\mid D]$. The raw episode kernel uses $\alpha=0.5$.

Training uses 32, 128 or 512 labeled systems, validation 128, and test 1024. Ten independent seeds give 180 configurations. Smaller training sets are prefixes of the same 512-system pool; validation and test are separate. Kernel ridge regression uses a fixed label offset $1/2$ and $K+\lambda_{\rm reg} I$, with $\lambda_{\rm reg}\in\{10^{-6},10^{-4},0.01,1,100\}$. RBF scale and recurrent discount also have fixed grids. Selection uses validation \emph{{unclipped}} squared error only. The primary metric is squared prediction loss, because the RKHS obstruction applies before nonlinear clipping. Clipped Brier score, log loss, classification accuracy and discrepancy from the exact oracle probability are retained as secondary outcomes.
Specifically, RBF uses $\exp(-\gamma\|p-p'\|^2)$ with
$\gamma\in\{.25,1,4,16\}$, and recurrent kernels use
$\alpha\in\{0.5,0.8,0.95\}$.

The full run contains 2,520 method evaluations and 14,400 kernel-grid evaluations. The primary table reports representative low- and high-data regimes; Supplementary Materials S1 provide all configurations. Plus/minus denotes a 95\% Student-$t$ half-width across the ten independent datasets. The configurations share test sets.

\begin{table}[H]
\caption{Squared prediction loss (mean $\pm$ 95\% across-seed halfwidth). Columns give contexts/labeled training systems/episodes per system. All other settings are retained in the package.}
\label{tab:population}

\begin{tabularx}{\textwidth}{lccc}
\toprule \textbf{Method} & \textbf{4/128/45} & \textbf{8/32/134} & \textbf{8/512/134}\\\midrule
Raw AOT/ordinary & $0.2508 \pm 0.0012$ & $0.2510 \pm 0.0013$ & $0.2519 \pm 0.0025$\\
AOT degree 2 & $0.2511 \pm 0.0029$ & $0.2503 \pm 0.0005$ & $0.2541 \pm 0.0056$\\
AOT degree $d_{\mathrm{br}}$ & $0.0041 \pm 0.0007$ & $0.2514 \pm 0.0031$ & $0.2502 \pm 0.0003$\\
AOT context product & $0.0040 \pm 0.0007$ & $0.2506 \pm 0.0011$ & $0.2179 \pm 0.0082$\\
AOT recurrent & $0.0040 \pm 0.0007$ & $0.2504 \pm 0.0005$ & $0.2551 \pm 0.0036$\\
Raw Bhattacharyya & $0.2510 \pm 0.0015$ & $0.2519 \pm 0.0024$ & $0.2512 \pm 0.0012$\\
Bhattacharyya product & $0.0042 \pm 0.0007$ & $0.2501 \pm 0.0002$ & $0.2504 \pm 0.0003$\\
Bhattacharyya recurrent & $0.0042 \pm 0.0008$ & $0.2523 \pm 0.0028$ & $0.2524 \pm 0.0034$\\
Parameter RBF & $0.0040 \pm 0.0007$ & $0.2211 \pm 0.0020$ & $0.0359 \pm 0.0042$\\
Finite coded mask mixture & $0.0040 \pm 0.0007$ & $0.0005 \pm 0.0003$ & $0.0005 \pm 0.0003$\\
Uniform mask mixture & $0.0040 \pm 0.0007$ & $0.0005 \pm 0.0003$ & $0.0005 \pm 0.0003$\\
Restricted mask library & $0.2500 \pm 0.0000$ & $0.2500 \pm 0.0000$ & $0.2500 \pm 0.0000$\\
Oracle mask & $0.0040 \pm 0.0007$ & $0.0005 \pm 0.0003$ & $0.0005 \pm 0.0003$\\
\bottomrule\end{tabularx}
\end{table}

With four contexts and 45 episodes, interaction-complete and recurrent representations remove the raw-kernel squared-loss obstruction: several reach a loss of about $0.004$ with 128~labeled systems, while raw overlap remains near $0.25$. Comparable probability-product and RBF constructions also succeed. This tests the role of interactions, not superiority of the AOT kernel.

With eight contexts and 134 episodes, universality is insufficient for good performance at the tested budgets. The specified parity-mixture model reaches the oracle loss, about $0.00046$, with only 32 labeled systems; the tested general kernels require substantially more data and several still fail at 512 systems. The uniform mask-only prior performs equally well, whereas the misspecified low-order library stays near $0.25$. The gain, therefore, comes from the correct shared-mechanism family, not a demonstrated special advantage of its code weights. At nine episodes per eight-context system, even the oracle loss is about $0.25$; no method can remove the missing observation information.

\begin{figure}[H]
\includegraphics[width=\linewidth]{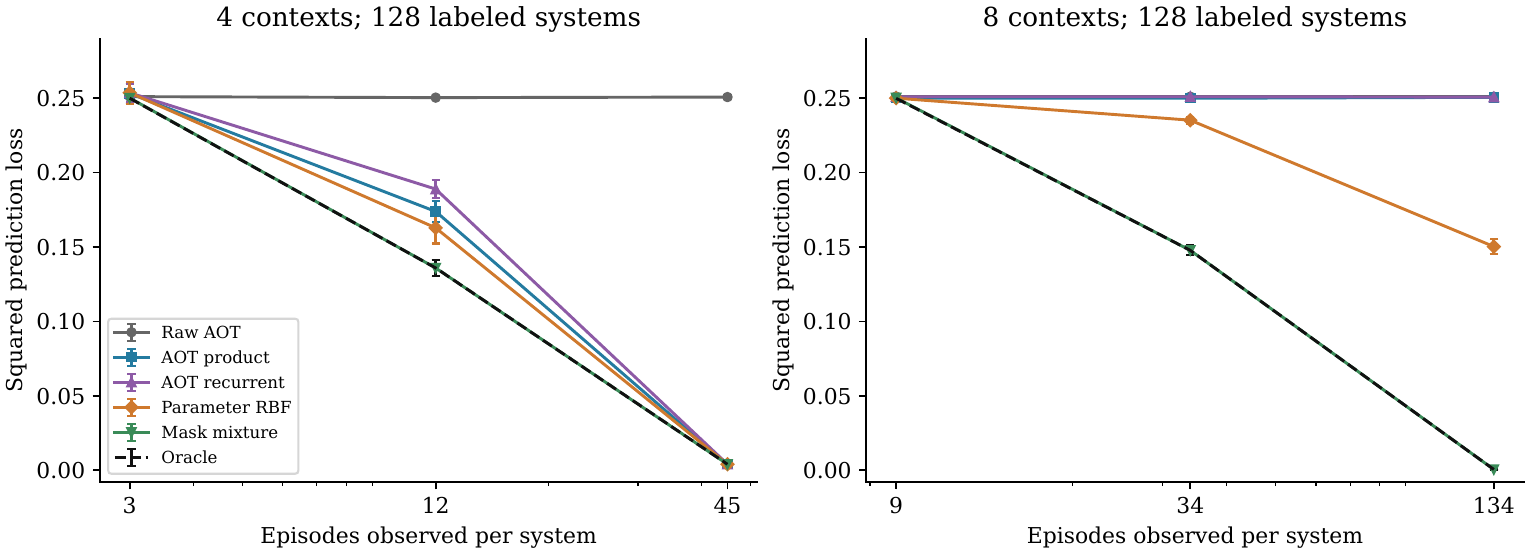}
\caption{{Squared}
 prediction loss versus episodes per system, with 128 labeled training systems and ten seeds. The left panel shows a regime where interaction-complete and recurrent representations work; the right shows that only the specified parity family attains the available information limit with eight contexts at this training budget. Error bars are 95\% across-seed intervals. The oracle knows the true parity mask.}
\label{fig:population-learning}
\end{figure}

\subsection{Sharp Metric Constants and Empirical-Rate Diagnostics}
The preceding experiments concern learning from sampled systems. To separate
those outcomes from estimation of an individual process law, we return to
the sharp distance comparison and empirical-error formulas of
\Cref{sec:prefix-rates} and evaluate them directly.

An independent rational test verifies 45 rare-spine comparisons and 45 binomial absolute-deviation identities. At $\alpha=1/2$, horizon 32 and spine parameter $0.001$, the ratio of bicausal to ordinary prefix distance is $2.99799999907$, approaching the sharp upper constant three. This concerns distances between individual laws and does not contradict their different population-kernel thresholds.

The rate experiment evaluates exact binomial mean-deviation expressions, with an explicit omitted-tail bound, rather than fitting slopes to Monte Carlo noise. As $n$ increases from 16 to $16{,}777{,}216$, $\sqrt n\,\E W_{\mathrm{ord},\alpha}$ changes from about $0.762$ to $0.840$ for fair bits with $\alpha=1/2$; from $1.361$ to $4.660$ at the critical $\alpha=1/\sqrt2$~and from $0.980$ to $3.769$ for Bernoulli$(0.1)$ with $\alpha=0.8$. The last case satisfies the Shannon-based root-$n$ prediction but violates the proved R\'enyi criterion. The proof establishes divergence; the finite numerical grid corroborates its direction and is not itself an asymptotic proof.\vspace{-3pt}

\begin{figure}[H]
\includegraphics[width=.87\linewidth]{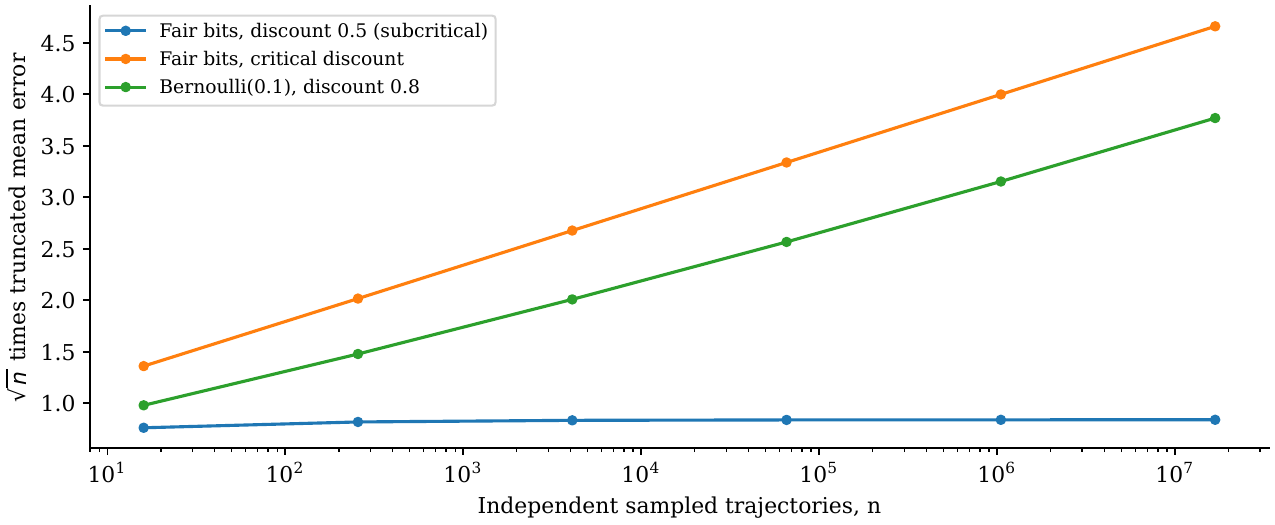}\vspace{-3pt}
\caption{Numerical evaluations of exact mean empirical ordinary transport error, multiplied by $\sqrt n$. The subcritical control stabilizes, while critical and nonuniform counterexample curves increase. The sum is truncated with a separately recorded rigorous tail bound; floating-point evaluation error is not included in that bound.}
\label{fig:empirical-rates}
\end{figure}

\subsection{Additional Forecasting and Dynamical-System Diagnostics}\label{sec:additional-forecasting}
The conditional-law methods of Appendix \ref{sec:methods} also allow a
forecasting diagnostic in which the fitted representation can be
misspecified or coarsened. Supplementary Materials S1 evaluate local predictive kernels on first-
and second-order synthetic sources and a binary event from the Beijing
PM2.5 dataset \cite{uci_pm25}. The real task predicts whether concentration
six hours ahead reaches the training-period median, using a 72-h history.
Training uses 2010--2012, validation 2013, and test 2014; every history and
target stays within its split. Missing observations are excluded without
interpolation. There are 400 training, 400~validation and 556 test windows.
These descriptive binary-event scores use overlapping windows from one series.

The Brier score of the depth-five bicausal overlap kernel forecast was $0.1694$, compared with $0.1583$ for
Bhattacharyya overlap and $0.1501$ for calibrated persistence. A logistic
baseline using continuous concentration lags scored $0.1322$; it has richer
inputs than the binarized-law methods.
Supplied-grid ring and Lorenz tests were solved equally well by all
transition-aware methods. Exact bridges exposed prior-dependent path laws
despite identical marginal fits; uniform transformation priors matched coded
priors on favorable library tasks.

Sampling-clock diagnostics verify finite-Markov small-perturbation scales, a physical-time continuous-chain limit, and the degeneration of exact sequential agreement for finely sampled Brownian drifts. Maximal-agreement diffusion obstructions and Hellinger spectral scales have important prior art \cite{ernst2019,daskalakis2018}. These diagnostics guide representation choices but are not presented as a new general continuous-time transport theory.
\subsection{Alphabet Resolution at a Fixed Forecasting Target}\label{sec:alphabet-control}

The environmental diagnostic above cannot by itself distinguish a limitation
of prefix geometry from information lost by binarization. We, therefore, hold
its six-hour binary target and all 400/400/556 chronological windows fixed,
while representing the 72-h input histories using $q=2,4,8$ symbols.
Quantile cut points are fitted to finite 2010--2012 concentrations only;
the middle cut remains $73$, and no additional windows are dropped. Each
local transition row receives total pseudocount one, split equally among its
$q$ destinations, so increasing $q$ does not increase the prior mass.
The forecast initial law is reached after six transitions from the final
observed symbol. Direct prediction sums its upper-half bin probabilities.

Both prefix kernels use $H=3$, discount $1/2$ and identical deterministic
padding at every alphabet size; thus horizon is held fixed within this
control. The depth-five and infinite-horizon scores reported in the forecasting
experiment use separate configurations. For each representation, validation Brier selects from the same
five-value ridge grid, with the training prevalence intercept and no refit.
Table~\ref{tab:alphabet-control} reports every alphabet, rather than selecting
resolution using test risk. The target is unchanged binary-event prediction,
not a multiclass or continuous-concentration task.

Moving from two to four symbols reduces the listed risks, but eight symbols
does not improve them further. More detailed observations compete with
sparser local transition counts; this control does not establish an optimal
resolution outside this series. The continuous-lag logistic risk $0.1322$
remains below every listed value. Saved quantiles, validation scores,
predictions and monthly block scores make the comparison reproducible.
\begin{table}[H]\centering
\caption{PM2.5 input-resolution control at fixed target, split and $H=3$.
Test Brier scores on 556 windows; these dependent observations from one
series give descriptive comparisons, not independent-data confidence intervals.}
\label{tab:alphabet-control}
\begin{tabularx}{\textwidth}{rRrrr}\toprule
\textbf{Alphabet} \boldmath{$q$} & \textbf{Future Words} \boldmath{$q^3$} & \textbf{Direct Law} & \textbf{Bicausal} & \textbf{Ordinary} \\\midrule
2 & 8 & 0.1809 & 0.1688 & 0.1682 \\
4 & 64 & 0.1725 & 0.1659 & 0.1593 \\
8 & 512 & 0.1780 & 0.1754 & 0.1741 \\
\bottomrule\end{tabularx}\end{table}

\subsection{Measured Cost and Its Limits}\label{sec:runtime-control}
The preceding control also makes alphabet and sample costs explicit.
Table~\ref{tab:kernel-runtime} times complete dense training Gram matrices
on the first $n$ training windows, with the same $H=3$ laws. Each cell is the
median of three timed runs after one warmup, using one numerical-library
thread. The platform, interpreter and NumPy versions are recorded with the
timing data. The RBF uses identical initial and transition probabilities,
with bandwidth fixed from their pooled median
distance. Timings exclude estimating the local laws, choosing that bandwidth,
and solving the subsequent regression. All repeats and the environment
record are supplied.

\begin{table}[H]\small
\caption{Median CPU time in milliseconds for an $n\times n$ training Gram
matrix. All methods form the full matrix. Bicausal evaluation uses blocks
of 32 rows; ordinary overlap enumerates the $q^H$ future~words.}
\label{tab:kernel-runtime}
\begin{tabularx}{\textwidth}{RRRRR}\toprule
\boldmath{$q$} & \boldmath{$n$} & \textbf{Bicausal} & \textbf{Ordinary} & \textbf{Parameter RBF} \\\midrule
2 & 100 & 0.850 & 0.269 & 0.069 \\
2 & 200 & 2.964 & 0.577 & 0.240 \\
2 & 400 & 12.099 & 1.602 & 1.088 \\
4 & 100 & 1.183 & 0.544 & 0.101 \\
4 & 200 & 4.498 & 1.400 & 0.397 \\
4 & 400 & 18.518 & 5.011 & 1.504 \\
8 & 100 & 2.578 & 2.893 & 0.214 \\
8 & 200 & 9.302 & 11.126 & 0.845 \\
8 & 400 & 38.817 & 41.567 & 3.595 \\
\bottomrule\end{tabularx}\end{table}

The generic parameter RBF is fastest in this small-grid implementation.
Bicausal finite-Markov recursion avoids explicit future-word enumeration,
but its dense transition operations cost $O(n^2Hq^2)$; ordinary enumeration
costs $O(n^2q^H)$ for fixed $q>1$. Storing a float64 Gram matrix alone takes
$8n^2$ bytes ($1.28$ MB at $n=400$), before workspaces and the regression
solve. Dense regression adds cubic dependence on $n$ in general. The
finite-tree characteristicness thresholds themselves grow exponentially
with depth; they are population expressiveness statements, not computational
speedups or finite-sample success guarantees. These measurements do not show
that AOT overcomes general optimal-transport or signature-kernel scalability
bottlenecks.
\subsection{Learned Predictive Kernels: A Horizon Benefit}\label{sec:learning-experiments}\label{sec:predictive-experiments}
The forecasting diagnostics above show how a chosen law representation can
limit prediction. We now isolate the horizon obstruction proved in
\Cref{sec:predictive-theory}, using the learning procedure of
Appendix \ref{sec:learning-methods}. This study tests conditional predictive
information rather than the full-tree characteristicness thresholds. Complete
grids, raw predictions, selection scores and checks are supplied. Unless
otherwise stated, intervals use independent seed-level Student-$t$ replicates,
and paired comparisons use the same datasets for both methods.

The repeat/alternate hidden process in Theorem~\ref{thm:history-floor} uses
$p=0.9$, $\rho=0.98$, $\epsilon=0.1$ and 24-symbol histories. Each seed has
256 training, 256 validation and 1024 test trajectories. Three HMM parameters
are estimated using training data only. Every predictive-law method receives
the same fitted model. Kernel width and ridge are selected from the same
20-point validation grid for each method and target lead.

The primary target is the bit two steps ahead. The table reports test Brier
scores (lower is better), with half-widths of 95\% intervals over ten seeds.

\begin{table}[H]
\centering\small
\caption{Lead-two prediction in the repeat/alternate hidden process with 24-symbol histories and 256 training trajectories per seed. Test Brier scores are means over ten independent datasets; the final column gives 95\% Student-$t$ half-widths across datasets. Longer predictive laws improve the one-step representation, while the directly fitted HMM has the lowest listed mean risk.}
\label{tab:history-kernels}
\begin{tabularx}{\textwidth}{LrR}
\toprule
\textbf{Representation} & \textbf{Brier} & \textbf{95\% Half-Width} \\
\midrule
Bicausal AOT, H = 1 & 0.252047 & 0.001709 \\
Bicausal AOT, H =2 & 0.212958 & 0.002123 \\
Bicausal AOT, H =  4 & 0.213131 & 0.002124 \\
Ordinary AOT, H = 2 & 0.212933 & 0.002036 \\
Bhattacharyya, H = 2 & 0.212522 & 0.004483 \\
RBF on fitted belief & 0.212528 & 0.004553 \\
RBF on observed history & 0.222337 & 0.006413 \\
Last-symbol conditional frequency & 0.212159 & 0.004086 \\
Direct fitted HMM & 0.203826 & 0.004046 \\
\bottomrule
\end{tabularx}
\end{table}

The last-symbol baseline estimates the lead-two conditional event probability from training counts with Jeffreys smoothing and uses the same test sets.

The paired improvement from bicausal H = 1 to H = 2 is 0.039089, with 95\%
half-width 0.003259. Theorem~\ref{thm:history-floor} explains the one-step
information loss: its lower bound applies to predictors receiving the fitted
one-step law alone, not to those also receiving the raw history or filtered
belief. Increasing $H$ from two to four offers little further
improvement in this setting. Ordinary AOT, Bhattacharyya and belief-RBF
features are competitive with bicausal AOT; the direct fitted-HMM probability
performs best among the listed methods. This supports predictive sufficiency,
not a special advantage of the bicausal construction. Proposition~\ref{prop:history-kernel}
guarantees kernel validity, whereas this comparison tests the information
retained by the history-to-law map. The oracle-law control, all three target
leads and every validation candidate are retained in Supplementary Materials S1.

\subsection{Direct Dynamics Fitting: Transitions Resolve Occupancy Ambiguity}\label{sec:direct-fitting-study}
The preceding predictive-kernel study fixes a fitted model and varies its
representation. Here the process-fitting route of
Appendix \ref{sec:dictionary-objective} estimates the dynamics themselves
from ordered observations. Every model in the cycle families of Proposition~\ref{prop:hidden-orientation}
has the same stationary one-symbol law.
The invariant-only objective, therefore, ties all 41 candidates and abstains
on orientation. All full-block methods search the same candidate grid using
the same independent stationary episodes: four symbols for observed states
and six for binary observations. The one-parameter candidate family is
supplied, so this is a controlled identification problem rather than
unrestricted dynamics discovery. The table reports exact population KL between
the true full-block law and the fitted law, averaged over four fixed
parameters and twenty independent datasets per parameter. Uncertainty first averages the four risks within each seed, then uses the twenty independent seed averages (19 degrees of freedom); it is not an interval over a population of generating parameters.

\begin{table}[H]
\centering
\caption{Direct fitting in the supplied 41-candidate cycle family. Entries are mean exact full-block KL risks with 95\% Student-$t$ half-widths. Each of 20 independent seed replicates first averages the four fixed generating parameters, so the intervals quantify repeated-data uncertainty for that fixed four-parameter average. Observed-state blocks have length four and binary-observation blocks length six. Likelihood and RBF-MMD remain strong alternatives to prefix transport.}
\label{tab:direct-fitting}

    \centering
\begin{tabularx}{\textwidth}{m{2.8cm}<{\raggedright}rrrrr}
\toprule
\textbf{Observations} & \textbf{Episodes} & \textbf{Ordinary} & \textbf{Bicausal} & \textbf{RBF-MMD} & \textbf{Likelihood} \\
\midrule
Observed states & 64 & 0.0189 $\pm$ 0.0062 & 0.0217 $\pm$ 0.0103 & 0.0110 $\pm$ 0.0037 & 0.0062 $\pm$ 0.0020 \\
Observed states & 256 & 0.0026 $\pm$ 0.0008 & 0.0022 $\pm$ 0.0009 & 0.0030 $\pm$ 0.0008 & 0.0011 $\pm$ 0.0005 \\
Observed states & 1024 & 0.0011 $\pm$ 0.0004 & 0.0011 $\pm$ 0.0003 & 0.0008 $\pm$ 0.0003 & 0.0005 $\pm$ 0.0003 \\
Binary observations & 64 & 0.0125 $\pm$ 0.0033 & 0.0155 $\pm$ 0.0048 & 0.0109 $\pm$ 0.0027 & 0.0090 $\pm$ 0.0027 \\
Binary observations & 256 & 0.0031 $\pm$ 0.0011 & 0.0041 $\pm$ 0.0013 & 0.0030 $\pm$ 0.0013 & 0.0028 $\pm$ 0.0011 \\
Binary observations & 1024 & 0.0013 $\pm$ 0.0003 & 0.0015 $\pm$ 0.0004 & 0.0009 $\pm$ 0.0002 & 0.0007 $\pm$ 0.0002 \\
\bottomrule
\end{tabularx}
\end{table}\vspace{-3pt}

For binary observations at 1024 episodes, bicausal and ordinary AOT each
recover the orientation in 87.5\% of the 80 datasets; RBF-MMD achieves 90\%
and likelihood 92.5\%. At 64 episodes, the corresponding bicausal rate is
68.75\%. Three-symbol blocks cannot distinguish the two directions at the
population level; four observations can distinguish the two orientations, as Proposition~\ref{prop:hidden-orientation} proves.
This failure below four is an information
obstruction shared by every estimator on that block representation.
Likelihood or RBF-MMD often matches or improves the AOT fit. Thus the
experiment validates a process-law fitting route and a horizon requirement,
without establishing statistical efficiency superior to familiar losses.

All 11,040 selected estimates were checked against saved loss surfaces.
Ordinary and bicausal distances passed 36 comparisons against independently
solved leaf-space and nested conditional linear programs, including zero
probabilities. Short-horizon ablations intentionally discard later symbols
from each available episode and are labeled as information ablations.

\subsection{Process-Aware MMD and a Stability Surrogate}\label{sec:mmd-selection}

Appendix \ref{sec:learning-methods} distinguishes a predictive objective
from unrestricted discrepancy minimization. The following stress test
examines that distinction using positive transition models on 11 labeled states. The
common-Markov identity in Proposition~\ref{prop:markov-reduction} reduces
future-law distance to total variation between
estimated transition rows. Kernel width is selected either by subsampling
MMD, a fixed-nugget KF-style stability surrogate, validation NLL, or their
declared combination. The downstream estimator is a positive conditional
kernel smoother, not a kernel ridge regressor. The stability surrogate uses
a fixed nugget in an augmented sample-index kernel; its outcome cannot be
attributed to all implementations of noiseless Kernel Flows.

\textls[--15]{Across all 240 configurations, pure MMD selects the constant-kernel choice
$\gamma=0$. The fixed-nugget stability surrogate selects $\gamma\le0.1$.
For the nonuniform mechanisms, supervised validation avoids this collapse,
but does not establish an
advantage over the validation-tuned conditional-count baseline. Table~\ref{tab:mmd-selection}
shows excess multiclass Brier risk at 66 training episodes; 66 independent
validation episodes are available to the supervised~selectors.}

\begin{table}[H]
\centering
\caption{Excess multiclass Brier risk for the 11-state mechanism study with 66 training and 66 independent validation episodes, averaged over 20 independent datasets per group, with 95\% Student-$t$ half-widths (19 degrees of freedom). Groups are not pooled. Supervised selection avoids constant-kernel collapse, but the tuned conditional-count baseline has lower risk in these settings.}
\label{tab:mmd-selection}
\begin{tabularx}{\textwidth}{m{4cm}<{\raggedright}rrr}
\toprule
\textbf{Selector} & \textbf{Translation} & \textbf{Affine} & \textbf{Cubic} \\
\midrule
MMD & 0.4564 $\pm$ 0.0029 & 0.4566 $\pm$ 0.0033 & 0.4573 $\pm$ 0.0026 \\
KF-style surrogate & 0.4560 $\pm$ 0.0029 & 0.4560 $\pm$ 0.0030 & 0.4569 $\pm$ 0.0026 \\
Validation NLL & 0.1295 $\pm$ 0.0081 & 0.1291 $\pm$ 0.0103 & 0.1365 $\pm$ 0.0129 \\
NLL + MMD & 0.1295 $\pm$ 0.0081 & 0.1291 $\pm$ 0.0103 & 0.1365 $\pm$ 0.0129 \\
Tuned row baseline & 0.0749 $\pm$ 0.0194 & 0.0888 $\pm$ 0.0185 & 0.0962 $\pm$ 0.0221 \\
\bottomrule
\end{tabularx}
\end{table}

\subsection{Finite Code Priors: A Measurable Inductive Bias}\label{sec:finite-code-study}
The MMD study varies how a representation is selected. We now hold the
mechanism library fixed and examine the prior weights specified in
Appendix \ref{sec:finite-code-grammar}. The complete library has 122 mechanisms: a uniform model, affine permutations
and cubic shifts modulo 11. A declared prefix-free grammar gives shorter
codes to named translation and reflection operations. Its normalized
$2^{-L}$ prior is compared with a uniform prior on the identical library.
The generating mechanism is shared across each dataset, and the noise rate
is known equally to all dictionary methods. This is extra structural
information relative to unrestricted empirical row estimation.

At two training transitions, code-prior gains depend on the truth group.
The table reports excess multiclass Brier risk:

\begin{table}[H]
\centering\small
\caption{Finite-library prediction after two training transitions. Entries are mean excess multiclass Brier risks over 30 datasets per truth group. Differences are code-prior minus uniform-prior risks, with 95\% Student-$t$ half-widths for the paired differences. The declared code helps some mechanism groups and harms general affine mechanisms.}
\label{tab:code-priors}
\begin{tabularx}{\textwidth}{m{4cm}<{\raggedright}rrrr}
\toprule
\textbf{True Group} & \textbf{Uniform Prior} & \textbf{Code Prior} & \textbf{Difference} & \textbf{95\% Half-Width} \\
\midrule
Uniform & 0.113550 & 0.029938 & $-$0.083612 & 0.024064 \\
Translation & 0.287283 & 0.212962 & $-$0.074321 & 0.022361 \\
Reflection & 0.271551 & 0.254831 & $-$0.016720 & 0.029678 \\
General affine & 0.301261 & 0.446087 & 0.144826 & 0.067091 \\
Cubic & 0.377960 & 0.365673 & $-$0.012287 & 0.024858 \\
\bottomrule
\end{tabularx}
\end{table}

Differences are paired code-minus-uniform risks; the intervals use 30
seed-level differences for each truth group. Negative differences favor the
code prior. The grammar helps mechanisms it
favors and can hurt others. The complete results include six sample budgets,
Bayesian mixtures and ML/MDL point estimates, and a restricted library that
omits cubic mechanisms. Failure under that restriction remains visible even
with substantially more data. These are comparisons of specified computable
priors; no empirical Kolmogorov complexity is claimed. Standard finite-mixture
evidence and regret identities were verified independently of the risk scores.

\subsection{A Shared Operator Dictionary Improves Short-Data Estimation}\label{sec:operator-dictionary-study}
The process-law and fixed-library experiments estimate each system separately.
The dictionary construction in Appendix \ref{sec:dictionary-objective}
instead shares estimated operators across systems in common observable
coordinates. To evaluate the benefit of that shared structure, the operator
experiment uses binary observations of two-state hidden systems,
with observation-flip probability $0.2$ and both hidden switching probabilities
drawn independently and uniformly from $[0.03,0.30]$. Each of ten seeds supplies
24 training, eight validation and 12 held-out systems. A common three-step
future-law representation is estimated from four-symbol histories in the
training-system trajectories only. Five feature maps are orthonormalized under the same training
occupancy weights; all include the same constant and observed-bit readout.
The primary configuration uses four features, four dictionary atoms and
32 observed transitions from each held-out system. Test risk is the
stationary conditional-probability MSE given the last four symbols. Exact
conditional probabilities are used only for scoring. Because the four-symbol
history process is generally not Markov, this target is a one-step conditional
projection, not identification of the complete hidden~dynamics.

The dictionary consists of medoids of training-system lag operators;
short-trajectory prediction determines simplex coordinates. This tests one
way to construct shared observable coordinates for operator learning
\cite{germain2026dictionary}, with a linear operator decoder. It is not a
reproduction of DOODL's spectral-factor optimization. Independent ridge and
training-pooled conditional-count shrinkage are tuned on validation systems.

\begin{table}[H]
\centering
\caption{Conditional-probability MSE for held-out hidden systems with four features, four dictionary atoms and 32 observed transitions. Means and 95\% Student-$t$ intervals use ten seed-level averages, each over 12 held-out systems. Sharing operators reduces risk relative to independent fitting; these marginal intervals do not establish an AOT-specific feature advantage.}
\label{tab:operator-dictionary}
\begin{tabularx}{\textwidth}{lrr}
\toprule
\textbf{Estimator} & \textbf{Conditional MSE} & \textbf{95\% Interval} \\
\midrule
Bicausal features, independent fit & 0.027147 & [0.022701, 0.031592] \\
Bicausal features, dictionary & 0.005373 & [0.004759, 0.005987] \\
Ordinary features, dictionary & 0.005327 & [0.004707, 0.005947] \\
Bhattacharyya features, dictionary & 0.005170 & [0.004511, 0.005828] \\
Linear predictive features, dictionary & 0.005881 & [0.004596, 0.007165] \\
History RBF, dictionary & 0.006091 & [0.005169, 0.007013] \\
\bottomrule
\end{tabularx}
\end{table}

The paired dictionary-minus-independent difference for bicausal features is
$-0.021774$, with 95\% interval $[-0.025882,-0.017666]$. This is a substantial
benefit from shared structure within the stated family and data budgets.
Intervals first average the 12 held-out systems within each seed, then use
the ten independent seed means. Bicausal AOT does not establish a feature
advantage over the three designated alternatives: all corresponding
Bonferroni-adjusted 98.333\% paired intervals include zero.
Training-pooled conditional-count
shrinkage is also a strong baseline, with MSE approximately 0.006439.

The 16-dimensional completion spans every function of the 16 four-bit
histories. Predictions under the five feature maps then agree within
$6.4\times10^{-14}$, as orthogonal invariance predicts. This exact control
locates the source of any compressed-feature difference in representation
selection or regularization, not in an intrinsic superiority of a full-rank
coordinate system. Null feature directions are explicitly completed to reach
this full span; the equality does not assert that every uncompleted kernel
has rank 16. All 186 cells and 22,320 per-system test rows are retained,
including dimensions four, eight and 16, dictionary sizes two, four and eight,
and observation budgets 32, 128 and 512. The finite-state bound in
Proposition~\ref{prop:conditional-operator} motivates conditional-law fitting,
but does not supply a hidden-process identification or spectral-convergence
guarantee for this experiment.

\subsection{Spectral OT for Operator Selection and Fitting}
The dictionary comparison above establishes the role of shared operators
in the coordinates of Appendix \ref{sec:dictionary-objective}. To examine
the separate effect of spectral geometry on their selection and fitting,
an exploratory extension uses ten fresh seeds, four features and four atoms. Its protocol was fixed
after the preceding operator results were inspected and before generating
the extension's datasets; it was not an externally preregistered study.
Every $4\times4$~lag
operator is represented by its four eigenvalue--projector pairs, with uniform
weights. For rank-one spectral projectors $P,Q$, its ground cost is\vspace{5pt}
\[
 C((\lambda,P),(\nu,Q))
 =\tfrac14|\lambda-\nu|^2+
   \tfrac34\left(1-
    \frac{|\langle P,Q\rangle_F|^2}{\|P\|_F^2\|Q\|_F^2}\right).
\]
Balanced OT is solved exactly by minimum-cost assignment, divided by four.
This is an explicit squared-chordal spectral-OT variant, related to the
eigenvalue--projector geometry used by DOODL \cite{germain2026dictionary}.
It does not reproduce that work's log-Martin ground cost.

The extension crosses Frobenius or spectral-OT medoid selection with two
coordinate fits: the existing continuous-simplex predictive loss, or
spectral OT against a short-trajectory operator over a fixed 35-point simplex
grid. The decoder is a linear convex combination of lag operators. Thus spectral
OT is used for dictionary selection and fitting. DOODL's projected
spectral-factor decoder and Riemannian atom optimization are not implemented;
the experiment evaluates this simpler operator prototype.

For bicausal features and 32 transitions, conditional-probability MSE is as follows:

\begin{table}[H]
\centering
\caption{Spectral-OT extension with bicausal features, four features, four atoms and 32 observed transitions per held-out system. Conditional-probability MSE is averaged over ten fresh seed-level datasets, each containing 12 held-out systems. Training-pooled count shrinkage has the lowest listed mean; adjusted paired intervals for the two designated spectral comparisons are reported in the text.}
\label{tab:spectral-extension}
\begin{tabularx}{\textwidth}{LR}
\toprule \textbf{Estimator} & \textbf{Conditional MSE}\\
\midrule
Independent ridge & 0.037383\\
Frobenius selection, predictive fit & 0.007377\\
Frobenius selection, spectral fit & 0.006916\\
Spectral selection, predictive fit & 0.007917\\
Spectral selection, spectral fit & 0.008451\\
Training-pooled count shrinkage & 0.005555\\
\bottomrule
\end{tabularx}
\end{table}

\textls[-15]{The designated spectral-minus-Frobenius atom-selection difference is
$0.000540$, with adjusted 97.5\% interval $[-0.001674,0.002755]$.
For spectral-selected atoms, spectral-minus-predictive coordinate fitting
gives $0.000534$, with adjusted 97.5\% interval $[-0.001749,0.002816]$.}
These are Bonferroni-adjusted paired intervals for the two designated
contrasts, using ten seed-level means.
Neither comparison supports a spectral-OT benefit here, and the shrinkage
baseline is particularly competitive. These conclusions concern this fixed
prototype and do not refute the reported DOODL results in other regimes.

All 6500 spectral diagnostics passed the specified simple-spectrum and
conditioning thresholds (relative gap above $10^{-8}$ and eigenvector
condition number below $10^8$): the smallest relative eigenvalue gap was about
$3.75\times10^{-4}$ and the largest eigenvector condition number about 465.
All 78 cells and 9,360 per-system outcomes are retained. The shared observable
space was trained without held-out-system data. An isolated replay reproduced
the retained numerical files. Lag operators, rather than infinitesimal
generators, are used throughout; their spectral validity does not imply that
every decoded operator is a valid Markov transition matrix.

\subsection{Representative Outcomes Across Learning Studies}\label{sec:learning-overview}
\begin{figure}[H]
\includegraphics[width=\textwidth]{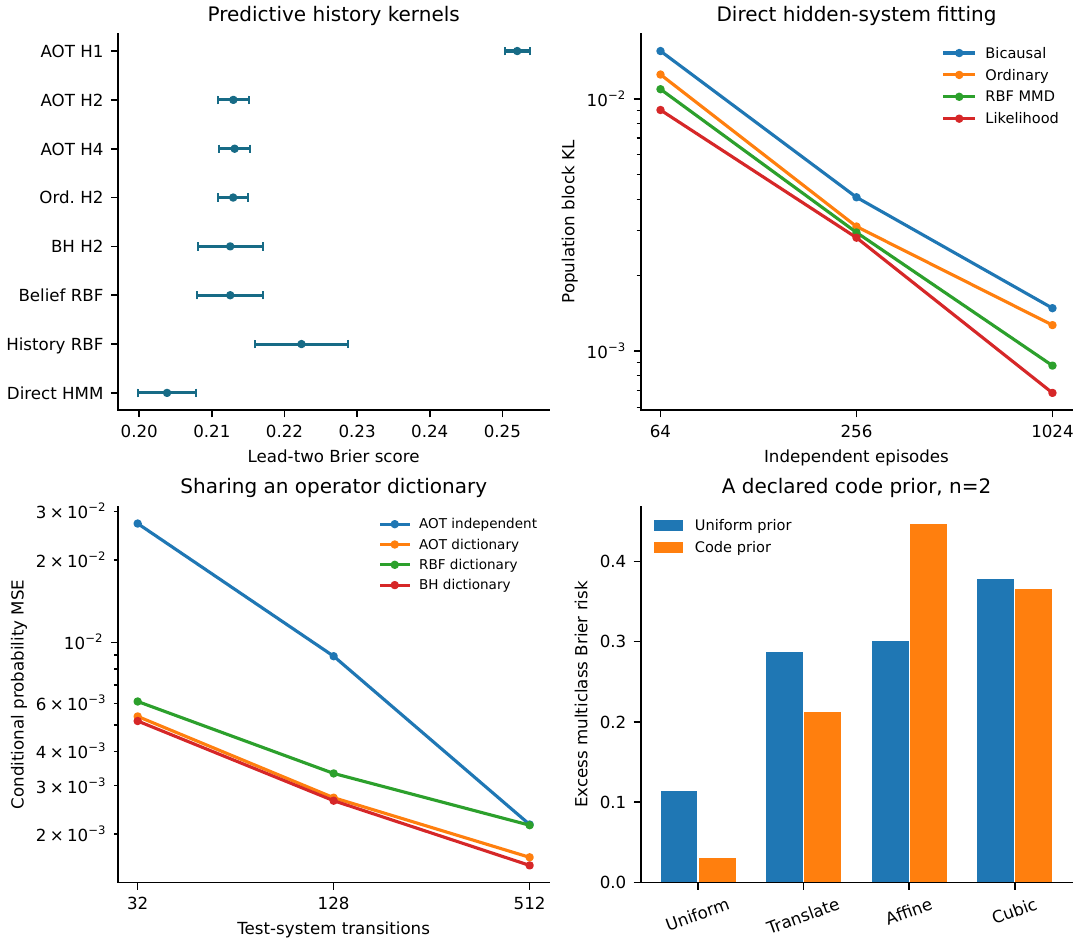}
\caption{Representative outcomes from four separately specified studies.
Top left: primary lead-two predictive-kernel Brier scores, with seed-level
95\% intervals. Top right: exact full-block KL in the hidden-cycle fitting
study. Bottom left: short-trajectory operator prediction under compressed
features. Bottom right: the finite code prior helps and hurts different
mechanism groups at two observations. Full grids and paired comparisons are
provided with the code; these panels do not select each method's best test
configuration.}
\label{fig:learning-overview}
\end{figure}

Figure~\ref{fig:learning-overview} brings together four controlled comparisons.
The predictive and operator panels show the effects of retaining a longer
future law and sharing estimates across systems. The fitting and coding-prior
panels show how the fitting objective and the prior weights affect risk. Each
panel uses its own specified observations, methods and scoring rule.

\subsection{One Dependent Record: Coverage and Plug-In Law Error}
\label{sec:dependent-record-experiments}
This diagnostic examines Theorem~\ref{thm:one-record-markov}, the propagation in
\eqref{eq:markov-law-propagation}, and the fixed-design kernel bound in
Proposition \ref{prop:kernel-ridge-perturbation}. Six supplied transition matrices
include four- and eight-state sparse cycles, a dense control, a rare-state
hub and a strongly skewed birth--death chain. Initialization is state zero,
not stationarity. Each model has 64 independently seeded complete
trajectories, with nested transition budgets $T$ = 256, 4096, 65,536 and total
row pseudocounts zero and one. The three discounts are $0.5,0.8,0.95$.
The 6,912 metric rows reuse the 384 generated trajectories across discounts,
smoothing choices and nested budgets.

The code uses actual transition and visit counts. For the deterministic
coverage diagnostic, it selects a power $m\le128$ maximizing
$\min_{ij}(A^m)_{ij}/m$ from the known simulation truth. This is a check of
the theorem's assumption, not a way to certify an unknown chain from its
fitted matrix. Conditional bicausal law error is evaluated independently
from the first-mismatch resolvent
\[
 W_{\bc,\alpha}(P_A^x,P_{\widehat A}^x)
 =\big[(I-\alpha M)^{-1}(\boldsymbol1-M\boldsymbol1)\big]_x,
 \qquad M_{ij}=\min(A_{ij},\widehat A_{ij}).
\]
Enumeration of finite prefixes checks this resolvent in sixteen two-state
cases, with maximum discrepancy $2.23\times10^{-16}$.

Table~\ref{tab:dependent-records} summarizes these runs. For the dense-fast
coverage bound, a log-scale calculation supplies the displayed positive
upper limit. The archived floating-point table underflowed to zero.

\begin{table}[H]
\caption{One dependent record: $T=65{,}536$, total row pseudocount $\lambda_s=1$, $\alpha=0.8$. Error means use 64 independent trajectories per model; $\pm$ terms are descriptive 95\% $t_{63}$ half-widths. The count certificate is the mean data-dependent transport bound from actual visits. The last column is the deterministic occupancy failure upper bound, capped at one; it can be vacuous while the count-based bound remains useful.}
\label{tab:dependent-records}

    \centering
\begin{tabularx}{\textwidth}{LRRRR}
\toprule
\textbf{Model (States)} & \shortstack{\textbf{Maximum}\\\textbf{Row TV}} & \shortstack{\textbf{Conditional}\\\boldmath{$W_{\bc,\alpha}$} \textbf{Error}} & \shortstack{\textbf{Count}\\\textbf{Bound}} & \shortstack{\textbf{Coverage}\\\textbf{Bound}} \\\midrule
Dense fast (4) & $0.0072\pm0.0005$ & $0.0268\pm0.0015$ & $0.123$ & $<10^{-533}$ \\
Sparse cycle (4) & $0.0059\pm0.0006$ & $0.0187\pm0.0017$ & $0.123$ & $7.1\times 10^{-148}$ \\
Sticky cycle (8) & $0.0044\pm0.0004$ & $0.0196\pm0.0016$ & $0.195$ & $1$ \\
Fast cycle (8) & $0.0084\pm0.0006$ & $0.0245\pm0.0016$ & $0.189$ & $1.6\times 10^{-8}$ \\
Rare-state hub (4) & $0.0202\pm0.0028$ & $0.0331\pm0.0041$ & $0.502$ & $3.1\times 10^{-12}$ \\
Rare birth--death (8) & $0.7500\pm0.0000$ & $0.9351\pm0.0001$ & $1.000$ & $1$ \\
\bottomrule\end{tabularx}

\end{table}

No row-count certificate violation was observed in these runs. That outcome
is not an empirical proof of the advertised failure probability. The
deterministic occupancy failure bound is one for the sticky eight-state
cycle even at the largest budget. The bound uses the global $m$-step
minorization $c$ along skeletons with roughly $T/m$ observations per
residue class, then takes a union over rows and residues. The separate
row-error certificate uses actual visit counts. Its union over possible
visit counts and subsets enters the logarithmic factor $L_T$ in the
row-error radius. For the sticky cycle, the observed counts give a useful
law-error bound. The skewed birth--death case leaves
rare rows unobserved: its mean maximum row TV remains $0.75$ and maximum
conditional bicausal error is about $0.935$ at $\alpha=0.8$. This unfavorable
case makes the coverage limitation explicit. The Gram and ridge diagnostics
compare the same finite state inputs and fixed target observable; they test
a perturbation statement, not out-of-sample generalization. The oracle ridge
bias is saved separately from the plug-in perturbation.

The IID comparison in \eqref{eq:iid-structured-comparison} uses first-symbol
frequencies from independent paths and imposes the correct product family.
The raw estimator has all prefixes available but imposes no product
structure. At $n=65{,}536$, fair symbols and $\alpha=0.8$, the numerically
evaluated ordinary raw-law mean error is $0.04436$, compared with structured
bicausal mean error $0.00772$. These compare estimators and assumptions,
not a uniformly superior transport method. The 56 supplied expected-error
rows use exact binomial expressions evaluated numerically; the raw omitted
prefix tail is at most $\alpha^{256}$, excluding roundoff. There is no
Monte Carlo confidence interval for these expectation evaluations.

\begin{figure}[H]
\includegraphics[width=\linewidth]{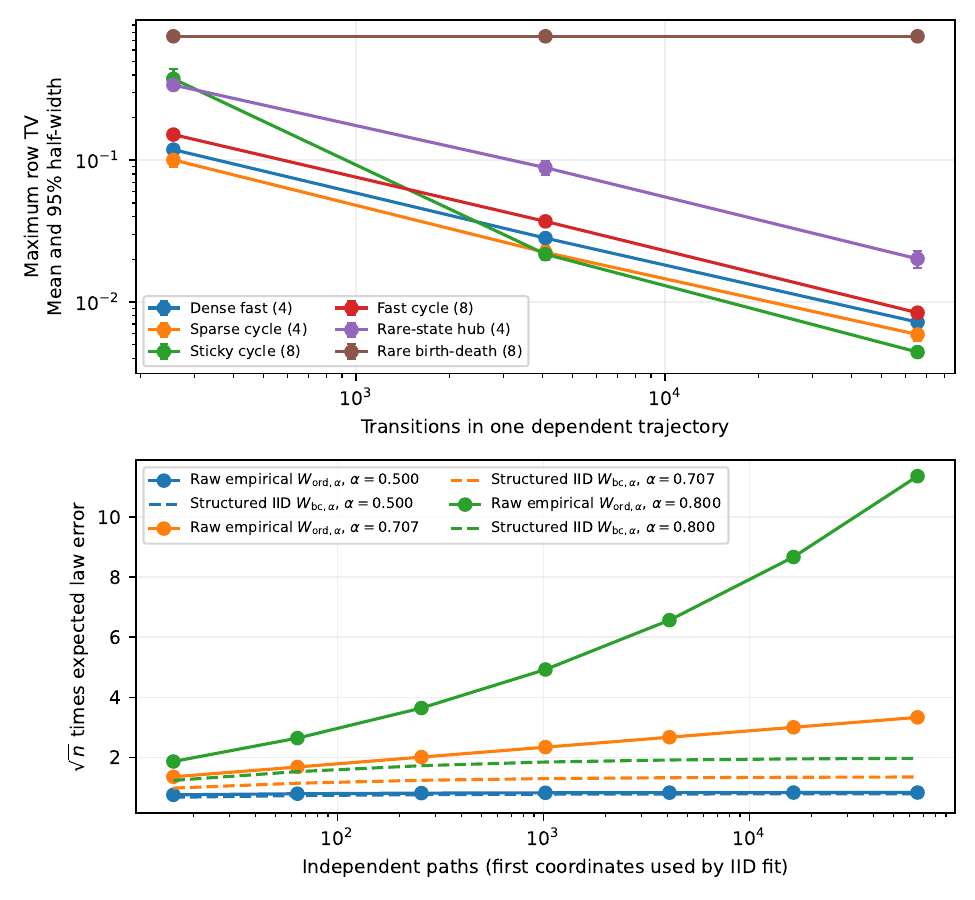}
\caption{Top: maximum transition-row TV from one dependent record, with means
and descriptive trajectory-level 95\% $t_{63}$ half-widths. Length budgets
are nested within each trajectory. Bottom: scaled mean error for raw
independent-path estimation and structured IID fitting under the explicitly
different model assumptions. The critical and supercritical raw-law behavior
does not imply a parametric minimax obstruction.}
\label{fig:dependent-records}
\end{figure}

The fixed protocol, matrices, seeds, raw state paths, sufficient counts and
all metrics are in S1 {dependent\_records/protocol.json},
{dependent\_records/model\_matrices.npz},
{dependent\_records/run\_checks.py},
{dependent\_records/trajectory\_metrics.csv},
{dependent\_records/trajectory\_summary.csv}, and
{dependent\_records/raw\_structured\_iid.csv}. Execution and report records
state the software, exact commands, input hashes, timings and uncertainty
aggregation. {dependent\_records/make\_report.py} regenerates this table
and figure from the saved outputs.

\subsection{Known-Emission Transition Estimation and Inverse Conditioning}
\label{sec:hmm-known-emission-diagnostics}

This controlled diagnostic examines the constructive estimator in
Theorem~\ref{thm:hmm-known-emission-confidence}, including when its bound
is uninformative. There are three hidden states and four observed symbols.
Each of 32 independent seed-level records starts at hidden state zero.
The estimator receives the known emission matrix and the supplied transition
lower bound $m=0.2$, and uses only the observed pairs from one record.
The hidden states enter scoring and provenance, not fitting. Pair budgets
$N$ = 256, 4096, 65,536 are nested prefixes of the same record. The three
emission conditions use $E_\xi=\xi\boldsymbol1\boldsymbol1^\top+
(1-4\xi)E_0$, with $\xi=0.005,0.06,0.20$; they share hidden records and
emission uniforms within seed, so cross-condition and nested-budget results
are paired rather than additional independent replications.
The fixed matrices, seeds and complete protocol are supplied.

\begin{table}[htbp]
\caption{Known-emission estimation from a dependent observation record.
The score is maximum transition-row TV error. Means, unadjusted 95\%
Student-$t_{31}$ half-widths and observed ranges summarize 32 independent
seed records and are descriptive.
The final column is the proved 95\% per-configuration parameter radius
$r_N(0.05)$, simultaneous over transition rows.
Both the true and final projected rows have entries at least $m$, so their
TV distance is deterministically at most $1-d_{\mathrm{hid}}m=0.4$.
Superscript C denotes this diameter cap; I denotes a confidence radius
strictly below it, which supplies statistical shrinkage beyond the cap.
The inverse norm is $a_R=\|R\|_\infty$.}
\label{tab:hmm-known-emission-diagnostics}

    \centering
\begin{tabularx}{\textwidth}{rrRRRR}
\toprule
\boldmath{$\xi$} & \boldmath{$a_R$} & \textbf{Pairs} \boldmath{$N$} & \textbf{Mean} \boldmath{$\pm$} \textbf{95\% HW} & \textbf{Observed Range} & \boldmath{$r_N(0.05)$} \\
\midrule
0.005 & 1.164 & 256 & 0.08879 $\pm$ 0.00972 & [0.03908, 0.14995] & $0.40000^{\mathrm C}$ \\
0.005 & 1.164 & 4,096 & 0.02416 $\pm$ 0.00323 & [0.00880, 0.05032] & $0.40000^{\mathrm C}$ \\
0.005 & 1.164 & 65,536 & 0.00687 $\pm$ 0.00099 & [0.00247, 0.01458] & $0.23817^{\mathrm I}$ \\
0.060 & 1.640 & 256 & 0.12167 $\pm$ 0.01323 & [0.08000, 0.19387] & $0.40000^{\mathrm C}$ \\
0.060 & 1.640 & 4,096 & 0.03858 $\pm$ 0.00393 & [0.02000, 0.06721] & $0.40000^{\mathrm C}$ \\
0.060 & 1.640 & 65,536 & 0.01050 $\pm$ 0.00123 & [0.00432, 0.01943] & $0.40000^{\mathrm C}$ \\
0.200 & 7.166 & 256 & 0.31980 $\pm$ 0.02375 & [0.16000, 0.38000] & $0.40000^{\mathrm C}$ \\
0.200 & 7.166 & 4,096 & 0.24836 $\pm$ 0.02739 & [0.08000, 0.36417] & $0.40000^{\mathrm C}$ \\
0.200 & 7.166 & 65,536 & 0.09011 $\pm$ 0.01139 & [0.02235, 0.16025] & $0.40000^{\mathrm C}$ \\

\bottomrule
\end{tabularx}
\end{table}

All 32 fitted matrices lie inside the respective confidence radius in every
listed configuration. In eight configurations the radius is the
deterministic diameter $0.4$, so this inclusion is automatic and supplies
no statistical shrinkage beyond the feasible class. Only the low-noise
condition $\xi=0.005$, $N=65{,}536$ has a confidence radius below that cap,
namely $0.23817$. In the confidence radius,
$\beta=d_{\mathrm{hid}}m$ controls the uniform mixing bound, the two inverse factors
amplify pair-moment errors by up to $a_R^2$, and row normalization uses
the uniform occupancy floor $m$. Tighter concentration for the observed
pairs would reduce the moment bound, with the inverse still governing
its conversion to transition error. The low- and intermediate-noise errors
decrease across the supplied budgets. The poorly conditioned emission
inverse has substantially larger errors. The mean-error
bounds are distinct from the displayed confidence radii: at the largest
budget they are below the diameter for both $\xi=0.005$ ($0.17456$) and
$\xi=0.06$ ($0.34667$), while the other seven mean bounds equal $0.4$.

The protocol precedes the recorded execution. The 96 observed records
contain 12,582,912 symbols in total, from 32 distinct hidden records paired
across emission conditions. The full run took 3.15 s in the recorded
single-thread numerical environment. Saved observations, pair counts, fitted
matrices and per-seed scores permit direct readback. Deterministic checks
also verify the block minorization, finite Doob oscillation bounds, moment
inversion, clipping and floor-correction inequalities, and an identical-
emission nonidentifiability control.

\section{A Heterogeneous Controlled Symbolic-Forecasting Study}
\label{sec:heterogeneous-symbolic-benchmark}
This study evaluates the selected representations across six simulator
families: sparse finite Markov chains, variable-memory processes,
three-state partially observed HMMs, a two-dimensional linear Gaussian
state-space model, a noisy logistic map and a noisy Lorenz--63 system.
Its subject is finite-symbol prediction under specified observations;
the continuous-state examples do not establish physical-state identification.
All settings, including unfavorable controls, are fixed in
{expanded\_benchmark/protocol.json}. Complete code, fitting paths,
independent forecasting paths, selected predictions and numerical records
accompany the study.

\begin{enumerate}[label=,leftmargin=0em,labelsep=4mm]
\item {{Generating models.}}
\end{enumerate}

For the sparse $q$-state Markov family, arithmetic on state labels is
modulo $q$ and
\[
 A_{ij}=(1-m)\left[0.15\mathbf1_{j=i}
 +0.85d\mathbf1_{j=i+1}+0.85(1-d)\mathbf1_{j=i-1}\right]
 +m\nu_j,\qquad \nu_j\propto e^{-\tau j}.
\]
The parameters $m,\tau,d$ vary mixing and coverage within the fixed grid.
For variable memory, a two-symbol context $(a,b)$ has row\vspace{-6pt}\vspace{-6pt}

    \centering
\[
 Q(y\mid a,b)=\eta/q+(1-\eta)
 \left[w\mathbf1_{y=g(a,b)}+(1-w)\mathbf1_{y=b}\right],
 \quad
 g(a,b)=\begin{cases}a+1\pmod q,&b\text{ even},\\b,&b\text{ odd}.
 \end{cases}
\]
Thus the earlier symbol matters in the indicated contexts. Both discrete
families start from their exact stationary context distribution.
The hidden three-state family has
\[
 A_{ij}=s\mathbf1_{j=i}+(1-s)
 [d\mathbf1_{j=i+1}+(1-d)\mathbf1_{j=i-1}],
\]
with modulo-three indices and uniform stationary initialization.
For $q=2$, the base emission probabilities of symbol one are
$(0.08,0.5,0.92)$; for $q=4$, the base emissions are point masses at
$(0,1,3)$. Each emission row is mixed with uniform noise of weight $\eta$.

The linear Gaussian state-space model is
\[
 Z_{t+1}=aR(\omega)Z_t+\sigma_p\xi_t,\qquad
 Y_t=(Z_t)_1+\sigma_o\varepsilon_t,
\]
where $R$ is the two-dimensional rotation matrix and the initial covariance
solves the stationary discrete Lyapunov equation. The logistic model is
\[
 Z_{t+1}=\operatorname{clip}_{[0,1]}
 [rZ_t(1-Z_t)+\sigma_p\xi_t],\qquad
 Y_t=Z_t+\sigma_o\varepsilon_t.
\]
For Lorenz--63, the drift is
\[
 \dot x=10(y-x),\quad \dot y=x(\rho-z)-y,\quad
 \dot z=xy-\tfrac83z.
\]
Five RK4 substeps of size $0.01$ give each observation interval $0.05$;
independent Gaussian state noise of standard deviation $\sigma_p$ is
added after that interval, and $Y_t=x_t+\sigma_o\varepsilon_t$.
All displayed Gaussian noises are independent standard normals of the
appropriate dimension. Logistic and Lorenz initial states are sampled
independently from their declared finite deterministic-orbit pools. This
specified initial distribution is not asserted to be the noisy system's
exact invariant law. All parameter values, pool construction rules and
symbol cut points are given in the protocol.

\begin{enumerate}[label=,leftmargin=0em,labelsep=4mm]
\item {{Observation budgets and held-out regimes.}}
\end{enumerate}

The alphabet grids are $q=4,8$ for Markov, linear Gaussian and logistic
sources, $q=2,4$ for variable-memory and HMM sources, and $q=4$ for
Lorenz--63. Every family/alphabet setting has two development parameter
regimes and two distinct held-out regimes. Each development regime uses
three independently seeded datasets; each held-out regime uses six.
The held-out parameters include different transition sparsity, mixing,
coverage, hidden-state persistence, observation noise or dynamical
parameters, as specified in the protocol. They are fixed test conditions,
not random draws from a population of dynamical systems.

Each dataset contains an independent fitting trajectory with 1024
order-two transition observations (1026 symbols), together with 128
training, 128 validation and 256 test forecasting trajectories of length
15. Fitting and all three forecasting splits use separate random streams.
Forecasts use the same endpoint: histories are either the final $L=4$
or all $L=12$ symbols before that endpoint, and targets have lead one or
three. Thus changing $L$ preserves the target, and comparisons at a given
$L$ share identical observed histories and training labels.
Changing the forecast lead also changes the kernel's future-law depth in
this grid. Differences between lead-one and lead-three cells, therefore, do
not isolate a representation-horizon benefit at a fixed target. The separate
fixed-lead-two experiment addresses that distinction.
The target is the upper-half symbol indicator. In continuous examples, its
physical threshold stays fixed across alphabet resolutions: zero for
linear Gaussian/Lorenz observations and $1/2$ for logistic observations.
The quantization cut points are fixed, rather than tuned on test data.
The Gaussian $q=4$ and $q=8$ partitions are not nested; both use the same
raw observations and zero event threshold. Logistic partitions are nested.
Alphabet comparisons are fixed-partition sensitivity checks, not a theorem
that more symbols provide a monotone information improvement. Alphabet settings
share seed keys and underlying random streams.

\begin{enumerate}[label=,leftmargin=0em,labelsep=4mm]
\item {{Shared conditional law and model-matched controls.}}
\end{enumerate}

Let $c=(a,b)$ denote the two-symbol context. From the fitting trajectory,
the common conditional estimator is
\[
 \widehat Q(y\mid c)=\frac{C_{cy}+1/q}{C_c+1},\qquad
 \widehat T(c,(b,y))=\widehat Q(y\mid c).
\]
The total pseudocount is one at every alphabet size. Direct model forecasts
and ordinary, bicausal and Bhattacharyya future-law kernels use this same
estimator. A probability-RBF control receives its complete length-$H$
future probability vector, $H=1,3$. Finite law kernels use discount
$\alpha=1/2$ with common deterministic padding after $H$; the last prefix
weight includes the full remaining tail. The exponential transform is
$\exp[-\gamma(1-k)]$.

Raw-history RBF, time-augmented signature features and a fixed
prediction-process unitary feature provide additional sequential controls.
All have access to the same fitting trajectory and labeled training
paths; their specified algorithms use those inputs differently. The raw
history/signature regressions use the labeled paths, whereas the
model-based representations also use the independently fitted law.
Last-symbol and two-symbol conditional label-frequency controls use
Jeffreys smoothing of the same training labels. No estimator receives
held-out labels or true generating parameters for fitting.

For the HMM families, an additional supplied three-state categorical-HMM
model is fitted by Baum--Welch from the same fitting trajectory. Three
fixed random starts, at most 60 iterations, a per-symbol likelihood
tolerance of $10^{-5}$ and a row pseudocount of $10^{-3}$ are specified in advance.
The selected start has the largest final training likelihood. This is a
finite-start likelihood fit, with no claim of a global maximum.
The common 1026-symbol fitting record gives 1024 order-two context
counts and 1025 native HMM transition positions; this difference does
not involve additional observations.
Direct HMM prediction, belief-RBF and HMM-based ordinary, bicausal and
Bhattacharyya kernels all share that fitted HMM. Their extra known
three-state-model assumption is explicit; comparisons within this HMM
group are model matched.

\begin{enumerate}[label=,leftmargin=0em,labelsep=4mm]
\item {{Signature and filtration-sensitive features.}}
\end{enumerate}

The signature comparator uses the actual level-two signature of the
piecewise-linear path $z_t=(t/(L-1),e_{x_t})$, concatenated with its initial
one-hot observation. For an increment $d$, Chen multiplication updates
$S_2\leftarrow S_2+S_1\otimes d+d\otimes d/2$ and
$S_1\leftarrow S_1+d$. The comparator is an RBF on these finite features,
not a full signature-kernel implementation.

Tao, Ni and Liu define high-rank development by first taking conditional
expectations of a unitary path feature and then developing that resulting
matrix-valued prediction process \cite{tao2024highrank}. We implement a fixed,
task-specific instance under the fitted context model, rather than their
trained HRPCFD/GAN. For fixed Pauli maps, let $U_y$ be the $2\times2$
unitary increment associated with a time-augmented one-hot future symbol.
Set
\[
 F_0(c)=I_2,\qquad
 F_h(c)=\sum_y\widehat Q(y\mid c)U_yF_{h-1}((b,y)).
\]
If $\beta_t$ is the fitted context belief after the first $t$ observed
history symbols, the fixed future-window conditional moment is
\[
 M_t=\beta_t\widehat T^{L-t}F_H,\qquad 0\le t\le L.
\]
The target window remains the same as $t$ changes. The context belief is
computed from the fitted stationary prior; after two observations the
context is known exactly. For a fixed real-linear Pauli map $B$, the
second development is
\[
 V_L=\prod_{t=1}^{L}
 \exp\left(i\sum_{j=1}^3
 \big[B(1/L,\operatorname{vec}_{\mathbb R}(M_t-M_{t-1}))\big]_j
 \sigma_j\right).
\]
Four independently pinned map pairs give real/imaginary matrix features
for an RBF regressor. The maps are untrained and finite in number; this
comparator does not inherit a characteristicity theorem for the full
high-rank family. The traceless Pauli generators give an $\mathrm{SU}(2)$
probe inside $\mathrm U(2)$, rather than all admissible representations or
a trained HRPCFD. Finite checks independently verify the matrix
exponential, conditional-moment recursion, unitarity and dependence on
the path of information rather than only its terminal~context.

\begin{enumerate}[label=,leftmargin=0em,labelsep=4mm]
\item {{Selection and error assessment.}}
\end{enumerate}

Each learned kernel uses $\gamma\in\{1/4,1,4\}$ and
$\lambda\in\{0.01,1,100\}$ in $K+\lambda I$, with training-label mean
offset and training-only median-distance RBF scaling. For each
family/alphabet/$L$/lead/method, the mean validation Brier score across
all six development datasets selects one configuration. That configuration
is frozen for every held-out regime and seed. Held-out validation
predictions are supplied as diagnostics and never select parameters.
Probabilities are clipped to $[10^{-6},1-10^{-6}]$ for binary Brier scoring.

For the discrete families, true conditional probabilities and finite future
laws are computed exactly. Recorded errors include conditional one-step
TV, finite-$H$ bicausal law error and squared error of the forecast event
probability. For observed Markov/variable-memory sources, stationary-weighted
and uniformly weighted row TV are recorded separately, together with
context coverage. These are fitted-model errors from a dependent fitting
trajectory, not the raw empirical-law asymptotics of
\Cref{thm:exact-prefix-mean-scaling}.
All conditional-TV, stationary-row-TV and finite-law bicausal diagnostics,
including those on HMM-generated datasets, evaluate the shared order-two
context estimator. They do not measure the separate likelihood-fitted
HMM's transition rows or complete path law. Event-probability MSE is
reported separately for every forecast method, including direct HMM
prediction, against the true discrete conditional probability.

For the continuous-state simulators, a bootstrap particle filter conditions
on the symbol-bin observations using the known simulator and exact Gaussian
observation-bin likelihoods. The primary 512-particle event forecasts have
specified independent random seeds; 2048-particle calculations on the
first 32 test histories per dataset provide numerical sensitivity checks.
The initial distribution is an exact stationary Gaussian for the linear
model and a declared finite initial pool for logistic/Lorenz trajectories.
Particle-filter event probabilities are approximate reference forecasts.
No exact continuous-state path-law error or rigorous particle-error bound
is reported, and particle sensitivity is separated from predictive Brier
loss on observed test outcomes.

For each method and family/alphabet/$L$/lead, the two fixed held-out regime
risks are averaged within seed. Means and descriptive Student-$t$ 95\%
half-widths are then calculated using the six independent seed averages, with five degrees
of freedom. Paired contrasts use the corresponding within-seed differences.
Intervals are unadjusted. Numerical libraries use one CPU thread, and
recorded times describe this implementation and host.

\subsection{Training-Only Reference Forecasts and Calibration Diagnostics}
\label{sec:benchmark-reference-methods}

The separately specified
{expanded\_benchmark/baseline\_protocol.json} evaluates three reference
forecasts on the saved paths. The simulation paths and shared context/HMM
forecasts define the common comparison. At lead $h$,
write $Y_i^{(h)}=\mathbf1\{X_{i,11+h}\ge q/2\}$ and
$E_i=\mathbf1\{X_{i,11}\ge q/2\}$. From the same $n_{\rm tr}=128$
training forecast paths used by the regressions, define
\[
 \widehat\pi_h=\frac1{n_{\rm tr}}\sum_{i\in\mathrm{train}}Y_i^{(h)},
 \qquad
 \widehat p_h(b)=
 \frac{\sum_{i\in\mathrm{train}}\mathbf1\{E_i=b\}Y_i^{(h)}+1/2}
 {\sum_{i\in\mathrm{train}}\mathbf1\{E_i=b\}+1},\quad b\in\{0,1\}.
\]
The three raw probability forecasts are $\widehat\pi_h$, $E_i$, and
$\widehat p_h(E_i)$, followed by the common probability clipping.
The constant and calibrated persistence use training labels only; raw
event persistence fits no labels. Validation and test outcomes are used
only for scoring. The last-event feature and both lead targets are
identical across the two history lengths. In continuous examples, the
saved symbol events agree exactly with thresholding the raw observations
at zero or $1/2$ as specified, with no observed boundary ties.
At $q=2$, calibrated event persistence coincides with the supplied
last-symbol conditional-frequency control; those labels do not represent
independent additional evidence.

Let $B_{m,r,s}$ be a method's mean test Brier in fixed regime $r$ and
seed $s$, and let $C_{r,s}$ be the scored training-prevalence reference.
The primary paired loss difference and the reference-relative skill are
\[
 \Delta_{m,s}=\frac12\sum_{r=0}^1(B_{m,r,s}-C_{r,s}),\qquad
 \mathrm{BSS}_{m,s}=1-
 \frac{\frac12\sum_r B_{m,r,s}}{\frac12\sum_r C_{r,s}}.
\]
We report means and descriptive $t_5$ 95\% half-widths over the same six
independent seed values. In particular, the skill summary averages these
six ratios; it is not defined as a ratio of grand means. Paired differences
to each persistence reference are supplied using the same aggregation.
No alphabet, lead or history configurations are pooled as extra replicates.
This estimated constant has finite-training uncertainty. Positive skill
relative to it does not, by itself, imply a Brier score below $0.25$ or
improvement over an exact known balanced-law reference.
Conversely, a Brier score below $0.25$ need not demonstrate conditional
history information when the event marginal is unbalanced. The estimated
training reference is not an oracle bound for the best constant forecast.

Calibration diagnostics use ten fixed probability bins, with edges
$0,0.1,\ldots,1$. For each test dataset we supply signed calibration bias
$\overline p-\overline Y$, and
\[
 \mathrm{ECE}_{10}=\sum_{b:n_b>0}\frac{n_b}{n}
       |\overline p_b-\overline Y_b|,\qquad
 \mathrm{REL}_{10}=\sum_{b:n_b>0}\frac{n_b}{n}
       (\overline p_b-\overline Y_b)^2.
\]
All bin counts and sums are retained. These are finite-sample diagnostics
on 256 test paths per dataset, with no population-calibration claim or
exact Brier-decomposition claim. Scalar diagnostics first average the two
fixed regimes within seed and then use the same six-seed~uncertainty.

\begin{table}[H]\small
\caption{Scientific role and limits of the six-family benchmark. The
reference forecasts quantify empirical loss at the stated targets; they
do not validate every theorem under a new observation~model.}
\label{tab:benchmark-assumption-links}

    \centering

\begin{tabularx}{\textwidth}{lL}\toprule
\textbf{Family or Control} & \textbf{Relation to the Mathematical Claims and Assumptions}\\\midrule
Observed Markov & The true order-one chain is contained in the order-two
context class. Exact finite-row and law errors expose coverage and fitting
error; Proposition \ref{prop:conditional-operator} gives the relevant finite-context
operator interpretation. A dependent fitting trajectory does not invoke
the IID empirical-law criterion of Theorem \ref{thm:exact-prefix-mean-scaling}.\\ \midrule
Variable memory & The generator has context-dependent order at most two
and is correctly specified by the shared order-two class. Its final two
symbols are sufficient; the law input's $L$ invariance reflects sufficient
context, not model misspecification. Finite-context coverage and estimation
still matter.\\ \midrule
Three-state HMM & Tests partial observation and fitted-history
representations. This family is different from that of
Theorem \ref{thm:history-floor}; the theorem's quarter-risk obstruction is not
asserted for these cells. TV/bicausal law diagnostics here score the shared
context fit, while matched HMM forecasts use their supplied model~class.\\ \midrule
Linear Gaussian & Tests partial observation of a two-dimensional continuous
state and fixed, nonnested Gaussian quantizations at a common zero event
threshold. The context representation is an approximation; particle
references do not supply an exact continuous-state law-error guarantee.\\ \midrule
Noisy logistic & Tests noisy nonlinear scalar dynamics, nested symbol
partitions and a fixed $1/2$ event threshold. More detailed observations do
not guarantee lower error for the fitted estimator. No state-identification
or unrestricted nonlinear-dynamics theorem is inferred.\\ \midrule
Noisy Lorenz--63 & Tests scalar partial observation of multivariate
dynamics through noisy symbols. Forecasting the fixed event does not
identify the physical state or reconstruct the system. Approximate particle
precision is reported separately from observed-label Brier loss.\\ \midrule
Constant and persistence & Give scored training-only empirical references.
Paired losses, skill and calibration qualify the selected predictive claims;
a numerical Brier value of $0.25$ is not substituted for an estimated
reference or an identification theorem.\\ \midrule
All fitted representations & These restricted model families are not the
full independently parameterized binary tree in
Theorem~\ref{thm:pop-threshold}~and~\ref{thm:pop-ordinarythreshold}. Their predictive
comparisons, therefore, do not test universal interaction thresholds. The
fixed unitary probe is not the full trained HRPCFD.\\
\bottomrule\end{tabularx}

\end{table}

\subsection{Results of the Held-Out Symbolic-Forecasting Study}\label{sec:heterogeneous-symbolic-results}

The executed grid contains 66 development and 132 held-out combinations of family, alphabet, parameter regime and seed, 18,360 development validation configurations and 340 frozen hyperparameter choices. The 6288 test-score rows identify each forecast method, data setting, history length and lead, including 528 diagnostic-reference rows. Every protocol cell was completed and retained.

Table~\ref{tab:heterogeneous-symbolic-brier} displays all primary representation controls for the common $q=4$, $L=12$, lead-three comparison. The complete grids also include $q=2$ or $8$ where specified, both history lengths and both forecast leads. These are controlled simulator results, not a real-data cross-domain benchmark.

In this displayed comparison, the direct context forecast has a lower mean Brier score than the bicausal context-law kernel in each of the six families. The differences range from 0.00170 to 0.03621. Ordinary and bicausal context-law kernels have similar scores. Other generic or fixed sequential representations can be competitive; these outcomes do not establish a unique bicausal advantage. The HMM likelihood and matched HMM-kernel controls use their explicitly supplied three-state model class and are reported separately in the complete records. Of 108 HMM optimizer starts, 19 reached the 60-iteration limit; the finite-start fits are not certified global optima.

The order-two context representation depends only on the final two history symbols. Extending the input history, therefore, cannot change its direct forecast or prefix-law kernel input. History-length effects for raw/signature/prediction-process features and for fitted-HMM filtering concern different representations and must not be attributed to an automatic longer-history benefit of the context-law kernel.

\begin{table}[H]

\caption{Held-out symbolic forecasting at $q=4$, $L=12$ and lead three. Means average the two fixed regimes within each of six seeds. Half-widths are descriptive 95\% Student-$t$ intervals with five degrees of freedom. All methods and configurations are supplied in the numerical records.}

\label{tab:heterogeneous-symbolic-brier}

    \centering
\begin{tabularx}{\textwidth}{m{4.4cm}<{\raggedright}m{5.6cm}<{\raggedright}rr}
\toprule
\textbf{Family} & \textbf{Method} & \textbf{Mean Brier} & \textbf{95\% Half-Width}\\

 \midrule

Sparse Markov & Direct context & 0.24513 & 0.00452 \\*
Sparse Markov & Ordinary & 0.25069 & 0.00330 \\*
Sparse Markov & Bicausal & 0.25068 & 0.00329 \\*
Sparse Markov & Bhattacharyya & 0.25088 & 0.00333 \\*
Sparse Markov & Probability RBF & 0.25054 & 0.00332 \\*
Sparse Markov & History RBF & 0.25096 & 0.00332 \\*
Sparse Markov & Signature level 2 & 0.25086 & 0.00341 \\*
Sparse Markov & Fixed prediction-process U(2) & 0.25022 & 0.00329 \\*
Sparse Markov & Last-symbol frequency & 0.24981 & 0.00335 \\
\midrule
Variable memory & Direct context & 0.14081 & 0.01049 \\*
Variable memory & Ordinary & 0.14383 & 0.01225 \\*
Variable memory & Bicausal & 0.14375 & 0.01232 \\*
Variable memory & Bhattacharyya & 0.14373 & 0.01296 \\*
Variable memory & Probability RBF & 0.14342 & 0.01395 \\*
Variable memory & History RBF & 0.15622 & 0.01062 \\*
Variable memory & Signature level 2 & 0.15253 & 0.00996 \\*
Variable memory & Fixed prediction-process U(2) & 0.14257 & 0.01252 \\*
Variable memory & Last-symbol frequency & 0.14319 & 0.01333 \\
\midrule
Partially observed HMM & Direct context & 0.18582 & 0.00707 \\*
Partially observed HMM & Ordinary & 0.22223 & 0.00522 \\*
Partially observed HMM & Bicausal & 0.22203 & 0.00517 \\*
Partially observed HMM & Bhattacharyya & 0.21677 & 0.00449 \\*
Partially observed HMM & Probability RBF & 0.22957 & 0.00671 \\*
Partially observed HMM & History RBF & 0.22854 & 0.00772 \\*
Partially observed HMM & Signature level 2 & 0.22985 & 0.00728 \\*
Partially observed HMM & Fixed prediction-process U(2) & 0.22918 & 0.00668 \\*
Partially observed HMM & Last-symbol frequency & 0.19403 & 0.00414 \\*
Partially observed HMM & Direct fitted HMM & 0.18258 & 0.00860 \\
\midrule

Linear Gaussian & Direct context & 0.24593 & 0.00191 \\*
Linear Gaussian & Ordinary & 0.25040 & 0.00219 \\*
Linear Gaussian & Bicausal & 0.25032 & 0.00219 \\*
Linear Gaussian & Bhattacharyya & 0.24915 & 0.00167 \\*
Linear Gaussian & Probability RBF & 0.25058 & 0.00222 \\*
 \bottomrule

\end{tabularx}

\end{table}

\begin{table}[H] \ContinuedFloat

\caption{\textit{Cont}.}

    \centering
\begin{tabularx}{\textwidth}{m{4.4cm}<{\raggedright}m{5.6cm}<{\raggedright}rr}
\toprule
\textbf{Family} & \textbf{Method} & \textbf{Mean Brier} & \textbf{95\% Half-Width}\\

\midrule

Linear Gaussian & History RBF & 0.25001 & 0.00211 \\*
Linear Gaussian & Signature level 2 & 0.24997 & 0.00242 \\*
Linear Gaussian & Fixed prediction-process U(2) & 0.25083 & 0.00204 \\*
Linear Gaussian & Last-symbol frequency & 0.25079 & 0.00585 \\
\midrule
Noisy logistic & Direct context & 0.22912 & 0.00208 \\*
Noisy logistic & Ordinary & 0.23516 & 0.00517 \\*
Noisy logistic & Bicausal & 0.23542 & 0.00548 \\*
Noisy logistic & Bhattacharyya & 0.23469 & 0.00426 \\*
Noisy logistic & Probability RBF & 0.23598 & 0.00530 \\*
Noisy logistic & History RBF & 0.24870 & 0.01101 \\*
Noisy logistic & Signature level 2 & 0.24593 & 0.00825 \\*
Noisy logistic & Fixed prediction-process U(2) & 0.23465 & 0.00572 \\*
Noisy logistic & Last-symbol frequency & 0.23981 & 0.00762 \\
\midrule
Noisy Lorenz-63 & Direct context & 0.10103 & 0.00392 \\*
Noisy Lorenz-63 & Ordinary & 0.10268 & 0.00530 \\*
Noisy Lorenz-63 & Bicausal & 0.10272 & 0.00541 \\*
Noisy Lorenz-63 & Bhattacharyya & 0.10155 & 0.00405 \\*
Noisy Lorenz-63 & Probability RBF & 0.10233 & 0.00468 \\*
Noisy Lorenz-63 & History RBF & 0.10247 & 0.00299 \\*
Noisy Lorenz-63 & Signature level 2 & 0.10303 & 0.00454 \\*
Noisy Lorenz-63 & Fixed prediction-process U(2) & 0.10156 & 0.00636 \\*
Noisy Lorenz-63 & Last-symbol frequency & 0.10548 & 0.00735 \\
 \bottomrule

\end{tabularx}

\end{table}

\vspace{-6pt}

\begin{table}[H]
\small
\caption{Matched fitted-HMM controls at $L=12$ and lead three. The HMM methods share the same finite-start three-state likelihood fit. The direct context row uses the separate order-two count model and is shown to delimit model-class effects. Means and 95\% half-widths use six seed averages of the two fixed held-out regimes.}\label{tab:heterogeneous-hmm-controls}

\begin{tabularx}{\textwidth}{m{1.2cm}<{\raggedleft}LRR}
\toprule
\boldmath{$q$} & \textbf{Method} & \textbf{Mean Brier} & \textbf{95\% Half-Width}\\\midrule
2 & Direct context & 0.23865 & 0.00204 \\
2 & Direct fitted HMM & 0.22994 & 0.00558 \\
2 & HMM ordinary & 0.24928 & 0.00196 \\
2 & HMM bicausal & 0.24907 & 0.00196 \\
2 & HMM Bhattacharyya & 0.25022 & 0.00199 \\
2 & HMM belief RBF & 0.24548 & 0.00223 \\
\midrule
4 & Direct context & 0.18582 & 0.00707 \\
4 & Direct fitted HMM & 0.18258 & 0.00860 \\
4 & HMM ordinary & 0.21488 & 0.00489 \\
4 & HMM bicausal & 0.21493 & 0.00488 \\
4 & HMM Bhattacharyya & 0.18839 & 0.00509 \\
4 & HMM belief RBF & 0.21371 & 0.00489 \\

\bottomrule\end{tabularx}\end{table}

\subsection{Training-Only References, Brier Skill and Calibration}\label{sec:training-reference-diagnostics}

The constant reference is an estimate from each dataset\textquotesingle s 128 training forecast labels. Table~\ref{tab:training-reference-brier} reports its actual held-out loss together with raw and training-calibrated event persistence. No validation or test outcomes fit these forecasts. The same last binary event and target thresholds are used at both history lengths; all 240 continuous-data split checks confirm raw-value/symbol-event alignment, with no boundary ties.

The reference study comprises 1584 scored configurations and 811,008 saved forecasts on the same held-out paths; joint records contain 7872 score rows and 656 six-seed summary cells.

Bicausal context-law skill percentages in the displayed setting (mean $\pm$ descriptive 95\% half-width in percentage points) are Sparse Markov 0.153\% $\pm$ 0.106; Variable memory 42.981\% $\pm$ 4.282; Partially observed HMM 6.376\% $\pm$ 1.103; Linear Gaussian 0.298\%~$\pm$~0.172; Noisy logistic 3.978\% $\pm$ 1.812; Noisy Lorenz-63 59.171\% $\pm$ 2.721. The Markov and Gaussian bicausal Brier means, $0.25068$ and $0.25032$, remain above $0.25$. Their small positive skill values are relative to the finite-training-label prevalence estimates, whose Brier means are about $0.25107$; they do not imply Brier below $0.25$, improvement over an exact known balanced-law reference, or a demonstrated conditional-information advantage. A numerical score near $0.25$ alone establishes neither presence nor absence of skill against the stated estimated reference. Paired Brier differences and their intervals are reported directly rather than replaced by a claim about chance.

The direct context forecast continues to have a lower mean Brier than the bicausal context-law kernel in all six displayed families. Calibrated persistence is a strong simple alternative in the variable-memory and HMM examples and competitive in the Lorenz example. These comparisons are limited to the declared target, regimes and budgets. The complete tables retain cases with negative skill and all method contrasts; no multiplicity-adjusted superiority claim is made.

\begin{table}[H]\centering\small
\caption{Scored reference forecasts at $q=4$, $L=12$ and lead three. Every prevalence and calibration estimate uses only the same 128 training forecast labels available to the regressions. Entries are test Brier means $\pm$ descriptive 95\% half-widths across six seed averages of the two fixed regimes. The raw persistence forecast is the last binary event, with the common clipping; its calibrated variant is fitted on training labels only.}\label{tab:training-reference-brier}

\begin{tabularx}{\textwidth}{@{}lrrr@{}}\toprule \textbf{Family} & \textbf{Training Prevalence} & \textbf{Event Persistence} & \textbf{Calibrated Persistence}\\\midrule
Sparse Markov & $0.25107\pm0.00335$ & $0.54101\pm0.01730$ & $0.25087\pm0.00395$\\
Variable memory & $0.25198\pm0.00411$ & $0.18978\pm0.02395$ & $0.14127\pm0.01437$\\
Partially observed HMM & $0.23721\pm0.00790$ & $0.30697\pm0.02144$ & $0.19550\pm0.00617$\\
Linear Gaussian & $0.25107\pm0.00232$ & $0.54525\pm0.01399$ & $0.24858\pm0.00203$\\
Noisy logistic & $0.24519\pm0.00433$ & $0.47917\pm0.03867$ & $0.24681\pm0.00393$\\
Noisy Lorenz-63 & $0.25180\pm0.00569$ & $0.12109\pm0.01360$ & $0.10736\pm0.00925$\\
\bottomrule\end{tabularx}\end{table}

Table~\ref{tab:reference-skill-calibration} pairs every displayed method with its own training-only constant. That finite estimated reference is not an oracle lower bound over constant forecasts; even a score below $0.25$ need not demonstrate conditional history information for an unbalanced marginal. Signed calibration bias, squared fixed-bin reliability, all ten bin counts/means, all alphabets/history lengths/leads, and paired differences to both persistence references are supplied in {expanded\_benchmark/results/reference\_baselines/}. Brier accuracy and fixed-bin ECE need not rank methods in the same order. Bin estimates use only 256 test paths per dataset, so apparent calibration and its uncertainty remain descriptive.

\begin{table}[H]

\caption{Reference-relative performance and calibration at $q=4$, $L=12$ and lead three. Skill is $100(1-\overline{\mathrm{BS}}_{m,s}/\overline{\mathrm{BS}}_{\mathrm{const},s})$ within each seed after averaging the two fixed regimes. $\Delta\mathrm{BS}$ is method minus constant using the same pairing. Entries are six-seed means $\pm$ descriptive 95\% half-widths; skill half-widths are percentage points. ECE uses ten fixed bins and is a finite-sample diagnostic, not proof of calibration.}\label{tab:reference-skill-calibration}
\begin{tabularx}{\textwidth}{Lrrr}
\toprule
\textbf{Method} & \boldmath{$\Delta\mathrm{BS}$} & \textbf{Skill (\%)} & \textbf{ECE}\boldmath{$_{10}$}\\
\midrule

\multicolumn{4}{@{}l}{\textbf{Sparse Markov}}\\*
Direct context & $-0.00594\pm0.00686$ & $2.34\pm2.69$ & $0.0513\pm0.0237$\\*
Ordinary & $-0.00038\pm0.00026$ & $0.15\pm0.10$ & $0.0462\pm0.0309$\\*
Bicausal & $-0.00038\pm0.00027$ & $0.15\pm0.11$ & $0.0462\pm0.0309$\\*
Bhattacharyya & $-0.00018\pm0.00013$ & $0.07\pm0.05$ & $0.0462\pm0.0309$\\*
\bottomrule

\end{tabularx}

\end{table}

\begin{table}[H] \ContinuedFloat

\caption{\textit{Cont}.}
\begin{tabularx}{\textwidth}{Lrrr}
\toprule
\textbf{Method} & \boldmath{$\Delta\mathrm{BS}$} & \textbf{Skill (\%)} & \textbf{ECE}\boldmath{$_{10}$}\\
\midrule

\multicolumn{4}{@{}l}{\textbf{Sparse Markov}}\\*

Probability RBF & $-0.00053\pm0.00035$ & $0.21\pm0.14$ & $0.0461\pm0.0309$\\*
History RBF & $-0.00011\pm0.00014$ & $0.04\pm0.06$ & $0.0463\pm0.0310$\\*
Signature level 2 & $-0.00021\pm0.00011$ & $0.08\pm0.05$ & $0.0473\pm0.0326$\\*
Fixed prediction-process U(2) & $-0.00084\pm0.00064$ & $0.34\pm0.25$ & $0.0462\pm0.0307$\\*
Last-symbol frequency & $-0.00125\pm0.00281$ & $0.49\pm1.12$ & $0.0685\pm0.0277$\\*
Training prevalence & $0.00000\pm0.00000$ & $0.00\pm0.00$ & $0.0462\pm0.0309$\\*
Last-event persistence & $0.28995\pm0.01731$ & $-115.51\pm7.25$ & $0.5410\pm0.0173$\\*
Calibrated event persistence & $-0.00020\pm0.00180$ & $0.08\pm0.72$ & $0.0553\pm0.0317$\\
 \midrule
\multicolumn{4}{@{}l}{\textbf{Variable memory}}\\*
Direct context & $-0.11116\pm0.00786$ & $44.14\pm3.52$ & $0.0417\pm0.0135$\\*
Ordinary & $-0.10814\pm0.00982$ & $42.95\pm4.26$ & $0.0565\pm0.0041$\\*
Bicausal & $-0.10822\pm0.00987$ & $42.98\pm4.28$ & $0.0559\pm0.0045$\\*
Bhattacharyya & $-0.10824\pm0.01037$ & $42.99\pm4.50$ & $0.0485\pm0.0137$\\*
Probability RBF & $-0.10856\pm0.01120$ & $43.12\pm4.87$ & $0.0492\pm0.0103$\\*
History RBF & $-0.09576\pm0.00809$ & $38.03\pm3.53$ & $0.0645\pm0.0086$\\*
Signature level 2 & $-0.09944\pm0.00826$ & $39.48\pm3.48$ & $0.0803\pm0.0143$\\*
Fixed prediction-process U(2) & $-0.10940\pm0.00975$ & $43.45\pm4.29$ & $0.0515\pm0.0061$\\*
Last-symbol frequency & $-0.10879\pm0.01048$ & $43.21\pm4.59$ & $0.0472\pm0.0149$\\*
Training prevalence & $0.00000\pm0.00000$ & $0.00\pm0.00$ & $0.0394\pm0.0331$\\*
Last-event persistence & $-0.06220\pm0.02115$ & $24.75\pm8.64$ & $0.1898\pm0.0240$\\*
Calibrated event persistence & $-0.11071\pm0.01138$ & $43.98\pm4.99$ & $0.0342\pm0.0148$\\
 \midrule
\multicolumn{4}{@{}l}{\textbf{Partially observed HMM}}\\*
Direct context & $-0.05140\pm0.00985$ & $21.61\pm3.69$ & $0.0462\pm0.0196$\\*
Ordinary & $-0.01499\pm0.00306$ & $6.29\pm1.10$ & $0.1465\pm0.0210$\\*
Bicausal & $-0.01518\pm0.00308$ & $6.38\pm1.10$ & $0.1463\pm0.0211$\\*
Bhattacharyya & $-0.02044\pm0.00410$ & $8.58\pm1.47$ & $0.1355\pm0.0212$\\*
Probability RBF & $-0.00764\pm0.00134$ & $3.21\pm0.47$ & $0.1594\pm0.0199$\\*
History RBF & $-0.00868\pm0.00083$ & $3.66\pm0.34$ & $0.1324\pm0.0171$\\*
Signature level 2 & $-0.00737\pm0.00157$ & $3.10\pm0.62$ & $0.1198\pm0.0334$\\*
Fixed prediction-process U(2) & $-0.00803\pm0.00141$ & $3.38\pm0.49$ & $0.1590\pm0.0195$\\*
Last-symbol frequency & $-0.04318\pm0.00924$ & $18.13\pm3.37$ & $0.0639\pm0.0136$\\*
Training prevalence & $0.00000\pm0.00000$ & $0.00\pm0.00$ & $0.0524\pm0.0306$\\*
Last-event persistence & $0.06975\pm0.02426$ & $-29.56\pm10.73$ & $0.3070\pm0.0214$\\*
Calibrated event persistence & $-0.04171\pm0.00933$ & $17.52\pm3.50$ & $0.0532\pm0.0224$\\*
Direct fitted HMM & $-0.05463\pm0.01230$ & $22.96\pm4.69$ & $0.0454\pm0.0065$\\*
HMM ordinary & $-0.02234\pm0.00380$ & $9.39\pm1.34$ & $0.1405\pm0.0197$\\*
HMM bicausal & $-0.02229\pm0.00378$ & $9.37\pm1.33$ & $0.1410\pm0.0202$\\*
HMM Bhattacharyya & $-0.04882\pm0.00930$ & $20.51\pm3.39$ & $0.0696\pm0.0156$\\*
HMM belief RBF & $-0.02350\pm0.00449$ & $9.88\pm1.64$ & $0.1386\pm0.0192$\\
 \midrule
\multicolumn{4}{@{}l}{\textbf{Linear Gaussian}}\\*
Direct context & $-0.00514\pm0.00247$ & $2.04\pm0.97$ & $0.0757\pm0.0192$\\*
Ordinary & $-0.00067\pm0.00038$ & $0.27\pm0.15$ & $0.0417\pm0.0203$\\*
Bicausal & $-0.00075\pm0.00043$ & $0.30\pm0.17$ & $0.0421\pm0.0201$\\*
Bhattacharyya & $-0.00192\pm0.00171$ & $0.76\pm0.67$ & $0.0534\pm0.0197$\\*
Probability RBF & $-0.00049\pm0.00048$ & $0.20\pm0.19$ & $0.0417\pm0.0195$\\*
History RBF & $-0.00105\pm0.00034$ & $0.42\pm0.13$ & $0.0432\pm0.0206$\\*
Signature level 2 & $-0.00110\pm0.00079$ & $0.44\pm0.32$ & $0.0446\pm0.0210$\\*
Fixed prediction-process U(2) & $-0.00024\pm0.00047$ & $0.10\pm0.19$ & $0.0404\pm0.0200$\\*
Last-symbol frequency & $-0.00028\pm0.00560$ & $0.11\pm2.21$ & $0.0665\pm0.0353$\\*
Training prevalence & $0.00000\pm0.00000$ & $0.00\pm0.00$ & $0.0394\pm0.0217$\\*
Last-event persistence & $0.29418\pm0.01347$ & $-117.17\pm5.32$ & $0.5452\pm0.0140$\\*
Calibrated event persistence & $-0.00248\pm0.00285$ & $0.98\pm1.12$ & $0.0535\pm0.0128$\\

\bottomrule

\end{tabularx}

\end{table}

\begin{table}[H] \ContinuedFloat

\caption{\textit{Cont}.}
\begin{tabularx}{\textwidth}{Lrrr}
\toprule
\textbf{Method} & \boldmath{$\Delta\mathrm{BS}$} & \textbf{Skill (\%)} & \textbf{ECE}\boldmath{$_{10}$}\\
\midrule

\multicolumn{4}{@{}l}{\textbf{Noisy logistic}}\\*
Direct context & $-0.01607\pm0.00454$ & $6.53\pm1.76$ & $0.0437\pm0.0192$\\*
Ordinary & $-0.01003\pm0.00430$ & $4.08\pm1.72$ & $0.0649\pm0.0245$\\*
Bicausal & $-0.00976\pm0.00454$ & $3.98\pm1.81$ & $0.0656\pm0.0258$\\*
Bhattacharyya & $-0.01050\pm0.00366$ & $4.27\pm1.45$ & $0.0660\pm0.0204$\\*
Probability RBF & $-0.00921\pm0.00443$ & $3.75\pm1.77$ & $0.0721\pm0.0238$\\*
History RBF & $0.00351\pm0.00939$ & $-1.42\pm3.79$ & $0.0847\pm0.0209$\\*
Signature level 2 & $0.00074\pm0.00744$ & $-0.31\pm3.00$ & $0.0954\pm0.0278$\\*
Fixed prediction-process U(2) & $-0.01054\pm0.00507$ & $4.29\pm2.04$ & $0.0662\pm0.0205$\\*
Last-symbol frequency & $-0.00538\pm0.00756$ & $2.18\pm3.04$ & $0.0785\pm0.0283$\\*
Training prevalence & $0.00000\pm0.00000$ & $0.00\pm0.00$ & $0.0560\pm0.0174$\\*
Last-event persistence & $0.23398\pm0.03776$ & $-95.42\pm15.20$ & $0.4792\pm0.0387$\\*
Calibrated event persistence & $0.00162\pm0.00296$ & $-0.67\pm1.23$ & $0.0659\pm0.0245$\\
 \midrule
\multicolumn{4}{@{}l}{\textbf{Noisy Lorenz-63}}\\*
Direct context & $-0.15077\pm0.00836$ & $59.85\pm2.15$ & $0.0496\pm0.0115$\\*
Ordinary & $-0.14912\pm0.00945$ & $59.19\pm2.68$ & $0.0544\pm0.0087$\\*
Bicausal & $-0.14908\pm0.00955$ & $59.17\pm2.72$ & $0.0546\pm0.0084$\\*
Bhattacharyya & $-0.15025\pm0.00847$ & $59.64\pm2.22$ & $0.0504\pm0.0088$\\*
Probability RBF & $-0.14947\pm0.00889$ & $59.33\pm2.43$ & $0.0514\pm0.0058$\\*
History RBF & $-0.14933\pm0.00790$ & $59.28\pm1.89$ & $0.0784\pm0.0167$\\*
Signature level 2 & $-0.14877\pm0.00680$ & $59.07\pm1.91$ & $0.0574\pm0.0054$\\*
Fixed prediction-process U(2) & $-0.15024\pm0.01048$ & $59.63\pm3.09$ & $0.0589\pm0.0152$\\*
Last-symbol frequency & $-0.14633\pm0.01135$ & $58.07\pm3.49$ & $0.0458\pm0.0085$\\*
Training prevalence & $0.00000\pm0.00000$ & $0.00\pm0.00$ & $0.0540\pm0.0355$\\*
Last-event persistence & $-0.13071\pm0.01749$ & $51.84\pm6.04$ & $0.1211\pm0.0136$\\*
Calibrated event persistence & $-0.14444\pm0.01295$ & $57.32\pm4.19$ & $0.0419\pm0.0094$\\
\bottomrule

\end{tabularx}

\end{table}\vspace{-3pt}

Finite-law bicausal and conditional-TV errors are exact evaluations for the discrete families, and all refer to the shared order-two context estimator, including on HMM-generated datasets. They are not law-error diagnostics for the separate likelihood-fitted HMM. Method-specific event-probability MSE is supplied separately. Continuous-state law errors are not reported as exact. The primary particle reference uses 512 particles; the mean 512-versus-2048 forecast RMSE over the fixed sensitivity subsets is Linear Gaussian 0.0167, Noisy logistic 0.0356, Noisy Lorenz-63 0.0477. These differences are numerical sensitivity diagnostics, not rigorous oracle-error bounds. In particular, continuous-model probability errors relative to that reference carry this additional numerical limitation; observed-label Brier scores do not depend on the particle calculation.

\begin{figure}[H]
    \centering
\includegraphics[width=\textwidth]{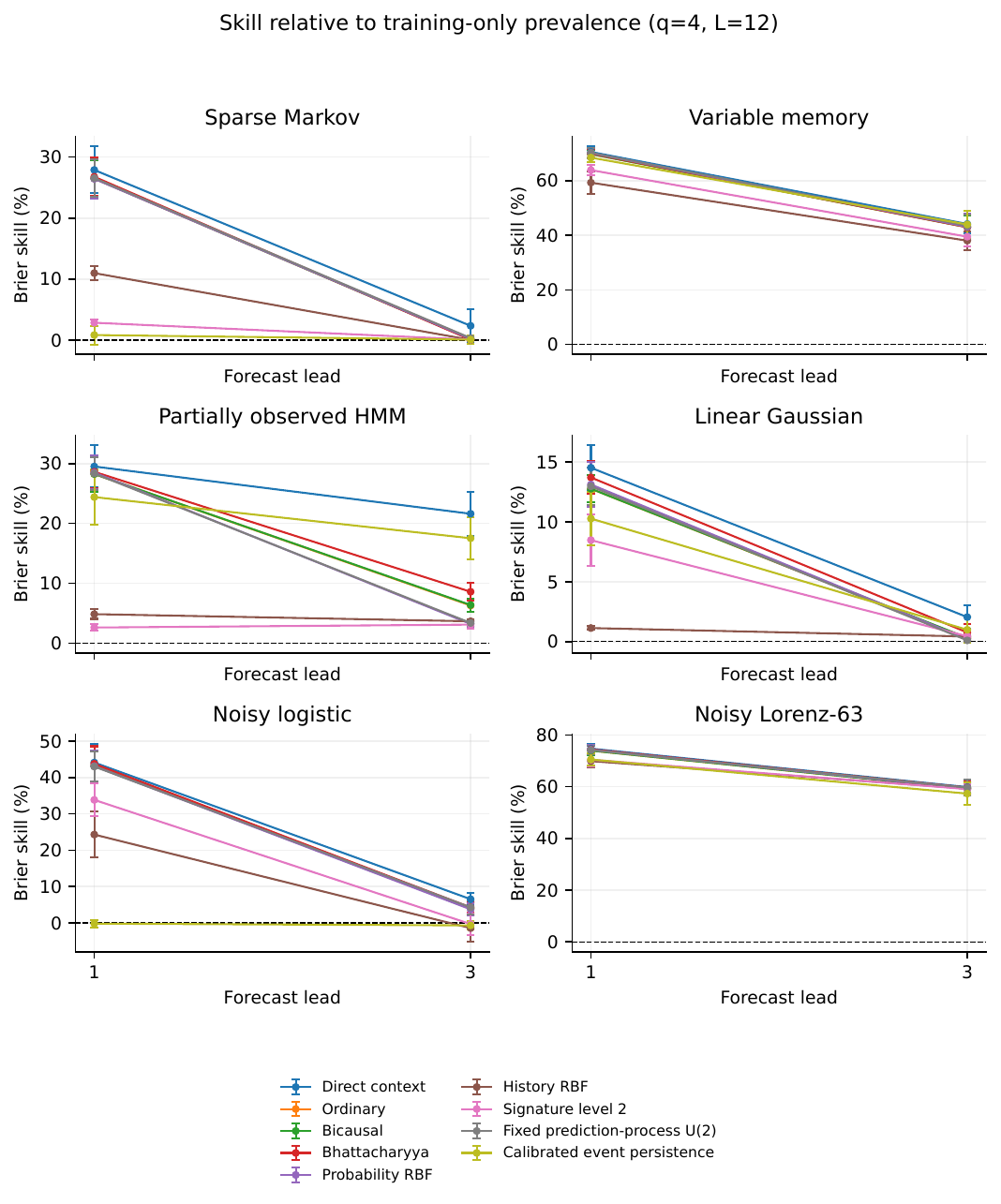}
\caption{{Brier}
 skill relative to the scored training-only constant, with the two fixed regimes averaged within each of six seeds. Bars are descriptive 95\% intervals. The dashed zero line is the constant reference; calibrated event persistence is an additional simple control. Raw event persistence is reported in the numerical tables. Changing lead also changes the target and future-law depth, so these curves do not isolate a fixed-target representation-horizon benefit.}\label{fig:reference-brier-skill}\end{figure}

\begin{figure}[H]
    \centering
\includegraphics[width=\textwidth]{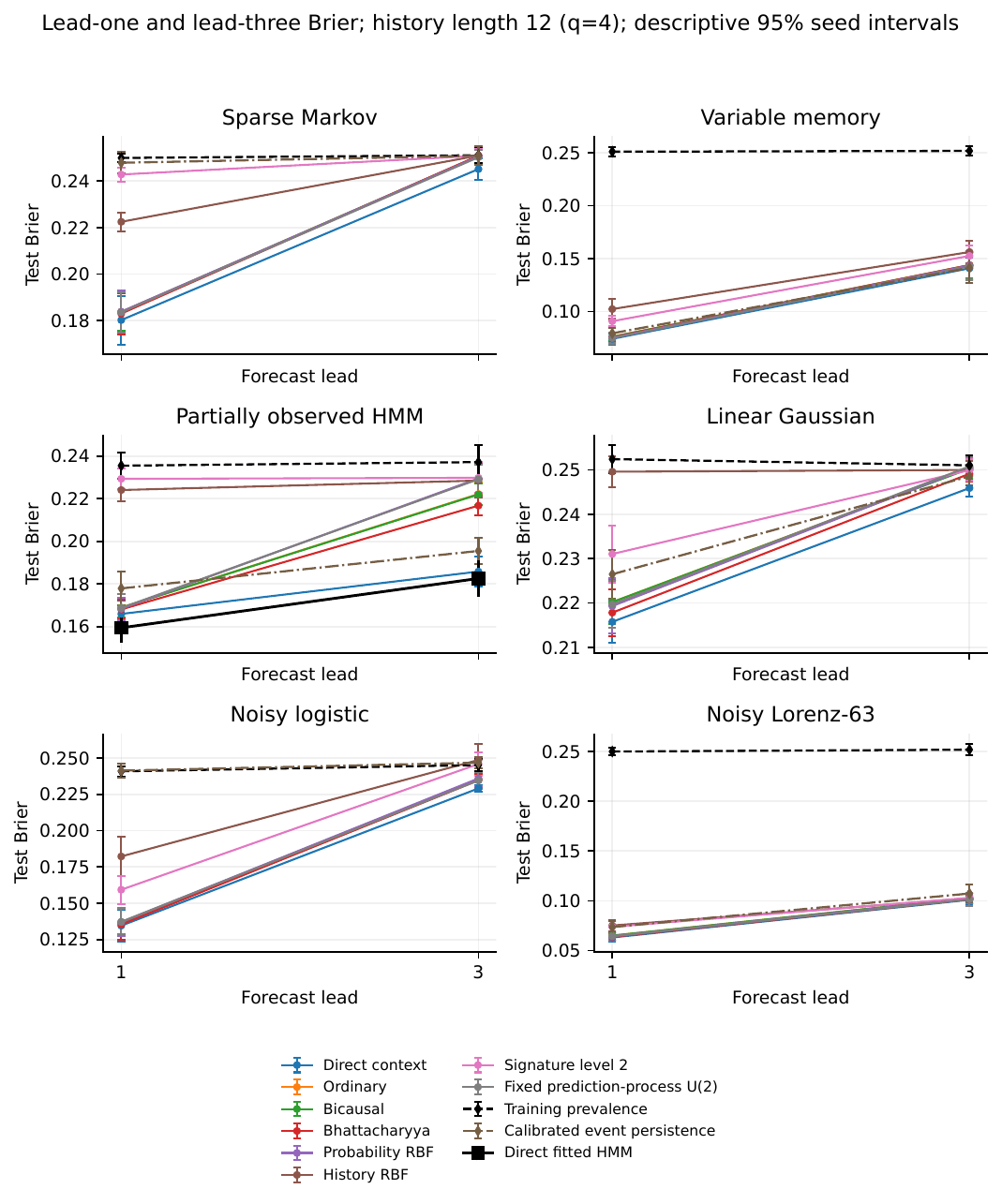}
\caption{{Held-out} $q=4$ Brier curves versus forecast lead at $L=12$. Changing lead changes the forecast target and future-law depth together, so these curves do not isolate a representation-horizon benefit for a fixed target. Each cell preserves its two fixed regimes and six independent seed replicates. Intervals are descriptive; no cross-family pooling or multiplicity-adjusted ranking is inferred.}\label{fig:heterogeneous-brier-leads}\end{figure}

\begin{figure}[H]
    \centering
\includegraphics[width=\textwidth]{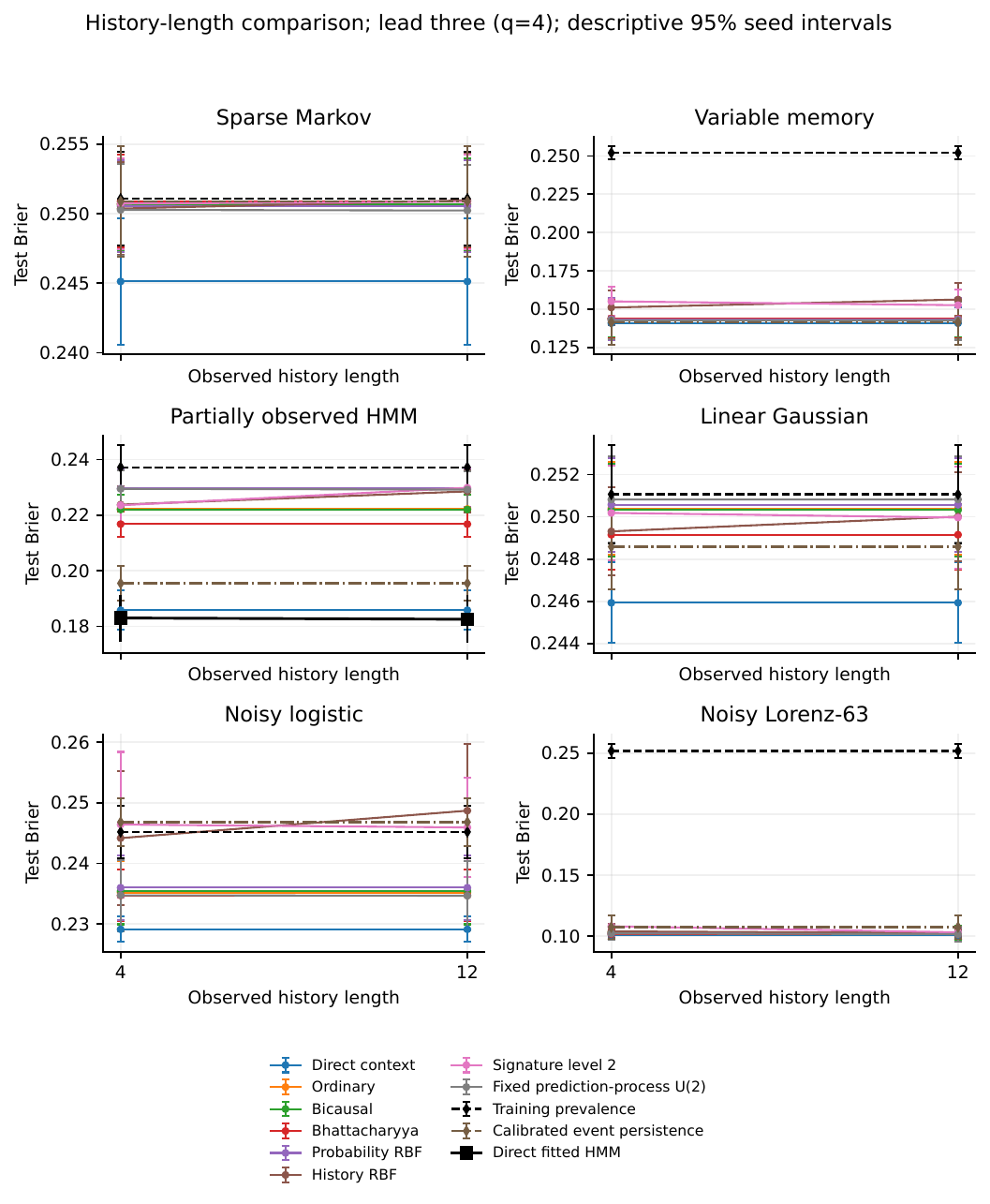}
\caption{{Held-out }$q=4$ Brier versus history length at lead three. The context-law inputs depend only on the final two symbols, whereas raw path, prediction-process and HMM-filter representations use their specified histories.}\label{fig:heterogeneous-history-length}\end{figure}

\subsection{A Targeted Precision Diagnostic for the Particle Reference}\label{sec:particle-precision}

The primary benchmark keeps its observed-label Brier scores, fitted models and frozen hyperparameters unchanged. A separately specified numerical diagnostic evaluates the first 32 saved test histories in each of six fixed continuous-family datasets: the two held-out regimes at $q=4$, $L=12$ and data seed 100. Two independent Monte Carlo runs at 4096 and 16,384 particles are compared with the saved 512- and 2048-particle forecasts. Lead three is the primary diagnostic; every lead-one calculation is also supplied. The protocol, random seeds, per-history predictions, effective sample sizes and all run times are recorded.

Table~\ref{tab:particle-precision} reports disagreement with the mean of the two high-particle runs and disagreement between those runs. Increasing particle count is a sensitivity assessment, not proof of convergence or a rigorous oracle-error bound. Nonzero high-particle disagreement remains visible. Neither the primary particle reference nor the high-particle mean is labeled an exact conditional oracle, and no predictive-superiority conclusion is based on these reference-MSE values.
\begin{figure}[H]\includegraphics[width=.75\textwidth]{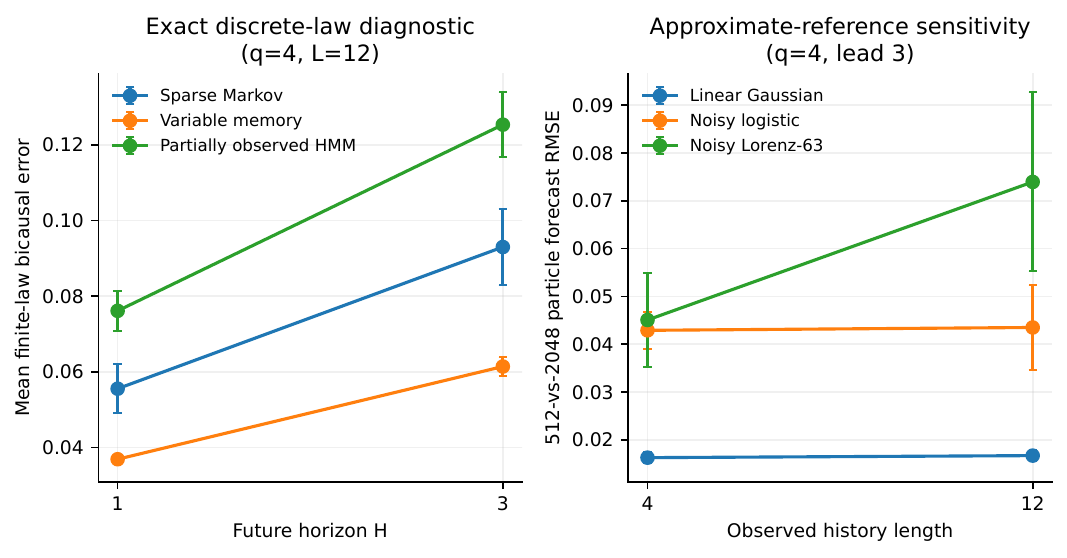}
\vspace{-3pt}\caption{Separate numerical diagnostics: exact finite-law bicausal error of the shared order-two context estimator on the discrete families, and particle-reference sensitivity for continuous simulators. The HMM-generated curve does not evaluate the likelihood-fitted HMM. Bars are descriptive 95\% intervals across the six seed averages of two fixed regimes. They describe repeated-dataset variation; the right panel is not a confidence bound for particle approximation error or a continuous-state transport-error bound.}\label{fig:heterogeneous-law-error}\end{figure}

\vspace{-3pt}

\begin{table}[H]\small
\caption{Additional particle precision diagnostic on 32 fixed test histories per displayed dataset ($q=4$, $L=12$, lead three, data seed 100). The first three columns compare each particle-level mean with the mean of two independent 16,384-particle forecasts. The last column compares those two high-particle replicates directly. These are finite numerical disagreements, not errors relative to an exact oracle.}\label{tab:particle-precision}
\begin{tabularx}{\textwidth}{llrrrr}
\toprule \textbf{Family} & \textbf{Regime} & \textbf{512} & \textbf{2048} & \textbf{4096} & \textbf{16,384} \textbf{Replicate RMSE}\\\midrule
linear gaussian & 0 & 0.0178 & 0.0085 & 0.0055 & 0.0045 \\
linear gaussian & 1 & 0.0120 & 0.0070 & 0.0029 & 0.0027 \\
logistic & 0 & 0.0510 & 0.0236 & 0.0162 & 0.0146 \\
logistic & 1 & 0.0170 & 0.0147 & 0.0080 & 0.0067 \\
lorenz63 & 0 & 0.0870 & 0.0353 & 0.0205 & 0.0189 \\
lorenz63 & 1 & 0.0582 & 0.0291 & 0.0123 & 0.0163 \\
\bottomrule\end{tabularx}\end{table}
\vspace{-5pt}
\vspace{-5pt}

\begin{figure}[H]\includegraphics[width=.75\textwidth]{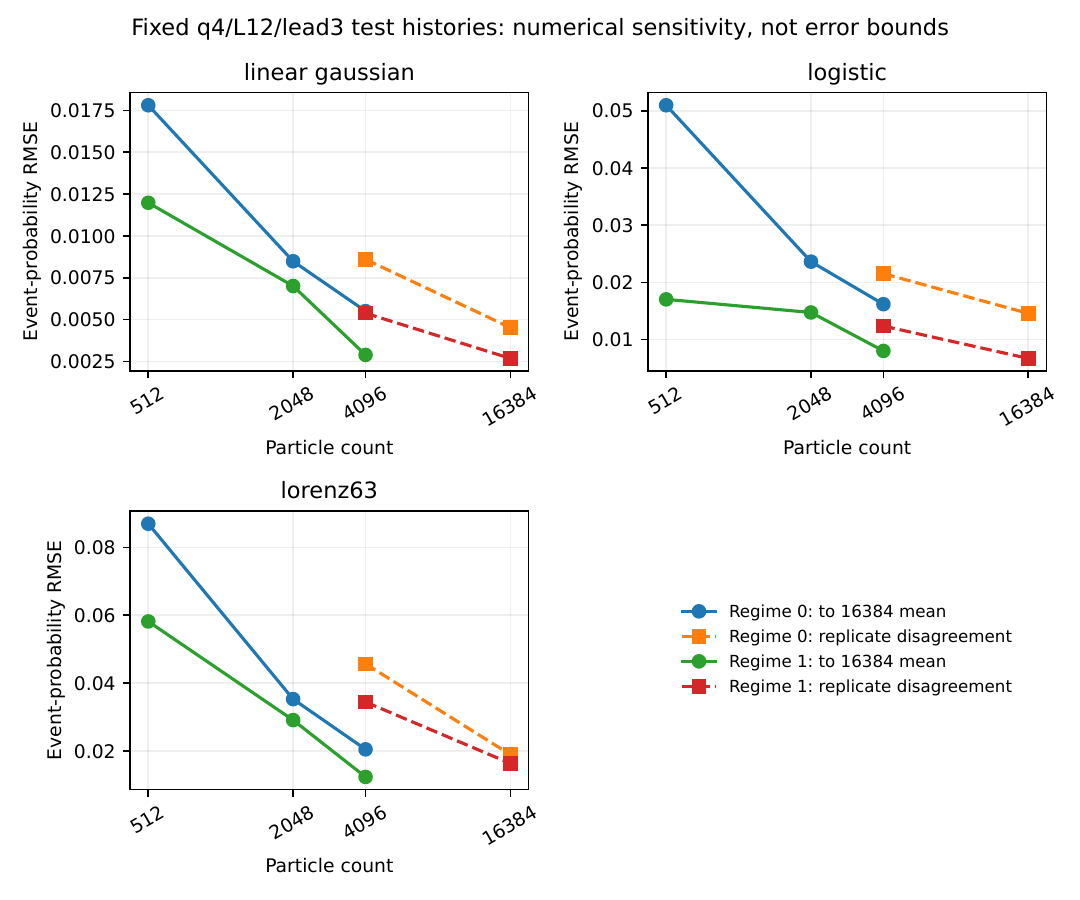}
\vspace{-5pt}\caption{Particle-count sensitivity on the six fixed continuous-family test subsets. Solid curves compare with a finite high-particle mean; dashed curves compare independent replicates at the same particle count. Neither curve is a rigorous conditional-probability error bound.}\label{fig:particle-precision}\end{figure}

\section{Reproduction Index}\label{sec:reproduction-index}
Table~\ref{tab:experiment-files} maps the studies to the supporting S1 files.
The index entries below use paths relative to the S1 \texttt{supplementary/}
directory. The protocols fix the data, grids, selection and solver settings.
Reproduction commands regenerate a study; readback checkers audit the
retained outputs and the reported configuration.

\begin{description}[style=nextline]
\raggedright
\item[{Witness}
 and covariance normalization.]
{power\_precision/protocol.json},
{power\_precision/run\_power.py} and
{power\_precision/verify\_power\_precision.py} specify and check the
200-trial primary raw-power study, including retained laws/counts and all
permutation statistics. The separate covariance study uses
{whitening/protocol.json}, {whitening/run\_whitened.py} and
{whitening/verify\_whitening.py}, with
{whitening/whitened\_trials.csv},
{whitening/whitened\_summary.csv} and
{whitening/whitened\_spectral.csv}. Rejection frequencies use Wilson
95\% intervals across 40 independent trials per fixed cell; regularization
sensitivities are not substituted for the declared primary value.

\item[Population prediction.]
{population/PROTOCOL.md} and
{population/code/population\_experiments.py} specify the matched
information budgets, validation-only selection and primary unclipped
squared loss. {population/results/population\_grid.csv} contains all
validation candidates; {population/results/population\_predictions.csv}
contains selected predictions; {population/results/population\_metrics.csv}
and {population/results/population\_summary.csv} contain seed metrics
and means with $t_9$ 95\% half-widths. Nested training budgets and shared
test sets are not additional independent replicates.

\item[Metric and sampling checks.]
{rates/protocol.json},
{rates/sharp\_equivalence\_and\_rates.py} and
{rates/results.json} specify every rare-spine comparison and
binomial calculation. These are deterministic formula evaluations with
an explicit truncation bound, not Monte Carlo intervals. The additional
sampling-clock grid is in {sampling\_scales/protocol.json} and
{sampling\_scales/run\_sampling\_scales.py}.

\item[Forecasting and alphabet controls.]
{applications/results/forecast\_protocol.json} specifies all forecast
grids and split rules; {applications/code/verify\_forecasting.py}
recomputes test metrics and validation losses, checks selection and
verifies source hashes and split containment. Exact predictions are in
{applications/results/forecast\_test\_predictions.csv} and
{applications/results/forecast\_validation\_predictions.csv}; monthly
scores are in {applications/results/forecast\_real\_monthly\_blocks.csv}.
Synthetic forecasts use ten-seed $t_9$ intervals; the single public series
has descriptive monthly scores only. The fixed-$H=3$ alphabet control uses
{validation\_controls/alphabet\_protocol.json},
{validation\_controls/run\_controls.py} and
{validation\_controls/verify\_controls.py}; its saved predictions,
validation grid and local timing trials are separate from the older
depth-five/infinite-horizon forecast configurations.

\item[Hidden predictive laws.]
{learning/predictive\_kernels/protocol.json} fixes the known HMM
family, three likelihood starts, parameter bounds, filtering convention
and 20-point width/ridge grid.
{learning/predictive\_kernels/fitted\_models.json} retains every
optimizer start and selected fit;
{learning/predictive\_kernels/validation\_grid.csv} retains every
validation candidate. {learning/predictive\_kernels/verify\_results.py}
checks selected predictions, all metrics, validation winners, $t_9$
intervals and independently implemented filtering symmetry. Both raw
scores and clipped probabilities are retained; Brier means average
within the test dataset first and then across ten independent seeds.

\item[Direct process fitting.]
{learning/direct\_fitting/protocol.json},
{learning/direct\_fitting/run\_direct\_fitting.py} and
{learning/direct\_fitting/verify\_direct\_fitting.py} retain and check
the common 41-candidate grid, sufficient episode counts, full objective
surfaces and selected fits. {learning/direct\_fitting/trials.csv}
contains exact full-block KL risks; the manuscript's uncertainty is
{validation\_controls/direct\_uncertainty.csv}, which first averages
the four fixed parameter risks within each seed, then uses 20 seed means
and $t_{19}$ 95\% half-widths. It is not an interval over a randomly
sampled parameter population.

\item[MMD and finite code.]
{learning/mmd\_coding/PROTOCOL.md} and
{learning/mmd\_coding/run\_experiments.py} specify the transition
episodes, conditional smoothing, complete bandwidth grid and finite
library. {learning/mmd\_coding/verify\_independent.py} checks
identities and retained outcomes. Exact excess multiclass Brier risk is
averaged under the supplied true transition matrix for scoring only.
{validation\_controls/mmd\_uncertainty.csv} keeps the 20-seed $t_{19}$
intervals separated by truth group. Code-versus-uniform differences in
{learning/mmd\_coding/results/coding\_summary.csv} use paired
30-seed $t_{29}$ intervals within each group. Ground truth is never used
to select a bandwidth or code.

\item[Operator dictionary and spectral follow-up.]
{learning/operator\_dictionary/protocol.json} and
{learning/operator\_dictionary/spectral\_protocol.json} describe
separate exploratory runs. Their generators are
{learning/operator\_dictionary/run\_experiment.py} and
{learning/operator\_dictionary/run\_spectral\_extension.py};
{learning/operator\_dictionary/reproduce.py} replays them in an
isolated directory. Saved per-system predictions, validation scores and
\texttt{seed\_means.csv} in the study directory and its
\texttt{spectral\_extension/} subdirectory support stationary
history-weighted conditional-probability MSE and other reported scores.
Uncertainty first averages the 12 held-out systems within seed, then uses
ten independent seed means. Declared feature comparisons use
Bonferroni 98.333\% paired intervals; the two spectral contrasts use
97.5\% paired intervals, as recorded in each
\texttt{primary\_comparisons.json}.

\item[One dependent Markov record.]
Appendix~\ref{sec:dependent-record-experiments} uses
{dependent\_records/protocol.json}, {dependent\_records/model\_matrices.npz}
and {dependent\_records/run\_checks.py}. The saved paths and count arrays,
{dependent\_records/trajectory\_metrics.csv},
{dependent\_records/trajectory\_summary.csv} and
{dependent\_records/raw\_structured\_iid.csv} support its row, law and kernel
comparisons. {dependent\_records/execution.json} and
{dependent\_records/report\_execution.json} document the numerical run and
report generation. {dependent\_records/make\_report.py} regenerates the
table and figure from the saved outputs.

\item[Known-emission transition estimation.]
Appendix~\ref{sec:hmm-known-emission-diagnostics} uses
{hmm\_known\_emission/hmm\_known\_emission\_protocol.json} and
{hmm\_known\_emission/verify\_hmm\_known\_emission.py}. The observation and
sufficient-count archives accompany the seed-level trials and summary.
{hmm\_known\_emission/hmm\_known\_emission\_execution.json} records the
simulation. {hmm\_known\_emission/make\_hmm\_known\_emission\_table.py}
regenerates the table from the retained outputs. The \texttt{tv\_cap\_correction}
subdirectory records the cap-formula audit separately from the fitted errors.

\item[Six-family symbolic forecasting.]
Appendix~\ref{sec:heterogeneous-symbolic-benchmark} uses
{expanded\_benchmark/protocol.json} and
{expanded\_benchmark/run\_benchmark.py}. The benchmark archive retains
development configurations, frozen hyperparameters, predictions, test
metrics and reference-relative paired contrasts. Its
{expanded\_benchmark/results/execution\_summary.json} and
{expanded\_benchmark/results/pre\_execution\_hashes.json} record the main run.
Separate protocols and retained outputs cover the training-only reference
forecasts and particle-precision diagnostic listed in
Table~\ref{tab:experiment-files}.
\end{description}

\begin{table}[H]
\caption{Study designs, uncertainty conventions and supporting S1 files.
Paths in this table are relative to the manuscript source directory.}
\label{tab:experiment-files}
\footnotesize

    \centering
\renewcommand{\arraystretch}{0.98}
\begin{tabularx}{\textwidth}{LL}
\toprule
\textbf{Purpose, Mathematical Link and Observation Regime} & \textbf{Metric, Aggregation and Uncertainty} \\
\midrule

\multicolumn{2}{l}{\textbf{{Finite}
 identities and the exact separating population.}}\\

Check the finite constructions behind the thresholds in
Theorems~\ref{thm:pop-threshold}--\ref{thm:pop-ordinarythreshold}, the parity
signal in Proposition~\ref{prop:pop-signal}, the episode formula in
Theorem~\ref{thm:pop-information}, and the recurrent formula in
Proposition~\ref{prop:pop-recurrent}. Inputs are specified finite laws and
finite populations, not estimated laws from a benchmark dataset.
&
Exact rational identities, channel total variations, and population MMDs.
The depth-two witness has ordinary squared MMD zero and bicausal squared
MMD $3646438/5151650625$ at $\alpha=1/2$. These are exact calculations,
with no sampling confidence interval. They support the explicit formulas;
the proofs establish the general statements.\\

\multicolumn{2}{l}{{supplementary/theory/verify\_exact\_identities.py}}\\
\multicolumn{2}{l}{{supplementary/theory/exact\_theory\_results.json}}\\
\multicolumn{2}{l}{{supplementary/witness/verify\_witness.py}}\\
\multicolumn{2}{l}{{supplementary/witness/exact\_witness.json}}\\

\midrule

\multicolumn{2}{l}{\textbf{Sharp metric constant and raw empirical-law rates.}}\\*
Check the rare-spine limit in Theorem~\ref{thm:sharp-discounted-comparison}
and the IID cases of Theorem~\ref{thm:exact-prefix-mean-scaling} and
Corollary~\ref{cor:renyi-threshold}. The estimator is the raw empirical law
of $n$ independent complete trajectories; the study includes the critical
fair-bit case and a biased-Bernoulli Shannon-heuristic counterexample.
&
Rational distance ratios and numerical evaluation of exact binomial
mean-absolute-deviation expressions for $\mathbb E W_{\mathrm{ord},\alpha}$.
The depth-256 omitted tail is at most $\alpha^{256}$; this bound does not
include floating-point roundoff. No Monte Carlo interval or fitted-HMM
rate is asserted. See Figure~\ref{fig:empirical-rates}.\\

\multicolumn{2}{l}{{supplementary/rates/protocol.json}}\\
\multicolumn{2}{l}{{supplementary/rates/sharp\_equivalence\_and\_rates.py}}\\
\multicolumn{2}{l}{{supplementary/rates/results.json}}\\

\midrule

\multicolumn{2}{l}{\textbf{Population separation versus finite-sample test power.}}\\

Examine whether the depth-two separating population of
\Cref{sec:population} is detectable by the specified tests.
The primary unnormalized study has 300 laws per group, $h=0.08$, and
either exact laws or 2,048 independent paths per law. The separate
covariance-normalized study has its own 40-seed grid and fixed primary
regularization. Neither is a general test-power theorem.
&
Biased MMD with 199 shared permutations per trial:
$p=(1+\#\{T_b\geq T\})/200$, with rejection at $p\leq0.05$.
Wilson 95\% intervals use 200 independent trials per primary raw-test
cell or 40 per covariance-normalized cell.
Tables~\ref{tab:power-precision} and~\ref{tab:whitenedwitness} separate
these studies; generic RBF controls remain competitive or stronger.\\

\multicolumn{2}{l}{%
{supplementary/power\_precision/protocol.json}}\\
\multicolumn{2}{l}{{supplementary/power\_precision/run\_power.py}}\\
\multicolumn{2}{l}{{supplementary/power\_precision/power\_trials.csv}}\\
\multicolumn{2}{l}{{supplementary/power\_precision/power\_summary.csv}}\\
\multicolumn{2}{l}{{supplementary/power\_precision/verify\_power\_precision.py}}\\
\multicolumn{2}{l}{{supplementary/whitening/protocol.json}}\\
\multicolumn{2}{l}{{supplementary/whitening/run\_whitened.py}}\\
\multicolumn{2}{l}{{supplementary/whitening/whitened\_trials.csv}}\\
\multicolumn{2}{l}{{supplementary/whitening/whitened\_summary.csv}}\\
\multicolumn{2}{l}{{supplementary/whitening/verify\_whitening.py}}\\

\midrule

\multicolumn{2}{l}{\textbf{Learning parity labels from shared mechanisms.}}\\

Relate the interaction obstruction, episode-information limit and recurrent
embedding in Proposition~\ref{prop:pop-signal},
Theorem~\ref{thm:pop-information} and
Proposition~\ref{prop:pop-recurrent} to supervised learning.
All methods receive the same branch-posterior vector under the supplied
routing family and noise channel. Validation selects hyperparameters;
nested training budgets share a training pool.
&
The primary outcome is {\emph{unclipped}} squared prediction loss, to which
the RKHS obstruction applies. Clipped Brier, log loss and accuracy are
secondary. Table~\ref{tab:population} reports ten-seed means and
descriptive $t_9$ 95\% intervals. The finite-mask mixture controls
distinguish model-family information from code-weight effects.\\

\multicolumn{2}{l}{%
{supplementary/population/PROTOCOL.md}}\\
\multicolumn{2}{l}{{supplementary/population/code/population\_experiments.py}}\\
\multicolumn{2}{l}{{supplementary/population/results/population\_grid.csv}}\\
\multicolumn{2}{l}{{supplementary/population/results/population\_predictions.csv}}\\
\multicolumn{2}{l}{{supplementary/population/results/population\_metrics.csv}}\\
\multicolumn{2}{l}{{supplementary/population/results/population\_summary.csv}}\\
\bottomrule

\end{tabularx}

\end{table}

\begin{table}[H] \ContinuedFloat
\caption{\textit{Cont}.}

\footnotesize

    \centering
\renewcommand{\arraystretch}{0.98}
\begin{tabularx}{\textwidth}{LL}
\toprule
\textbf{Purpose, Mathematical Link and Observation Regime} & \textbf{Metric, Aggregation and Uncertainty} \\

\midrule

\multicolumn{2}{l}{\textbf{Predictive horizon under a common fitted HMM.}}\\
Examine the one-step information obstruction of
Theorem~\ref{thm:history-floor}; Proposition~\ref{prop:history-kernel}
provides kernel validity, not a performance ranking.
Each of ten datasets has 24-symbol histories and independent
256/256/1024 train/validation/test trajectories.
All predictive-law methods use the same training-only fitted HMM.
Each kernel uses the same 20-point width/ridge grid with validation-only
selection. Oracle-law mode is separate.
&
Primary outcome: lead-two binary Brier
$N^{-1}\sum_i(\widehat p_i-y_i)^2$, with probabilities clipped to
$[10^{-6},1-10^{-6}]$.
Table~\ref{tab:history-kernels} gives ten-seed means and $t_9$ 95\%
half-widths; paired contrasts use within-seed differences.
The $H=2$ versus $H=1$ benefit is shared by informative predictive
representations. The directly fitted HMM has the lowest listed mean;
ordinary AOT, Bhattacharyya, belief-RBF and last-symbol controls prevent
interpreting the horizon result as bicausal superiority.\\

\multicolumn{2}{l}{%
{supplementary/learning/predictive\_kernels/protocol.json}}\\
\multicolumn{2}{l}{{supplementary/learning/predictive\_kernels/run\_study.py}}\\
\multicolumn{2}{l}{{supplementary/learning/predictive\_kernels/fitted\_models.json}}\\
\multicolumn{2}{l}{{supplementary/learning/predictive\_kernels/validation\_grid.csv}}\\
\multicolumn{2}{l}{{supplementary/learning/predictive\_kernels/selected\_predictions.csv}}\\
\multicolumn{2}{l}{{supplementary/learning/predictive\_kernels/summary.csv}}\\
\multicolumn{2}{l}{{supplementary/learning/predictive\_kernels/paired\_contrasts.csv}}\\
\multicolumn{2}{l}{{supplementary/learning/predictive\_kernels/verify\_results.py}}\\

\midrule

\multicolumn{2}{l}{\textbf{Process fitting and the observation-horizon obstruction.}}\\
Connect Proposition~\ref{prop:hidden-orientation} to fitting in the supplied
41-candidate cycle family. Likelihood, fixed RBF-MMD and full-horizon
prefix losses receive the same independent stationary episodes: four
observed-state symbols or six binary observations. Short-horizon losses
are explicit information ablations; the length-four obstruction is not
unique to AOT.
&
Table~\ref{tab:direct-fitting} scores exact full-block
$\mathrm{KL}(P_{\rm true}\Vert P_{\rm fitted})$.
For each budget and method, first average the four fixed generating
parameters within seed, then form a mean and $t_{19}$ 95\% half-width
from 20 independent seed means. The interval does not sample a population
of generating parameters. Likelihood and RBF-MMD remain strong controls.\\

\multicolumn{2}{l}{%
{supplementary/learning/direct\_fitting/protocol.json}}\\
\multicolumn{2}{l}{{supplementary/learning/direct\_fitting/run\_direct\_fitting.py}}\\
\multicolumn{2}{l}{{supplementary/learning/direct\_fitting/trials.csv}}\\
\multicolumn{2}{l}{{supplementary/learning/direct\_fitting/verify\_direct\_fitting.py}}\\
\multicolumn{2}{l}{{supplementary/validation\_controls/direct\_uncertainty.csv}}\\

\midrule

\multicolumn{2}{l}{\textbf{Discrepancy selection and finite code priors.}}\\
The 11-state controlled studies examine the collapse mechanism and
finite-library inductive bias discussed in
\Cref{sec:theory-to-applications} and Appendix
\ref{sec:finite-code-grammar}.
Independent transition episodes give conditional-count estimators;
the unsupervised, fixed-nugget and supervised selectors have their stated
information budgets. The finite library and observation-noise model are
supplied assumptions, not unrestricted mechanism discovery.
&
Exact excess multiclass Brier is averaged over the true transition law
for scoring only. Table~\ref{tab:mmd-selection} uses separate 20-seed
means and $t_{19}$ 95\% half-widths within each truth group.
Table~\ref{tab:code-priors} uses 30~seeds and paired $t_{29}$ intervals
for code-minus-uniform differences within group.
The outcomes do not establish a general Kernel Flows failure or a
uniformly superior coding~prior.\\

\multicolumn{2}{l}{%
{supplementary/learning/mmd\_coding/PROTOCOL.md}}\\

\multicolumn{2}{l}{{supplementary/learning/mmd\_coding/run\_experiments.py}}\\
\multicolumn{2}{l}{{supplementary/learning/mmd\_coding/results/mmd\_predictions.npz}}\\
\multicolumn{2}{l}{{supplementary/learning/mmd\_coding/results/coding\_predictions.npz}}\\
\multicolumn{2}{l}{{supplementary/learning/mmd\_coding/results/coding\_summary.csv}}\\
\multicolumn{2}{l}{{supplementary/validation\_controls/mmd\_uncertainty.csv}}\\
\multicolumn{2}{l}{{supplementary/learning/mmd\_coding/verify\_independent.py}}\\

\midrule

\bottomrule

\end{tabularx}

\end{table}

\begin{table}[H] \ContinuedFloat
\caption{\textit{Cont}.}

\footnotesize

    \centering
\renewcommand{\arraystretch}{0.98}
\begin{tabularx}{\textwidth}{LL}
\toprule
\textbf{Purpose, Mathematical Link and Observation Regime} & \textbf{Metric, Aggregation and Uncertainty} \\

\midrule

\multicolumn{2}{l}{\textbf{Shared operator estimation and the spectral-OT control.}}\\
Examine shared estimation structure in the explicit finite-history
prototype of Appendix~\ref{sec:dictionary-objective}.
Proposition~\ref{prop:conditional-operator} motivates conditional
operator control; the prototype does not numerically validate an
unrestricted operator-recovery guarantee.
Training-only common features, dictionary construction, validation
selection and short held-out-system prefixes define the information
budget. The spectral experiment has a separately specified~protocol.
&
Tables~\ref{tab:operator-dictionary} and~\ref{tab:spectral-extension}
score stationary history-weighted conditional-probability MSE.
Average 12 held-out systems within seed before ten-seed means or paired
intervals ($t_9$). The designated feature comparisons use Bonferroni
98.333\% intervals; the two designated spectral contrasts use 97.5\%
intervals. Sharing benefits are distinct from an AOT-feature advantage;
the spectral control does not establish a spectral-OT benefit here.\\

\multicolumn{2}{l}{%
{supplementary/learning/operator\_dictionary/protocol.json}}\\

\multicolumn{2}{l}{{supplementary/learning/operator\_dictionary/run\_experiment.py}}\\

\multicolumn{2}{l}{{supplementary/learning/operator\_dictionary/seed\_means.csv}}\\

\multicolumn{2}{l}{{supplementary/learning/operator\_dictionary/primary\_comparisons.json}}\\

\multicolumn{2}{l}{{supplementary/learning/operator\_dictionary/spectral\_protocol.json}}\\

\multicolumn{2}{l}{{supplementary/learning/operator\_dictionary/run\_spectral\_extension.py}}\\
\multicolumn{2}{l}{\textbf{Shared operator estimation and the spectral-OT control.}}\\

\multicolumn{2}{l}{{supplementary/learning/operator\_dictionary/spectral\_extension/seed\_means.csv}}\\

\multicolumn{2}{l}{{supplementary/learning/operator\_dictionary/spectral\_extension/primary\_comparisons.json}}\\

\midrule

\multicolumn{2}{l}{\textbf{Environmental forecasting, alphabet resolution and local cost.}}\\
The Beijing PM2.5 diagnostic has a fixed binary six-hour target,
72-h histories, chronological 2010--2012/2013/2014 splits and
400/400/556 windows. Table~\ref{tab:alphabet-control} fixes the target,
windows and $H=3$ while changing input resolution; it is separate from
the depth-five/infinite-horizon forecast~configurations.
&
Binary Brier on the 556 dependent test windows; monthly block scores
are descriptive, with no IID confidence interval.
Table~\ref{tab:kernel-runtime} reports the median of three dense-Gram
timings after one warmup with one numerical-library thread.
The local CPU timings exclude fitting local laws, bandwidth choice and
regression.\\

\multicolumn{2}{l}{%
{supplementary/applications/results/forecast\_protocol.json}}\\

\multicolumn{2}{l}{{supplementary/applications/code/forecast\_experiments.py}}\\

\multicolumn{2}{l}{{supplementary/applications/results/forecast\_grid.csv}}\\

\multicolumn{2}{l}{{supplementary/applications/results/forecast\_test\_predictions.csv}}\\

\multicolumn{2}{l}{{supplementary/applications/results/forecast\_real\_monthly\_blocks.csv}}\\

\multicolumn{2}{l}{{supplementary/applications/code/verify\_forecasting.py}}\\

\multicolumn{2}{l}{{supplementary/validation\_controls/alphabet\_protocol.json}}\\

\multicolumn{2}{l}{{supplementary/validation\_controls/run\_controls.py}}\\

\multicolumn{2}{l}{{supplementary/validation\_controls/alphabet\_predictions.csv}}\\

\multicolumn{2}{l}{{supplementary/validation\_controls/alphabet\_validation\_grid.csv}}\\

\multicolumn{2}{l}{{supplementary/validation\_controls/runtime\_trials.csv}}\\

\multicolumn{2}{l}{{supplementary/validation\_controls/runtime\_environment.json}}\\

\multicolumn{2}{l}{{supplementary/validation\_controls/verify\_controls.py}}\\

\midrule
\multicolumn{2}{l}{\textbf{Nonbinary and tied-mechanism identities.}}\\
Check the exact structural formulas in
Theorem~\ref{thm:affine-component-threshold} and Corollaries~\ref{cor:qary-interaction-thresholds} and \ref{cor:pruned-tree-threshold}.
Finite inputs include ternary/quaternary populations, a depth-two ternary
witness, and full, pruned and tied path collections. The full-family theorems
are proved analytically; changing alphabet size in a forecasting task is
not a substitute for those proofs.
& Exact rational MMDs and exhaustive finite-rank/cover checks, with no
sampling interval. The ternary depth-two witness has squared MMD zero at
power five and $1/163258675200000$ at power six.\\

\multicolumn{2}{l}{%
{supplementary/interaction\_extensions/verify\_interaction\_extensions.py}}\\

\multicolumn{2}{l}{{supplementary/interaction\_extensions/interaction\_extension\_results.json}}\\

\midrule
\bottomrule

\end{tabularx}

\end{table}

\begin{table}[H] \ContinuedFloat
\caption{\textit{Cont}.}

\footnotesize

    \centering
\renewcommand{\arraystretch}{0.98}
\begin{tabularx}{\textwidth}{LL}
\toprule
\textbf{Purpose, Mathematical Link and Observation Regime} & \textbf{Metric, Aggregation and Uncertainty} \\

\midrule
\multicolumn{2}{l}{\textbf{One dependent record: count, law and kernel error.}}\\
Examine Theorem~\ref{thm:one-record-markov} and Proposition \ref {prop:kernel-ridge-perturbation}
on six fixed finite chains with 64 independent complete records per chain.
Nested budgets, smoothing values and discounts reuse those records.
The raw-versus-structured IID comparison imposes the correct product family
for the fitted estimator; it does not claim equal model-class assumptions.
& Maximum row TV, exact conditional-law $W_{\bc,\alpha}$, Gram error and fixed-design
ridge perturbation. Means use trajectory-level $t_{63}$ half-widths.
Exact binomial expectation evaluations have tail/roundoff qualifications,
not Monte Carlo intervals. Appendix~\ref{sec:dependent-record-experiments} reports
rare-state failures and vacuous certificates~explicitly.\\

\multicolumn{2}{l}{%
{supplementary/dependent\_records/protocol.json}}\\

\multicolumn{2}{l}{{supplementary/dependent\_records/run\_checks.py}}\\

\multicolumn{2}{l}{{supplementary/dependent\_records/trajectory\_metrics.csv}}\\

\multicolumn{2}{l}{{supplementary/dependent\_records/trajectory\_summary.csv}}\\

\multicolumn{2}{l}{{supplementary/dependent\_records/raw\_structured\_iid.csv}}\\

\midrule
\multicolumn{2}{l}{\textbf{Finite-history HMM bounds and known-emission fitting.}}\\
Check Theorems \ref{thm:hmm-forgetting} and \ref{thm:hmm-parameter-bridge} and Proposition \ref{prop:hmm-observability}
and the constructive estimator in
Theorem \ref{thm:hmm-known-emission-confidence} and Corollary \ref{cor:hmm-known-emission-prefix}.
The known-emission experiment has 32 independent hidden records; emission
conditions and pair budgets are paired within~record.
& Filtering/channel and observability identities are deterministic.
Transition estimation uses maximum row TV, descriptive $t_{31}$ intervals
and the separately proved confidence radius.
\Cref{tab:hmm-known-emission-diagnostics} reports inverse conditioning
and identifies the radii that reach the deterministic cap.\\

\multicolumn{2}{l}{%
{supplementary/hmm\_extensions/verify\_hmm\_extensions.py}}\\

\multicolumn{2}{l}{{supplementary/hmm\_extensions/hmm\_verification\_results.json}}\\

\multicolumn{2}{l}{{supplementary/hmm\_known\_emission/hmm\_known\_emission\_protocol.json}}\\

\multicolumn{2}{l}{{supplementary/hmm\_known\_emission/verify\_hmm\_known\_emission.py}}\\

\multicolumn{2}{l}{{supplementary/hmm\_known\_emission/hmm\_known\_emission\_trials.csv}}\\
\multicolumn{2}{l}{\textbf{Held-out regimes across six symbolic dynamical families.}}\\
Appendix~\ref{sec:heterogeneous-symbolic-benchmark} tests whether predictive
gains survive direct, constant and persistence controls as memory,
coverage and observation conditions change.
Table~\ref{tab:benchmark-assumption-links} maps each family to its
scientific claim and assumptions.
Two fixed held-out regimes are averaged within each of six seed replicates.
All methods share the declared raw observations; direct likelihood and
matched HMM-kernel controls share their fitted hidden model.
& Primary metric: observed-label Brier, with descriptive $t_5$ intervals.
Skill is $1-\mathrm{BS}_{m,s}/\mathrm{BS}_{\mathrm{const},s}$ after
averaging the two~regimes within seed; paired differences use those
same six units. Calibration uses ten fixed bins.
Discrete law errors diagnose the shared context estimator.
Continuous reference probabilities are particle approximations with
separate 2048/4096/16,384-particle sensitivity; they do not supply exact
continuous-state transport errors. Signature and fixed-probe filtration
features have their specified finite, untrained scope.\\

\multicolumn{2}{l}{%
{supplementary/expanded\_benchmark/protocol.json}}\\
\multicolumn{2}{l}{{supplementary/expanded\_benchmark/run\_benchmark.py}}\\
\multicolumn{2}{l}{{supplementary/expanded\_benchmark/results/frozen\_hyperparameters.csv}}\\
\multicolumn{2}{l}{{supplementary/expanded\_benchmark/results/selected\_predictions.csv.gz}}\\
\multicolumn{2}{l}{{supplementary/expanded\_benchmark/results/metrics.csv}}\\
\multicolumn{2}{l}{{supplementary/expanded\_benchmark/results/summary.csv}}\\
\multicolumn{2}{l}{{supplementary/expanded\_benchmark/particle\_sensitivity\_protocol.json}}\\
\multicolumn{2}{l}{{supplementary/expanded\_benchmark/results/particle\_precision\_summary.csv}}\\
\multicolumn{2}{l}{{supplementary/expanded\_benchmark/baseline\_protocol.json}}\\
\multicolumn{2}{l}{{supplementary/expanded\_benchmark/add\_reference\_baselines.py}}\\
\multicolumn{2}{l}{{supplementary/expanded\_benchmark/verify\_reference\_baselines.py}}\\
\multicolumn{2}{l}{{supplementary/expanded\_benchmark/results/reference\_baselines/summary.csv}}\\
\multicolumn{2}{l}{{supplementary/expanded\_benchmark/results/reference\_baselines/paired\_reference\_contrasts.csv}}\\
\bottomrule
\end{tabularx}

\end{table}

\end{document}